\documentclass{amsart}
\usepackage{amsmath,latexsym}

\usepackage[psamsfonts]{amssymb}
\usepackage{graphicx}
\usepackage{epsfig}
\usepackage{graphics}
\usepackage{caption}
\usepackage{subcaption}
\usepackage[mathcal]{euscript}
\usepackage{amsthm,booktabs}
\numberwithin{equation}{section}
\usepackage[margin=2.6cm]{geometry}
\usepackage{cite}
\usepackage[colorlinks=true,linkcolor=blue,citecolor=blue]{hyperref}
\newcommand{\T}{\mathbb{T}}
\newcommand{\Z}{\mathbb{Z}}
\newcommand{\R}{\mathbb{R}}
\newcommand{\C}{\mathbb{C}}
\newcommand{\eps}{\mathfrak{e}}
\newcommand{\Dt}{\widetilde D}

{\bf}{\it}
\newtheorem{theorem}{Theorem}[section]
\newtheorem{lemma}[theorem]{Lemma}
\newtheorem{corollary}[theorem]{Corollary}

\newtheorem{definition}[theorem]{Definition}
\newtheorem{proposition}[theorem]{Proposition}
\newtheorem{remark}[theorem]{Remark}

\begin{document}

\title[Three particles with two infinitely heavy ones on $\mathbb Z^d$]{Discrete spectrum, eigenvalue asymptotics and thresholds
of a three-particle Schr\"odinger operator with two infinitely heavy particles on $\mathbb Z^d$}

\author[Z. Muminov, Sh. Lakaev, V. Aktamova]{Zahriddin Muminov$^{1,2*}$, Shukhrat Lakaev$^{3**}$ and Vasila Aktamova$^{4***}$}
\address{$^1$National Pedagogical University of Uzbekistan,  Tashkent, 100185, Uzbekistan}
\address{$^2$Romanovskii Institute of Mathematics, Tashkent, 100174 Uzbekistan}
\address{$^3$Academy of Public Policy and Administration under the President of the Republic of Uzbekistan, Tashkent, 100066 Uzbekistan}
\address{$^4$Samarkand state university of veterinary medicine, livestock and biotechnologies, Samarkand, 140103 Uzbekistan}

\email{$^{*}\!$ zimuminov@gmail.com}
\email{$^{**}\!$ shlakaev@mail.ru }
\email{$^{***}\!$
vasilaaktamova@gmail.com}

\begin{abstract}
We study the discrete Schr\"odinger operator $H(K)$ of a system of three particles on the lattice $\mathbb Z^d$, two of
which are infinitely heavy, interacting through zero-range pair potentials. The eigenvalue problem reduces to a family of
two-centre problems for the light particle, indexed by the separation of the heavy particles. For $d\ge3$ we give an explicit partition of
the plane of the light--heavy coupling constants $(\mu_1,\mu_2)$ into six sets and describe the eigenvalues of $H(K)$ in
each of them. In four of these sets $H(K)$ has infinitely many eigenvalues, which accumulate at isolated points of the
essential spectrum. We find the exact rate of accumulation and show that the number of eigenvalues at distance greater
than $\varepsilon$ from an accumulation point grows like $|\ln\varepsilon|^d$; on the boundary of these sets the eigenvalues
may instead accumulate at the threshold $0$, polynomially fast. We also show that threshold resonances occur only for
$d=3,4$. The proofs rest on properties of the lattice Green function of the light particle. We also correct several
statements of earlier papers on this model.
\end{abstract}



\maketitle

\section*{Introduction}

Systems of three quantum particles have always attracted attention in physics and mathematics, because they show effects
that have no counterpart for two particles. The best known of them is the Efimov effect \cite{efimov71}: a system of three
particles interacting through short-range potentials may have infinitely many bound states, accumulating at the threshold
of the essential spectrum, even though none of the two-particle subsystems has a bound state. The effect was observed in
an ultracold gas of caesium atoms \cite{nature}. Its rigorous mathematical treatment goes back to Yafaev \cite{Ya74}, and
the asymptotics of the number of Efimov eigenvalues was found by Sobolev \cite{So93} and Tamura \cite{Ta91}. For discrete
Schr\"odinger operators, the lattice counterparts of the continuous ones, the Efimov effect and the asymptotics of the
discrete spectrum were established in \cite{lakaev93,LM03,AL03,ALM-04-Puan}.

Lattice Schr\"odinger operators appear naturally as models of few-body systems in solid-state physics and in optical
lattices \cite{mattis86,mogilner91}. In these models the kinetic energy is bounded and the essential spectrum may have gaps,
so that bound states can also exist above the essential spectrum; for instance, repulsively bound pairs of atoms have been
observed in optical lattices \cite{WTLD06}. The essential and the discrete spectra of lattice two- and three-particle
operators have been studied by many authors; see, e.g.,
\cite{rabinovich2006,rosenblum2009,muminov2011,isozaki2011,ando2016,lakaev2016,lakaev2017,complex2021,hiroshima2022,holmatov2022,korotyaev2022,MR15,KK23,LAK26}
and the references therein. In particular, the HVZ-type description of the essential spectrum in terms of the channel
operators is available for lattice operators \cite{ALM-04-Puan,albeverio2007,KhM2018}.

Among three-particle systems, those consisting of two heavy particles and one light particle play a special role in
physics \cite{BH06,NE17}. In the Born--Oppenheimer picture the fast light particle creates an effective interaction between
the slow heavy particles, and for resonant interactions this interaction decays like $R^{-2}$, which gives a transparent
explanation of the Efimov effect \cite{FRS79}. Since the ratio of consecutive Efimov levels decreases as the mass ratio
grows, Efimov states were observed in heavy--light mixtures of caesium and lithium atoms \cite{PULCKW14,TJJWC14}. In the
limit of infinitely heavy particles they do not move at all, and the problem becomes considerably simpler; this limit is
the subject of the present paper.

We consider the Hamiltonian $H$ of a system of three particles on the lattice $\Z^d$, two of which have infinite mass,
$m_1=m_2=\infty$, while the third has a finite mass $m_3$. The particles interact through zero-range pair potentials with
coupling constants $\mu_1,\mu_2$ (between the light particle and the heavy ones) and $\mu_3$ (between the heavy particles),
which may have any sign. As usual, $H$ is decomposed into a direct integral of the fiber operators $H(K)$ over the total
quasi-momentum $K\in\T^d$, and the study of the spectrum of $H$ is reduced to that of $H(K)$. This model was considered
for $d=1$ in \cite{MuAl12,MuAl15,MA24Lob}, where all real couplings and the eigenvalues above the essential spectrum were
treated in \cite{MA24Lob}; for two identical bosons and a fermion on $\Z$ in \cite{MuAk24}; for $d=2$ in \cite{muminov2022}; and
for $d=3$ in \cite{MA-CAOT}, where the discrete spectrum and the threshold phenomena were described. The asymptotics of the
eigenvalues for $d=1$ was obtained in \cite{Al23}, where the explicit form of the Green function in one dimension was used.

Although the model has been studied in some detail, the following cases have not been treated so far:
\begin{enumerate}
\item[(1)] dimensions $d\ge4$;
\item[(2)] couplings $\mu_1,\mu_2$ of arbitrary sign for $d\ge3$ (only attractive interactions were considered in
\cite{MA-CAOT});
\item[(3)] the asymptotics of the number of eigenvalues, i.e.\ of their counting function, in any dimension.
\end{enumerate}
The aim of this paper is to fill these gaps by a unified treatment valid in arbitrary dimension $d$.

The structure of the model is transparent. Since the heavy particles do not move, the eigenvalue problem for $H(K)$ splits
according to the separation $n\in\Z^d$ of the heavy particles. For $n\ne0$ the light particle moves in the field of two
point impurities placed at $0$ and $n$, i.e.\ it is governed by a rank-two perturbation of the lattice Laplacian, and a
number $z<0$ is an eigenvalue of this two-centre problem if and only if
\[
\Dt_n(z)=\bigl(1-\mu_1G_0(z)\bigr)\bigl(1-\mu_2G_0(z)\bigr)-\mu_1\mu_2\,G_n(z)^2=0,\qquad
G_n(z)=\frac{1}{(2\pi)^d}\int_{\T^d}\frac{e^{i(n,t)}\,dt}{\eps_3(t)-z},
\]
where $G_n$ is the lattice Green function of the light particle (Lemma~\ref{main-lemma}). The separation $n=0$ contributes
only the eigenvalue $\eta$ of the restriction of $H(K)$ to the functions of $p+q$ (Lemma~\ref{lemma_11}). As $|n|\to\infty$
the impurities decouple, and the eigenvalues tend to the single-impurity levels $z_1^0,z_2^0$. Since the heavy particles do
not move, these levels are eigenvalues of infinite multiplicity of the channel operators, i.e.\ \emph{isolated points of the
essential spectrum} (Lemma~\ref{lemma_4}). Hence $H(K)$ may have infinitely many eigenvalues, accumulating at points which
may lie in a gap of the essential spectrum or inside it. We emphasize that the origin of these eigenvalues is the
infinite number of separations $n$, not a three-body mechanism such as the Efimov effect; what makes the model interesting
is that its spectrum can be described completely and explicitly, and that the answers are governed by fine properties of
the lattice Green function.

Accordingly, a substantial part of the paper is devoted to $G_n(z)$. We show that $G_n$ is absolutely monotonic in $z<0$,
that among all $n\ne0$ it is maximal exactly at the nearest neighbours $\pm e_j$, with
$G_{e_1}(z)=G_0(z)-\frac{m_3}{d}\bigl(1+zG_0(z)\bigr)$ (Lemma~\ref{lem:unit}), and we recall its asymptotics as $|n|\to\infty$:
power-like decay at $z=0$ for $d\ge3$ (Theorem~\ref{thm:asym0}) and the Ornstein--Zernike exponential decay for $z<0$
\cite{MYa2012,MS22} (Theorem~\ref{thm:asymz}).

For the discrete spectrum we use the following observation: for a fixed $z<0$, the couplings $(\mu_1,\mu_2)$ for which
$\Dt_n(z)=0$ form a hyperbola, and as $z$ increases this hyperbola moves monotonically (Lemma~\ref{lem:mugamma}). Following
it, we obtain the number and the location of the zeros of $\Dt_n$ for all real couplings (Lemma~\ref{G_Region_}), and
consequently a partition of the $(\mu_1,\mu_2)$-plane into six explicit sets, bounded by the line $\mu_1+\mu_2=\mu_0$, the lines
$\mu_\alpha=\mu_0$ and a hyperbola, in each of which the eigenvalues of $H(K)$ are described completely
(Theorem~\ref{main_theorem}). Here $\mu_0$ is the critical coupling of the two-particle subsystems. In four of the six sets
$H(K)$ has infinitely many eigenvalues. This argument is shorter than the case analysis of \cite{MA-CAOT} and works in all
dimensions and for couplings of any sign; by a spectral reflection symmetry it also describes the eigenvalues above the
essential spectrum (Proposition~\ref{prop:sym}).

Our main new results concern the asymptotics of the infinitely many eigenvalues. We show that the distance from $z_n$ to
the accumulation point $z_1^0$ behaves like $C\,G_n(z_1^0)^2$ if $\mu_1\ne\mu_2$ and like $C\,G_n(z_1^0)$ if $\mu_1=\mu_2$, with
explicit constants (Theorem~\ref{thm:rate}). Combined with the Ornstein--Zernike asymptotics, this shows that the number of
eigenvalues below $z_1^0-\varepsilon$ satisfies
\[
N(\varepsilon)\sim\mathrm{vol}(B_{a_1})\Bigl(\frac{|\ln\varepsilon|}{2}\Bigr)^d,\qquad \varepsilon\to0^+,
\]
where $B_a$ is the unit ball of the Ornstein--Zernike decay norm (Theorem~\ref{thm:count}); for $\mu_1=\mu_2$ the factor
$\frac12$ disappears. This should be compared with the growth $|\ln\varepsilon|$ in the Efimov effect. On the boundary line
$\mu_1=\mu_0$ the eigenvalues accumulate at the threshold $0$ of the essential spectrum, but only polynomially fast; for
instance, $|z_n|\asymp|n|^{-4}$ for $d=3$, and their number below $-\varepsilon$ grows like a power of $1/\varepsilon$
(Theorem~\ref{thm:rateL}). For $d=1$ and $\mu_1\neq\mu_2$ the rate agrees with \cite{Al23}; the counting function is new.

Finally, we study the thresholds. On the hyperbolas $\Gamma_n$ which separate the regions, the threshold $0$ may be a
threshold eigenvalue or a threshold resonance. We show that the answer depends on the dimension: for $d=3,4$, the
threshold $0$ is a threshold eigenvalue only at the vertices $\mu_1=\mu_2=1/(G_0(0)-G_n(0))$ of the hyperbolas and a threshold
resonance at all other points of them, while for $d\ge5$ it is always a threshold eigenvalue
(Theorems~\ref{main_theorem_2} and~\ref{thm:thr}). For $d=1,2$ the Green function is unbounded at $0$, so that there are no
threshold phenomena at $0$ (Remark~\ref{rem:d12}).

In the course of this work we found several inaccuracies in the earlier papers on this model, which we correct here; see
Remark~\ref{rem:corrections}, Remark~\ref{rem:aliev} and the remark after Theorem~\ref{main_theorem_2}. In particular, the
separation $n=0$ does not produce an eigenvalue of $H(K)$ in the orthogonal complement of the functions of $p+q$, the
threshold multiplicities in \cite[Theorem~6.3]{MA-CAOT} have to be modified, and for equal couplings the eigenvalues
converge exponentially fast, not polynomially as stated in \cite[Theorem~1]{Al23}.

The plan of the paper is as follows. In Section~\ref{sec:aniqla_dsho} we recall the model, the two-particle operators and
the essential spectrum of $H(K)$. Section~\ref{sec:green} is devoted to the properties of the Green function $G_n(z)$, and
Section~\ref{sec:asymz} to its asymptotics for $z<0$. In Section~\ref{section_4} we describe the discrete spectrum of $H(K)$
and its symmetries. The asymptotics of the infinitely many eigenvalues is studied in Section~\ref{sec:asev}, and the
threshold eigenvalues and resonances in Sections~\ref{sec:thr} and~\ref{sec:thr5}. Section~\ref{sec:num} contains a numerical
illustration.

Throughout the paper we use the following notation: $\Z^d$ is the $d$-dimensional integer lattice,
$\T^d=\R^d/(2\pi\Z)^d=(-\pi,\pi]^d$ is the $d$-dimensional torus (the dual group of $\Z^d$, i.e.\ the first Brillouin zone)
equipped with the Haar measure, $(\cdot,\cdot)$ and $|\cdot|$ are the Euclidean inner product and norm, $e_1,\dots,e_d$ are the
standard unit vectors of $\Z^d$, and $\alpha,\beta,\gamma\in\{1,2,3\}$ denote pairwise different indices.

\section{The model and its essential spectrum}\label{sec:aniqla_dsho}

\subsection{The Hamiltonian}
Consider three quantum particles on $\Z^d$ with masses $m_1,m_2,m_3$, interacting through zero-range pair potentials. In the
coordinate representation the Hamiltonian acts in $\ell^2((\Z^d)^3)$ as
\begin{gather*}
 \widehat H=-\frac1{2m_1}\hat\Delta_{x_1}-\frac1{2m_2}\hat\Delta_{x_2}-\frac1{2m_3}\hat\Delta_{x_3}
-\sum_{\alpha=1}^3\mu_\alpha\,\delta_{x_\beta,x_\gamma},\\
\qquad (\hat\Delta\psi)(x)=\sum_{j=1}^d\bigl(\psi(x+e_j)+\psi(x-e_j)\bigr)-2d\,\psi(x),\quad \psi\in \ell^2((\Z^d)^3),
\end{gather*}
where $\{\alpha,\beta,\gamma\}=\{1,2,3\}$ and $\mu_\alpha\in\R$ is the coupling constant of the pair $\{\beta,\gamma\}$ ($\mu_\alpha>0$
means attraction). After the Fourier transform, the symbol of
\[
 -\frac1{2m_\alpha}\hat\Delta
\]
 is $\eps_\alpha=\mathfrak{e}/m_\alpha$,
\begin{equation}\label{eps_function}
\mathfrak{e}(p)=\sum_{j=1}^d\bigl(1-\cos p^{(j)}\bigr),\qquad p=(p^{(1)},\dots,p^{(d)})\in\T^d .
\end{equation}
Since $\widehat H$ commutes with the simultaneous translations of the three particles, it decomposes into a direct integral
of fiber operators $H(K)$ over the total quasi-momentum $K\in\T^d$ \cite[Thm.~XIII.85]{RSIV}, \cite{ALM-04-Puan,albeverio2007}.
In the coordinates $(p,q)=(p_1,p_2)$, $p_3=K-p-q$, the operator $H(K)$ acts in $L^2((\T^d)^2)$ as
$$
H(K)=H_0(K)-V_1-V_2-V_3,
$$
 where $H_0(K)$ is multiplication by
$$
E(K;p,q)=\eps_1(p)+\eps_2(q)+\eps_3(K-p-q),\quad p,q\in \T^d,
$$
and
\begin{equation}\label{potential}
\begin{gathered}
(V_1 f)(p,q)=\frac{\mu_1}{(2\pi)^d}\int_{\mathbb{T}^d}f(p,t)\,dt,\qquad
(V_2 f)(p,q)=\frac{\mu_2}{(2\pi)^d}\int_{\mathbb{T}^d}f(t,q)\,dt,\\
(V_3 f)(p,q)=\frac{\mu_3}{(2\pi)^d}\int_{\mathbb{T}^d}f(t,p+q-t)\,dt,\quad f\in L^2((\T^d)^2).
\end{gathered}
\end{equation}
\emph{From now on $m_1=m_2=\infty$}, so that $\eps_1=\eps_2=0$ and $H_0(K)$ is multiplication by $\eps_3(K-p-q)$.
This reduction is described in detail in \cite[Sect.~2]{MA-CAOT} for $d=3$ and in \cite[Sect.~2]{MA24Lob} for $d=1$;
it does not depend on $d$.

\subsection{Two-particle operators and the essential spectrum}\label{sec:ess}
Put
\[
G_0(z)=\frac1{(2\pi)^d}\int_{\T^d}\frac{dt}{\eps_3(t)-z},\qquad \Delta_\alpha(z)=1-\mu_\alpha G_0(z),\qquad z\in\C\setminus[0,2d/m_3],
\]
and
$$
\mu_0=1/G_0(0)\quad \mbox{for}\quad  d\ge3
$$
(the integral converges by \eqref{eq:Ebound} below), $\mu_0=0$ for $d=1,2$. For
$\alpha=1,2$ the two-particle operator of the pair $\{3,\beta\}$ ($\beta\ne\alpha$), at quasi-momentum $k$, is unitarily equivalent to
$h_\alpha=\eps_3-\mu_\alpha v$ on $L^2(\T^d)$, where $(vf)(p)=(2\pi)^{-d}\int_{\T^d}f$; it does not depend on $k$, because the
heavy particle does not move. By the Birman--Schwinger principle, $z\notin[0,2d/m_3]$ is an eigenvalue of $h_\alpha$ iff
$\Delta_\alpha(z)=0$. The pair of heavy particles has the operator $-\mu_3v$ with the eigenvalue $-\mu_3$.

\begin{lemma}\label{lemma_discrete}
Let $\alpha=1,2$.
\begin{itemize}
\item If $\mu_\alpha>\mu_0$, then $h_\alpha$ has a unique eigenvalue $z_\alpha^0\in(-\infty,0)$, and it is simple.
\item If $\mu_\alpha<-\mu_0$, then $h_\alpha$ has a unique eigenvalue $\hat z_\alpha^0\in(2d/m_3,\infty)$, it is simple, and
$$
\hat z_\alpha^0=\frac{2d}{m_3}-z^0(-\mu_\alpha),
$$ where $z^0(\mu)$ is the zero of $1-\mu G_0$ in $(-\infty,0)$.
\item If $|\mu_\alpha|\le\mu_0$, then $h_\alpha$ has no eigenvalues.
\end{itemize}
\end{lemma}

\begin{proof}
On $(-\infty,0)$, $G_0$ is positive and strictly increasing, $G_0(-\infty)=0$ and $G_0(0^-)=1/\mu_0$ ($=+\infty$ for
$d=1,2$). Hence $\Delta_\alpha$ has a zero in $(-\infty,0)$ iff $\mu_\alpha>\mu_0$, and it is unique and simple. Since
$\eps_3(t+\bar\pi)=\frac{2d}{m_3}-\eps_3(t)$ with $\bar\pi=(\pi,\dots,\pi)$, we have $G_0(\frac{2d}{m_3}-w)=-G_0(w)$, which gives the zeros
in $(2d/m_3,\infty)$.
\end{proof}

Put $\Lambda_\alpha=\{z_\alpha^0\}$ if $\mu_\alpha>\mu_0$, $\Lambda_\alpha=\{\hat z_\alpha^0\}$ if $\mu_\alpha<-\mu_0$, and $\Lambda_\alpha=\varnothing$
otherwise ($\alpha=1,2$). The channel operators $H_\alpha(K)=H_0(K)-V_\alpha$ are direct integrals of the two-particle
operators shifted by the kinetic energy of the remaining particle, which gives the following lemma (cf.\
\cite[Lemma~3.4]{MA-CAOT}).

\begin{lemma}\label{chan_spectr}
For every $K\in \mathbb{T}^d$,
\[
\sigma(H_\alpha(K))=\Lambda_\alpha\cup \Bigl[0,\frac{2d}{m_3}\Bigr]\ \ (\alpha=1,2),\qquad
\sigma(H_3(K))=\Bigl[-\mu_3, \frac{2d}{m_3}-\mu_3\Bigr] \cup \Bigl[0,\frac{2d}{m_3}\Bigr].
\]
The points of $\Lambda_\alpha$ are eigenvalues of $H_\alpha(K)$ of infinite multiplicity.
\end{lemma}

\begin{lemma}[HVZ theorem \cite{KhM2018,ALM-04-Puan,albeverio2007}]\label{lemma_1}
For every $K\in \mathbb{T}^d$, $\sigma_{ess}(H(K))=\sigma(H_1(K))\cup\sigma(H_2(K))\cup \sigma(H_3(K))$.
\end{lemma}

\begin{lemma}\label{lemma_4}
For all $\mu_1,\mu_2,\mu_3\in\R$ and $K\in\T^d$,
\begin{equation*}
\sigma_{ess}(H(K))=\left [0,\frac{2d}{m_3}\right ]\cup \left [-\mu_3, \frac{2d}{m_3}-\mu_3\right ]\cup\Lambda_1\cup\Lambda_2 .
\end{equation*}
\end{lemma}

Thus, unlike the case of finite masses, the essential spectrum contains the \emph{isolated points} $z_1^0,z_2^0$ (if
$\mu_\alpha>\mu_0$). The rest of the paper is about the eigenvalues of $H(K)$ outside this set.

\section{Properties of the Green function}\label{sec:green}
\subsection{\texorpdfstring{$G_n(z)$ is the Green function of $\hat h_0$}{G\_n(z) is the Green function of h\_0}}\label{sec:kernel}
The kinetic energy of the light particle is $\hat h_0=-\frac1{2m_3}\hat\Delta$ on $\ell^2(\Z^d)$, with $\hat\Delta$ as in
Section~\ref{sec:aniqla_dsho}, i.e.
\begin{equation}\label{eq:symbol}
(\hat h_0\psi)(x)=\frac1{2m_3}\Bigl(2d\,\psi(x)-\sum_{j=1}^d\bigl(\psi(x+e_j)+\psi(x-e_j)\bigr)\Bigr),\qquad \psi\in\ell^2(\Z^d).
\end{equation}
We use the unitary Fourier transform
$(\mathcal F\psi)(t)=(2\pi)^{-d/2}\sum_{x\in\Z^d}\psi(x)e^{i(x,t)}$, $t\in\T^d$. The \emph{Green function} of $\hat h_0$ is
\begin{equation}\label{Green_func}
G_n(z) = \frac{1}{(2\pi )^d}\int_{\mathbb{T}^d}\frac{e^{i(n,t)}}{\eps_3(t)-z}\,dt,\qquad n\in\Z^d,\ z\in\C\setminus[0,2d/m_3].
\end{equation}
We shall often use the elementary bounds
\begin{equation}\label{eq:Ebound}
\frac{2}{\pi^2}|t|^2\le \mathfrak{e}(t)\le\frac 12|t|^2,\qquad t\in \mathbb{T}^d=(-\pi,\pi]^d ,
\end{equation}
which follow from $\frac{2}{\pi^2}s^2\le1-\cos s\le\frac{s^2}2$ for $|s|\le\pi$. In particular, $1/\mathfrak{e}\in L^1(\T^d)$ iff $d\ge3$, and
$1/\mathfrak{e}\in L^2(\T^d)$ iff $d\ge5$.

\begin{proposition}\label{prop:kernel}
Let $z\in\C\setminus[0,2d/m_3]$. Then the following assertions hold.
\begin{enumerate}
\item[(i)] The operator $\mathcal F\hat h_0\mathcal F^{-1}$ is the multiplication operator by the function $\eps_3$ in
$L^2(\T^d)$. Hence $\sigma(\hat h_0)=[0,2d/m_3]$.
\item[(ii)] The kernel of the resolvent of $\hat h_0$ is $(\hat h_0-z)^{-1}(x,y)=G_{x-y}(z)$, $x,y\in\Z^d$.
\item[(iii)] $G(z)=(G_n(z))_{n\in\Z^d}\in\ell^2(\Z^d)$, $G_n(z)\to0$ as $|n|\to\infty$, and
\begin{equation}\label{eq:fund}
\frac1{2m_3}\Bigl(2d\,G_n(z)-\sum_{j=1}^d\bigl(G_{n+e_j}(z)+G_{n-e_j}(z)\bigr)\Bigr)-z\,G_n(z)=\delta_{n,0},\qquad n\in\Z^d .
\end{equation}
\item[(iv)] If $d\ge3$, then the limit
\[
G_n(0):=\lim_{z\to0^-}G_n(z)=\frac1{(2\pi)^{d}}\int_{\mathbb{T}^d}\frac{e^{i(n,t)}}{\eps_3(t)}\,dt
\]
exists for every $n\in\Z^d$, $G_n(0)\to0$ as $|n|\to\infty$, and \eqref{eq:fund} holds with $z=0$.
\end{enumerate}
\end{proposition}

\begin{proof}
(i) Let $\psi\in\ell^2(\Z^d)$ be finitely supported. Then
\[
\mathcal F\bigl(\psi(\cdot\pm e_j)\bigr)(t)=e^{\mp it_j}(\mathcal F\psi)(t),\qquad j=1,\dots,d,
\]
and hence
\[
(\mathcal F\hat h_0\psi)(t)=\frac1{2m_3}\Bigl(2d-2\sum_{j=1}^d\cos t_j\Bigr)(\mathcal F\psi)(t)=\eps_3(t)(\mathcal F\psi)(t).
\]
Since $\hat h_0$ is bounded and $\mathcal F$ is unitary, by density this equality holds on the whole space $\ell^2(\Z^d)$. The
spectrum of the multiplication operator by the continuous function $\eps_3$ coincides with its range, i.e. with the
segment $[0,2d/m_3]$.

(ii) By (i), $(\hat h_0-z)^{-1}=\mathcal F^{-1}(\eps_3-z)^{-1}\mathcal F$. Since
$$
(\mathcal F\delta_y)(t)=(2\pi)^{-d/2}e^{i(y,t)}$$ and
$$(\mathcal F^{-1}g)(x)=(2\pi)^{-d/2}\int_{\T^d}g(t)e^{-i(x,t)}\,dt,
$$ we obtain
\[
\bigl((\hat h_0-z)^{-1}\delta_y\bigr)(x)=\frac1{(2\pi)^d}\int_{\T^d}\frac{e^{i(y-x,t)}}{\eps_3(t)-z}\,dt=G_{y-x}(z)=G_{x-y}(z),
\]
where the last equality follows from the evenness of $\eps_3$ (substitute $t\mapsto-t$).

(iii) By (ii), $G(z)=(\hat h_0-z)^{-1}\delta_0\in\ell^2(\Z^d)$, and hence $G_n(z)\to0$ as $|n|\to\infty$. Moreover, the equality
$(\hat h_0-z)G(z)=\delta_0$, written coordinatewise, is \eqref{eq:fund}.

(iv) Let $d\ge3$. For $z<0$ we have $\eps_3(t)-z\ge\eps_3(t)$, and hence
\[
\Bigl|\frac{e^{i(n,t)}}{\eps_3(t)-z}\Bigr|\le\frac1{\eps_3(t)} ,
\]
where the function $1/\eps_3$ is integrable on $\T^d$ by \eqref{eq:Ebound}. Therefore, the dominated convergence theorem
gives the existence of the limit $G_n(0)$ and the integral formula for it. Since $1/\eps_3\in L^1(\T^d)$, the
Riemann--Lebesgue lemma gives $G_n(0)\to0$ as $|n|\to\infty$. Finally, each equation in \eqref{eq:fund} contains only
finitely many terms, and passing to the limit $z\to0^-$ we obtain \eqref{eq:fund} with $z=0$.
\end{proof}

  \subsection{\texorpdfstring{A Bessel representation of $G_n(z)$}{A Bessel representation of G\_n(z)}}
 Further, throughout this section $z<0$, or $z\le 0$ if $d\ge 3$, and $a=m_3|z|\ge 0$.

\begin{lemma}\label{lem:bessel}
Let $z<0$. Then for every $n=(n_1,\dots, n_d)\in\Z^d$,
\begin{equation}\label{eq:bessel}
G_n(z)=m_3\int_0^\infty e^{m_3sz}\prod_{j=1}^d \bigl(e^{-s}I_{n_j}(s)\bigr)\,ds ,
\end{equation}
where $I_l$, $l\in\Z$, is the modified Bessel function of the first kind,
\[
I_l(s) = i^{-l} J_l(is) = \sum_{k=0}^{\infty} \frac{1}{k!\,\Gamma(l+k+1)} \Bigl(\frac{s}{2}\Bigr)^{2k+l},\qquad I_{-l}=I_l .
\]
Consequently, the following assertions hold.
\begin{enumerate}
\item[(a)] $G_n$ is a positive and absolutely monotonic function on $(-\infty,0)$, i.e. all its derivatives are positive
there.
\item[(b)] $G_0(z)\geq G_n(z)$, with strict inequality for $n\neq0$. Moreover, for $n\neq0$,
\[
\frac{d^{k}G_0(z)}{dz^k}-\frac{d^{k}G_n(z)}{dz^k}>0,\qquad k=0,1,2,\dots
\]
\item[(c)] $G_n(z)$ depends only on the orbit $B_dn$ of $n$ under the hyperoctahedral group $B_d$ (permutations and sign
changes of the coordinates). In particular, $G_{-n}=G_n$, and for $n\ne0$ the orbit $B_dn$ contains at least $2d$ points.
\end{enumerate}
\end{lemma}

\begin{proof}
For $z<0$ we have $\eps_3(t)-z=\frac1{m_3}\bigl(d+a-\sum_{j=1}^d\cos t_j\bigr)$ with $d+a-\sum_{j=1}^d\cos t_j\ge a>0$. Therefore,
the Laplace transform gives
\begin{equation}\label{lap_resolvent}
\frac1{\eps_3(t)-z}=m_3\int_0^\infty e^{-s(d-m_3z)}\, e^{s \sum_{j=1}^{d}\cos t_j}\,ds,\qquad z<0 .
\end{equation}
Inserting \eqref{lap_resolvent} into \eqref{Green_func}, we obtain
\[
G_n(z) = \frac{m_3}{(2\pi )^d}\int_{\mathbb{T}^d} e^{i(n,t)}
\Big( \int_0^\infty e^{-s(d-m_3z)} e^{s \sum_{j=1}^{d}\cos t_j}ds\Big)dt .
\]
The integrand is absolutely integrable on $\T^d\times(0,\infty)$, since
\[
\frac{1}{(2\pi)^d}\int_{\T^d}\int_0^\infty e^{-s(d+a)}e^{s\sum_{j=1}^d\cos t_j}\,ds\,dt=\frac1{m_3}\,G_0(z)<\infty .
\]
Hence, by Fubini's theorem we can change the order of integration. By the Jacobi--Anger expansion \cite{DLMF}
\[
e^{u\cos \theta}=\sum_{l=-\infty}^{\infty} e^{il\theta} I_l(u)
\]
and the identity \cite[10.32.3]{DLMF}, \cite[\S2.2]{Wat44}
\[
\frac{1}{2\pi} \int_{\mathbb{T}} e^{il\theta}\, e^{u \cos \theta}\,d\theta=I_l(u),
\]
the integral over $\T^d$ factorizes, and we obtain \eqref{eq:bessel} (see also \cite{MYa2012,MS22}).

(a) The equality
\[
I_l(s)=\frac1\pi\int_0^\pi e^{s\cos\theta}\cos(l\theta)\,d\theta
\]
gives $0<I_l(s)\le I_0(s)\le e^s$ for $s>0$, i.e. $0<e^{-s}I_l(s)\le1$. Thus, the integrand in \eqref{eq:bessel} is positive
for $s>0$. Moreover, for every $k\ge0$ and every $z_*<0$, the function $s^ke^{m_3z_*s}$ is integrable on $(0,\infty)$ and
dominates $s^k e^{m_3zs}$ for $z\le z_*$. Hence, we may differentiate under the integral sign, and obtain
\begin{equation}\label{der_G_n}
\frac{d^{k}G_n(z)}{dz^k}=m_3^{k+1}\int_0^\infty s^k e^{m_3 z s}\prod_{j=1}^d \bigl(e^{-s}I_{n_j}(s)\bigr)\,ds>0,
\qquad k=0,1,2,\dots
\end{equation}
Thus, $G_n$ is positive and absolutely monotonic on $(-\infty,0)$. In particular, each derivative $G_n^{(k)}$ is strictly
increasing on $(-\infty,0)$.

(b) For $l\neq0$ and $s>0$ we have the strict inequality
\[
I_0(s)-I_l(s)=\frac1\pi\int_0^\pi e^{s\cos\theta}\bigl(1-\cos(l\theta)\bigr)\,d\theta>0 .
\]
Let $n\neq0$. Then $0<I_{n_j}(s)\le I_0(s)$ for all $j$, with strict inequality for at least one $j$, and hence
$$
\prod_{j=1}^dI_{n_j}(s)<I_0(s)^d\quad \mbox{for}\quad s>0.
$$
 Therefore, \eqref{der_G_n} gives
\[
\frac{d^{k}G_0(z)}{dz^k}-\frac{d^{k}G_n(z)}{dz^k}=m_3^{k+1}\int_0^\infty s^ke^{m_3zs}e^{-ds}\Bigl(I_0(s)^d-\prod_{j=1}^dI_{n_j}(s)\Bigr)ds>0
\]
for $k=0,1,2,\dots$

(c) The right-hand side of \eqref{eq:bessel} is symmetric with respect to permutations of $n_1,\dots,n_d$, and, by the
identity $I_{-l}=I_l$, it does not change under sign changes of the coordinates. Finally, if $n\neq0$ has exactly $k\ge1$
non-zero coordinates, then the orbit $B_dn$ contains at least $\binom dk2^k\ge2d$ points.
\end{proof}

\subsection{Monotonicity of Green function}

\begin{lemma}\label{lem:unit}
Let $z<0$, or $z\le 0$ if $d\ge 3$, and let $j_0\in \{1,\dots,d\}$.

{\rm (i)} For every $n=(n_1,\dots,n_d)\in\Z^d$ with $n_{j_0}\geq 0$,
\begin{equation}\label{eq:step}
G_{n+e_{j_0}}(z)<G_n(z).
\end{equation}

{\rm (ii)} For all $n\in\Z^d\setminus\{0,\pm e_1,\dots,\pm e_d\}$ and $j=1,\dots,d$,
\begin{equation}\label{eq:step2}
G_n(z)<G_{e_j}(z),
\end{equation}
while $G_{\pm e_k}(z)=G_{e_j}(z)$ for all $j,k$, and $G_0(z)>G_{e_j}(z)$.

{\rm (iii)} The equality
\[
\max_{n\neq 0}G_n(z)=G_{e_1}(z)=G_0(z)-\frac{m_3}{d}\bigl(1+zG_0(z)\bigr)
\]
holds, and the maximum is attained exactly at the $2d$ points $\pm e_1,\dots,\pm e_d$. In particular, for $d\ge 3$,
\[
\max_{n\ne 0}G_n(0)=G_{e_1}(0)=\frac{1}{\mu_0}-\frac{m_3}{d}.
\]
\end{lemma}

\begin{proof}
By Lemma~\ref{lem:bessel}(c), $G_n(z)$ is invariant under permutations and sign changes of the coordinates of $n$. We put
$a=m_3|z|\ge0$. Multiplying \eqref{eq:fund} by $2m_3$, we obtain
\begin{equation}\label{eq:LD0}
(2d+2a)\,G_n-\sum_{j=1}^d\bigl(G_{n+e_j}+G_{n-e_j}\bigr)=2m_3\,\delta_{n,0},\qquad n\in\Z^d .
\end{equation}
Moreover, by Proposition~\ref{prop:kernel}(iii),(iv), in all cases under consideration $G_n(z)\to0$ as $|n|\to\infty$.

(i) Let $\Pi=\{n\in\Z^d:\ n_{j_0}\ge0\}$, and let $R$ be the reflection with respect to the hyperplane $n_{j_0}=-\frac12$, i.e.
\[
Rn=n-(2n_{j_0}+1)e_{j_0},\qquad (Rn)_{j_0}=-1-n_{j_0},
\]
and the other coordinates of $n$ are unchanged. The map $R$ is an involution, it maps $\Pi$ onto $\Z^d\setminus\Pi$, and it maps
the set of neighbours of $n$ onto the set of neighbours of $Rn$. Changing the sign of the $j_0$-th coordinate of $Rn$, we get
$n+e_{j_0}$, and hence $G_{Rn}=G_{n+e_{j_0}}$.

We put $D_n=G_n-G_{Rn}$, $n\in\Z^d$. Then $D_{Rn}=-D_n$, $D_n\to0$ as $|n|\to\infty$, and \eqref{eq:step} means that $D>0$ on
$\Pi$. Since $Rn\neq0$ for $n\in\Pi$, the difference of \eqref{eq:LD0} at $n$ and at $Rn$ gives
\begin{equation}\label{eq:LD}
(2d+2a)D_n-\sum_{j=1}^d\bigl(D_{n+e_j}+D_{n-e_j}\bigr)=2m_3\delta_{n,0}\ \ge0,\qquad n\in\Pi .
\end{equation}

\emph{The inequality $D\ge0$ on $\Pi$.} Suppose that $\tau=\inf_\Pi D<0$. Since $D_n\to0$ as $|n|\to\infty$, the infimum is
attained at some point $n^*\in\Pi$. The neighbours of $n^*$ in $\Pi$ satisfy $D\ge\tau$. At most one neighbour of $n^*$ lies
outside $\Pi$, namely $n^*-e_{j_0}=Rn^*$ if $n^*_{j_0}=0$, and there $D=-\tau>\tau$. Hence the sum in \eqref{eq:LD} at $n^*$ is
not less than $2d\tau$, and \eqref{eq:LD} gives
\[
0\le(2d+2a)\tau-2d\tau=2a\tau .
\]
If $a>0$, this contradicts $\tau<0$. If $a=0$, then all the inequalities above are equalities. Hence all neighbours of $n^*$
lie in $\Pi$ and $D=\tau$ at each of them. Repeating this argument along nearest-neighbour paths in $\Pi$, we obtain
$D\equiv\tau$ on $\Pi$, which contradicts $D_n\to0$.

\emph{The inequality $D>0$ on $\Pi$.} Let $D_{n^*}=0$ for some $n^*\in\Pi$. Then, by \eqref{eq:LD}, the sum of the values of
$D$ at the neighbours of $n^*$ equals $-2m_3\delta_{n^*,0}\le0$. On the other hand, each of these values is non-negative: in
$\Pi$ by the previous step, and outside $\Pi$ it equals $-D_{n^*}=0$. Hence $D$ vanishes at all neighbours of $n^*$, and
$\delta_{n^*,0}=0$, i.e. $n^*\neq0$. Repeating this argument along a nearest-neighbour path in $\Pi$ from $n^*$ to $0$, we
obtain $D_0=0$, and then, at the point $n^*=0$, the same argument gives $\delta_{0,0}=0$, which is a contradiction. This
proves \eqref{eq:step}.

(ii) The equality $G_{\pm e_k}=G_{e_j}$ follows from Lemma~\ref{lem:bessel}(c), and the inequality $G_0>G_{e_j}$ is
\eqref{eq:step} with $n=0$ and $j_0=j$. Let $n\in\Z^d\setminus\{0,\pm e_1,\dots,\pm e_d\}$. By symmetry we may assume $n_l\ge0$
for all $l$; then $|n_1|+\dots+|n_d|\ge2$. We choose $k$ with $n_k\ge1$ and go from $e_k$ to $n$ by unit steps, each of which
increases a non-negative coordinate by one. By \eqref{eq:step}, $G$ strictly decreases at every step, and there is at least
one step. Hence $G_n<G_{e_k}=G_{e_j}$.

(iii) By (ii), the maximum of $G_n$ over $n\ne0$ is attained exactly at the points $\pm e_1,\dots,\pm e_d$. Further, since
$G_{\pm e_j}=G_{e_1}$, the equality \eqref{eq:LD0} at $n=0$ takes the form
\[
(2d+2a)G_0-2dG_{e_1}=2m_3,
\]
i.e.
$$
G_{e_1}=G_0-\frac{m_3}{d}\bigl(1-|z|G_0\bigr)=G_0-\frac{m_3}{d}\bigl(1+zG_0\bigr).
$$
 For $d\ge3$ and $z=0$, this gives
$G_{e_1}(0)=\frac1{\mu_0}-\frac{m_3}{d}$.
\end{proof}

\subsection{\texorpdfstring{The asymptotics of $G_n(0)$, $d\ge3$}{The asymptotics of G\_n(0), d>=3}}\label{sec:asym}

\begin{theorem}\label{thm:asym0}
Let $d\ge3$ and $c_d=\dfrac{\Gamma(\frac d2-1)}{4\pi^{d/2}}$. Then, as $|n|\to\infty$,
\begin{equation}\label{eq:asym0}
G_n(0)=2m_3c_d\,|n|^{2-d}+O\bigl(|n|^{1-d}\bigr)=\frac{m_3\,\Gamma(\frac d2-1)}{2\pi^{d/2}}\,|n|^{2-d}\bigl(1+O(|n|^{-1})\bigr).
\end{equation}
\end{theorem}

\begin{proof}
Since $\mathfrak{e}(t)=d\,(1-\phi(t))$ with $\phi(t)=\frac1d\sum_{j=1}^d\cos t_j$, the characteristic function of a step of the simple
random walk on $\Z^d$, Proposition~\ref{prop:kernel}(iv) gives
\[
G_n(0)=\frac{m_3}{d}\,\frac1{(2\pi)^d}\int_{\T^d}\frac{e^{i(n,t)}}{1-\phi(t)}\,dt=\frac{m_3}{d}\,G_{\rm SRW}(n),
\]
where $G_{\rm SRW}(n)=\sum_{k\ge0}\mathbb P_0(S_k=n)$ is the Green function of the simple random walk. The classical
asymptotics (see \cite[Ch.~VII]{Sp76}, \cite[Thm.~4.3.1]{LL10})
\[
G_{\rm SRW}(n)=\frac d2\,\Gamma(\frac d2-1)\,\pi^{-d/2}|n|^{2-d}+O(|n|^{-d})
\]
gives \eqref{eq:asym0}. For the reader's convenience we recall the idea. Write
$$
\frac1{\mathfrak{e}(t)}=\frac{2\chi(t)}{|t|^2}+f(t),
$$ where $\chi\in C_c^\infty(\R^d)$ is radial, $\chi=1$ near $0$ and
$\operatorname{supp}\chi\subset(-\pi,\pi)^d$. The Fourier transform of $|t|^{-2}$ on $\R^d$ is the Newton kernel, so the
first term contributes $2c_d|n|^{2-d}+O(|n|^{1-d})$. The remainder $f$ is bounded and satisfies
$|\partial^\alpha f(t)|\le C_\alpha|t|^{-|\alpha|}$, i.e.\ it is a symbol of order $0$, and therefore its Fourier
coefficients are $O(|n|^{-d})$.
\end{proof}

\begin{remark}
For $d=3$, \eqref{eq:asym0} reads $G_n(0)\sim\frac{m_3}{2\pi|n|}$. Theorem~\ref{thm:asym0} implies that the vertices
$\frac{\mu_0}{1\pm\mu_0G_n(0)}$ of the hyperbolas $\Gamma_n$ of Section~\ref{section_4} approach $\mu_0$ at the rate $|n|^{2-d}$.
\end{remark}

\section{\texorpdfstring{Asymptotics of $G_n(z)$ for $z<0$}{Asymptotics of G\_n(z) for z<0}}\label{sec:asymz}

Throughout, $z<0$, $a:=m_3|z|>0$, $d\ge2$ (for $d=1$ see the remark after Theorem~\ref{thm:asymz}), and
\begin{equation}\label{eq:kappa}
F(\eta)=\sum_{j=1}^d(\cosh\eta_j-1),\qquad K_a=\{\eta\in\R^d:\ F(\eta)\le a\},\qquad
\kappa_a(x)=\max_{\eta\in K_a}(\eta,x).
\end{equation}

\subsection{The decay norm and the constant}

\begin{lemma}\label{lem:eta}
For every unit vector $\omega\in S^{d-1}$ there is a unique $c=c_a(\omega)>0$ with
\begin{equation}\label{eq:c}
\sum_{j=1}^d\Bigl(\sqrt{1+c^2\omega_j^2}-1\Bigr)=a .
\end{equation}
Put $\eta_j=\mathrm{arcsinh}(c\,\omega_j)$, i.e.\ $\sinh\eta_j=c\,\omega_j$. Then $\eta=\eta_a(\omega)\in\partial K_a$,
$|\sinh\eta|=c$, and $\kappa_a(\omega)=(\eta,\omega)$. The maps $\omega\mapsto c_a(\omega)$ and
$\omega\mapsto\eta_a(\omega)$ are continuous on $S^{d-1}$.
\end{lemma}

\begin{proof}
The left side of \eqref{eq:c} is continuous and strictly increasing in $c\ge0$, equal to $0$ at $c=0$ and
tending to $\infty$; this gives existence and uniqueness of $c$, and continuity in $\omega$ by the implicit
function theorem (the $c$-derivative is positive). Since $\cosh\eta_j=\sqrt{1+c^2\omega_j^2}$, \eqref{eq:c} says
$F(\eta)=a$, and $|\sinh\eta|^2=c^2|\omega|^2=c^2$. Finally, $\nabla F(\eta)=(\sinh\eta_j)_j=c\,\omega$ is parallel to
$\omega$, so $\eta$ is the point of the strictly convex set $K_a$ where the linear function $(\cdot,\omega)$
attains its maximum; hence $\kappa_a(\omega)=(\eta,\omega)$.
\end{proof}

For $\omega\in S^{d-1}$ and $\eta=\eta_a(\omega)$ define
\begin{equation}\label{eq:A}
A_a(\omega)=\frac{|\sinh\eta|^{\frac{d-1}{2}}}
{\Bigl(\prod_{j=1}^d\cosh\eta_j\cdot\sum_{j=1}^d\sinh\eta_j\tanh\eta_j\Bigr)^{1/2}} .
\end{equation}
By Lemma~\ref{lem:eta}, $A_a$ is continuous and strictly positive on $S^{d-1}$.

The following assertion was proved by Molchanov--Yarovaya \cite[Thm.~3.3]{MYa2012} for $G_n(z)$, and by
 {Michta--Slade \cite[Thm.~1.3(i)]{MS22}} for the general case.

\begin{theorem}
\label{thm:asymz}
Let $z<0$ and $a=m_3|z|$. As $|n|\to\infty$, uniformly in the direction $\hat n=n/|n|$,
\begin{equation}\label{eq:asymz}
G_n(z)=m_3\,A_a(\hat n)\,\bigl(2\pi|n|\bigr)^{-\frac{d-1}{2}}\,e^{-\kappa_a(n)}\,\bigl(1+o(1)\bigr),
\end{equation}
where $\kappa_a$ and $A_a$ are defined in \eqref{eq:kappa} and \eqref{eq:A}.
\end{theorem}

\begin{remark}
Theorem~\ref{thm:asymz} is the Ornstein--Zernike asymptotics of the massive lattice Green function, proved in
\cite{MS22}; we only rewrite it in our notation. For the reader's convenience we recall the idea. By
\cite[10.32.3]{DLMF},
\[
G_n(z)=m_3\int_0^\infty e^{-sa}\prod_{j=1}^d e^{-s}I_{n_j}(s)\,ds .
\]
Inserting Debye's uniform asymptotics of $I_\nu$ \cite[10.41.3]{DLMF}, the integrand becomes
$e^{-\Phi_n(s)}$ times an explicit amplitude, where
$$
\Phi_n(s)=s(d+a)-\sum_j\bigl(\sqrt{n_j^2+s^2}-|n_j|\,\mathrm{arcsinh}(|n_j|/s)\bigr)
$$ is strictly convex, with
minimum value $\kappa_a(n)$ attained at $s_*\asymp|n|$. Laplace's method \cite[Ch.~3]{Ol74} at $s_*$ gives the factor
$|n|^{-(d-1)/2}$ and the constant $A_a(\hat n)$. The asymptotics also holds uniformly for $z$ in compact subsets
of $(-\infty,0)$. For $d=1$ it is an identity: $G_n(z)=m_3e^{-\theta|n|}/\sinh\theta$ with $\cosh\theta=1+a$.
\end{remark}

\begin{corollary}\label{cor:asymz}
For $z<0$ there is $C\ge1$ such that, for all $n\ne0$,
\[
C^{-1}\le|n|^{\frac{d-1}{2}}e^{\kappa_a(n)}\,G_n(z)\le C,\qquad\text{i.e.}\qquad
-\ln G_n(z)=\kappa_a(n)+\tfrac{d-1}{2}\ln|n|+O(1).
\]
\end{corollary}

\begin{proof}
$A_a$ is continuous and positive on the unit sphere, so this follows from \eqref{eq:asymz}.
\end{proof}

\section{\texorpdfstring{The discrete spectrum of $H(K)$}{The discrete spectrum of H(K)}}\label{section_4}

In this section, we study the discrete spectrum of $H(K)$.
Next, we introduce some auxiliary notations. Let $U_K:L^2((\mathbb{T}^d)^2)\to L^2((\mathbb{T}^d)^2)$ be a unitary operator defined as
  \begin{equation}\label{U_K}
(U_Kf)(p,q)=f(-K/2+p,-K/2+q).
  \end{equation}
It establishes an equivalence between $H(K)$ and $H(0)$.

Consider the subspaces
\begin{equation*}
\mathcal{L}_0=\{f\in L^2((\mathbb{T}^d)^2)| f(p,q)=g(p+q), g\in L^2(\mathbb{T}^d)
\}
\end{equation*}
 and $\mathcal{L}_0^\perp=L^2((\mathbb{T}^d)^2)\ominus \mathcal{L}_0$. We note that they
 are invariant under the operator $H(K)$. Moreover, we have
\begin{equation}
\label{disc}\sigma_{p}(H(K))=\sigma_{p}(H^0(K))\cup\sigma_{p}(H^1(K)),\qquad
\sigma_{disc}(H(K))=\sigma_{disc}(H^0(K))\cup\sigma_{disc}(H^1(K)),
\end{equation}
 where $H^0(K)=PH(K)P$ and $H^1(K)=P^\perp H(K)P^\perp$, with $P$ being an orthogonal projection on $\mathcal{L}_0,$
and $P^\perp =I-P.$

Since $\mathcal{L}_0$ and $L^2(\mathbb{T}^d)$ are isomorphic, the operator
$H^0(K)$ is unitarily equivalent to the operator
\begin{equation*}
E_0(K)-\mu_3I-(\mu_1+\mu_2)v,
\end{equation*}
where $E_0(K)$ is a multiplication operator by $\eps_3(K-\cdot),$ $I $ is the identity operator, and  $v$ is defined by
 \begin{equation*}
 (vf)(p)=\frac{1}{(2\pi )^d}  \int\limits_{\mathbb{T}^d} f(q)dq, \,\, f \in
L^2(\mathbb{T}^d),\,p\in \mathbb{T}^d.
\end{equation*}

 Since $V_3$ maps into $\mathcal L_0$ and vanishes on $\mathcal L_0^\perp$, the operator $H^1(K)$ acts on
 $\mathcal{L}_0^\perp$ as
\begin{equation*}
H^1(K)=H_0(K)-V_1-V_2 .
\end{equation*}

Recall that
\begin{equation*}
 (V_1f)(p,q)=\frac{\mu_1}{(2\pi)^d}\int\limits_{\mathbb{T}^d}
f(p,t)dt,
\,\,
 (V_2f)(p,q)=\frac{\mu_2}{(2\pi)^d}\int\limits_{\mathbb{T}^d}
f(t,q)dt,
\,\, f\in L^2 ((\mathbb{T}^d)^2).
\end{equation*}

 We rewrite the operators $V_1$ and $V_2$ in the forms $V_1=\mu_1 \Psi_1^*\Psi_1$ and $V_2=\mu_2 \Psi_2^*\Psi_2$, respectively, where the operators $\Psi_1,\Psi_2:L^2((\mathbb{T}^d)^2)\to L^2(\mathbb{T}^d)$ are defined as
 \begin{align*}
 (\Psi_1 f)(p)=\frac{1}{(2\pi)^{d/2}}\int\limits_{\mathbb{T}^d}
f(p,t)dt \quad \text{and} \quad  (\Psi_2 f)(q)=\frac{1}{(2\pi)^{d/2}}\int\limits_{\mathbb{T}^d}
f(t,q)dt.
 \end{align*}

The following lemma establishes a relation between eigenvalues of the operator $H^1(K)$ and an analytic function, which will be used to show the existence of the eigenvalues.
\begin{lemma}\label{main-lemma}
  The number $z\in\mathbb{C}\setminus \sigma_{ess}(H^1(K))$  is an eigenvalue of the operator
 $H^1(K)$ if and only if $D(z)=0,$ where
\begin{equation}\label{det_main}
D(z)=\prod\limits_{n\in \mathbb{Z}^d\setminus\{0\}} D_n(z),
\end{equation}
with
\begin{equation*}\label{Det_n}
D_n(z)=1-
\frac{\mu_1}{\Delta_2(z)}\frac{\mu_2}{\Delta_1(z)} G_n^2(z) .
\end{equation*}
If $z_n\in\mathbb{C}\setminus \sigma_{ess}(H^1(K))$ is an eigenvalue of $H^1(K)$
and $D_n(z_n)=0$, $n\in \mathbb{Z}^d\setminus\{0\}$, then the corresponding eigenfunction is of the form
\begin{equation*}\label{eigenfunction}
  f_n(p,q)=\frac{\mu_1}{\eps_3(K-p-q)-z_n}\left [e^{ i\left(n,-K/{2}+p \right)} +  \frac{\mu_2G_n(z_n)}{\Delta_2(z_n)}
e^{i\left(n,K/{2}-q \right)}\right ].
\end{equation*}
\end{lemma}

 \begin{proof}
 Since $H(K)$ and $H^{1}(K)$ are unitarily equivalent to $H(0)$ and $H^1(0)$, respectively, we prove the assertion for $K=0$.

  Let $z\in\mathbb{C}\setminus \sigma_{ess}(H^1(0))$ be an eigenvalue of $H^1(0)$, and let $f$ be the corresponding eigenfunction, then
  \begin{equation}\label{31}
 f=R_0(z)[V_1+V_2]f,
\end{equation}
where, $R_0$ is the resolvent operator defined as $R_0=(H_0(0)-z)^{-1}$.

This equation has a non-trivial solution if and only if
the system of two linear equations
\begin{equation}\label{31_sys}
{\varphi}_\alpha = {\Psi}_\alpha \big( R_0(z)[\mu_1 \Psi_1^* {\varphi}_1+ \mu_2 \Psi_2^* {\varphi}_2 ] \big ),\,\, \alpha=1,2, \,\, {\varphi}_1,{\varphi}_2\in L^2(\mathbb{T}^d)
\end{equation}
on the space $L^2(\mathbb{T}^d)\oplus L^2(\mathbb{T}^d)$ has a non-zero solution.

Solutions of the equations \eqref{31} and \eqref{31_sys}
are related by
\begin{equation}\label{33}
f(p,q)=R_0(z)[\mu_1 \Psi_1^* {\varphi}_1+ \mu_2 \Psi_2^* {\varphi}_2],
 \end{equation}
 and
 \begin{equation*}
{\varphi}_\alpha=\Psi_\alpha f,\,\, \alpha=1,2.
 \end{equation*}

Define the operators
 \begin{equation*}
 \mathbf{\Delta}_{\alpha}:=I-\mu_\alpha{\Psi}_\alpha  R_0(z) {\Psi}_{\alpha}^*,\,\,
 z\in\mathbb{C}\setminus\sigma_{ess}(H_0(0)),\,\,
\alpha=1,2.
\end{equation*}
We note that $\mathbf{\Delta}_{\alpha}$ is a multiplication operator in $L^2(\mathbb{T}^d)$ by a constant function ${\Delta}_{\alpha}(z)$, where ${\Delta}_{\alpha}(z)$ has a unique zero lying in $\sigma_{ess}(H(0))$ (see Lemma \ref{lemma_4} ). Therefore, for any $z\in\mathbb{C}\setminus\sigma_{ess}(H^{1}(0))$, it is non-zero with the inverse defined as
\begin{equation*}
\mathbf{\Delta}_{\alpha}^{-1}=(I-\mu_\alpha{\Psi}_\alpha  R_0(z) {\Psi}_\alpha^*)^{-1}.
\end{equation*}

Then, the solutions ${\varphi}_1$ and ${\varphi}_2$ of the equation \eqref{31_sys} satisfy the following system of integral equations
\begin{equation}\label{syst1}
\left\{
  \begin{array}{ll}
   & \varphi_1=\mu_2  \mathbf{\Delta}_{1}^{-1}
 \mathbf{Q}  \varphi_2, \\
  &  \varphi_2=\mu_1  \mathbf{\Delta}_{2}^{-1}
  \mathbf{Q}^*  \varphi_1,
  \end{array}
\right.
\end{equation}
where
\begin{equation}\label{Q_operator}
 \mathbf{Q}=\Psi_1 R_0(z)  \Psi_2^*
\end{equation}
is the integral operator on $L^2(\mathbb{T}^d)$ defined as
\begin{equation*}\label{Q_operator_form}
( \mathbf{Q}\varphi)(p)=\frac{1}{(2\pi )^d} \int\limits_{\mathbb{T}^d}
\frac{\varphi(t)dt}{\eps_3(-p-t)-z}
\end{equation*}
and $ \mathbf{Q}^*$ is the adjoint of $ \mathbf{Q}$.

Using the substitution method, the system \eqref{syst1} can be reduced into the form
 \begin{equation*}
    \varphi_1=Q(z)  \varphi_1, \quad \text{i.e.,} \quad Q(z)=    \mu_1\mu_2 \mathbf{\Delta}_{1}^{-1}\mathbf{\Delta}_{2}^{-1}
   \mathbf{Q}\mathbf{Q}^*.
\end{equation*}

Moreover, if $\Phi=(\varphi_1, \varphi_2)$ is a solution to
\eqref{syst1}, then $\varphi_1$ is an eigenfunction of
 $Q(z)$ corresponding to the eigenvalue $1$. Conversely, suppose that $\varphi_1$ is an eigenfunction
corresponding to the eigenvalue $1$ of the operator $Q(z)$. Then
 $\Phi=(\varphi_1,\varphi_2)$, with $\varphi_2=\frac{\mu_1}{\Delta_2(z)}\mathbf{Q}^*\varphi_1$
is a solution to \eqref{syst1} (i.e. \eqref{31_sys}). Notice that the multiplicities of the
linearly independent eigenvectors $\varphi_1$ and $\Phi$ coincide.

We also note that the function $f$ defined in \eqref{33}
 is an eigenfunction of  $H^{1}(0)$ corresponding to an
eigenvalue  $z\in\mathbb{C}\setminus\sigma_{ess}(H^{1}(0))$.
  Moreover, the multiplicity of the eigenvalues $z$ of $H^1(0)$ is the same as the multiplicity of the eigenvalue $\lambda=1$ of $Q(z)$.

The operator $Q(z)$ is a convolution-type trace-class integral operator. The standard Fourier transform $\mathcal{F}_1:L^2(\mathbb{T}^d)\to \ell^2(\mathbb{Z}^d)$,
\begin{equation*}
(\mathcal{F}_1g)(n)=\frac{1}{(2\pi)^{d/2}}\int_{\mathbb{T}^d}
e^{i(n,p)}g(p)dp,\quad g\in L^2(\mathbb{T}^d),\, n\in \mathbb{Z}^d,
\end{equation*}
establishes that
$\widehat{Q}(z):=\mathcal{F}_1Q(z)\mathcal{F}_1^*$ acts as a multiplication operator on the space
$\ell^2(\mathbb{Z}^d)$
 by the function
\begin{equation*}
\lambda_n(z)=\frac{\mu_1\mu_2}{\Delta_1(z)\Delta_2(z)}
G_n(z)G_{-n}(z),\,\, n\in \mathbb{Z}^d.
\end{equation*}

Thus, the spectrum of $\widehat{Q}(z)$ consists of the following union
\begin{equation*}
\sigma(\widehat{Q}(z))=\{0\}\cup \bigcup_{n\in \mathbb{Z}^d} \{\lambda_n(z)\},
\end{equation*}
with the space of eigenfunctions
\begin{equation*}
\hat \varphi_n(m)=\delta_{n,m},\,\, n,m\in \mathbb{Z}^d,
\end{equation*}
where $\delta_{\cdot,\cdot}$ is the Kronecker delta function on $\mathbb{Z}^d$.

Note that the compact operator $Q(z)$ has eigenvalues $\lambda_n(z)$, $n\in \mathbb{Z}^d$ with the corresponding eigenfunctions
\begin{equation*}\label{psi_n}
\psi_n(p)=e^{i(n,p)},\,\, n\in \mathbb{Z}^d,\,p\in \mathbb{T}^d.
\end{equation*}

 Since $f\perp\mathcal L_0$ and the constant function $\mathbf 1$ belongs to $\mathcal L_0$, the zeroth Fourier
coefficients of $\varphi_1=\Psi_1f$ and $\varphi_2=\Psi_2f$ vanish:
$(\mathcal F_1\varphi_\alpha)(0)=(2\pi)^{-d}\langle f,\mathbf 1\rangle=0$. Hence only the modes $n\neq0$ contribute, and
the relevant determinant is
\begin{equation*}\label{det}
\prod\limits_{n\in \mathbb{Z}^d\setminus\{0\}}(1-\lambda_n(z)).
\end{equation*}
(For $n=0$ the function \eqref{33} would depend on $p+q$ only, i.e.\ it would belong to $\mathcal L_0$; the corresponding
eigenvalue of $H(K)$ is the eigenvalue $\eta$ of $H^0(K)$ studied in Lemma~\ref{lemma_11}.)

Let $\lambda_n(z_n)=1$ be an eigenvalue of $Q(z_n)$,
then $\psi_n$ is the first component of the solution
$\Phi_n=(\psi_n, \varphi_2)$ of equation \eqref{31_sys}, and the second component is defined as
\begin{equation*}\label{psi_n2}
  \tilde \psi_n(q):= \varphi_2(q)
    =\mu_1  \mathbf{\Delta}_{2}^{-1}
 \mathbf{Q}^* \psi_n(q)=\frac{\mu_1 G_n(z_n)}{\Delta_2(z_n)} e^{-i(n,q)}.
\end{equation*}

Subsequently, the number $z_n$ is an eigenvalue of $H^{1}(0)$
and the corresponding eigenfunction
can be found
by \eqref{33} as
\begin{equation*}
f^0_n=R_0(z_n)[\mu_1 \Psi_1^* \psi_n+ \mu_2 \Psi_2^* \tilde \psi_n],
 \end{equation*}
 i.e.,
\begin{equation*}
 f_n^0(p,q)=
 \frac{\mu_1}{\eps_3(-p-q)-z_n}\left [ e^{ i\left(n,p\right)} +  \mu_2 \frac{G_n(z_n)}{\Delta_2(z_n)}
e^{i\left(n,-q \right)}\right ].
\end{equation*}

  According to the relation $H(0)=U_K^*H(K)U_K$, the number $z_n$ is also an eigenvalue of $H(K)$ with the eigenfunction
  $f_n=U_Kf_n^0$, i.e.,
\begin{equation*}
f_n(p,q)=\frac{\mu_1}{\eps_3(K-p-q)-z_n}\left [e^{ i\left(n,-K/{2}+p \right)} +  \frac{\mu_2G_n(z_n)}{\Delta_2(z_n)}
e^{i\left(n,K/{2}-q\right)}\right ],
\end{equation*}
  where the unitary operator $U_K$ is defined in \eqref{U_K}.
   \end{proof}

\subsection{\texorpdfstring{The functions $\widetilde D_n$ and the moving hyperbola}{The functions D\_n and the moving hyperbola}}

For $n\in\mathbb{Z}^d$ put
\begin{equation}\label{wDet_n}
  \widetilde{D}_n(z)=\Delta_1(z)\Delta_2(z)-\mu_1\mu_2 G_n(z)^2 ,\qquad z<0 .
\end{equation}
For $\mu_1\mu_2\neq0$ the zeros of $\widetilde D_n$ in $(-\infty,0)\setminus\{z_1^0,z_2^0\}$ coincide with those of $D_n$, and
$\widetilde D_n$ is defined for all real $\mu_1,\mu_2$.

The operator $H(K)$ is symmetric with respect to the interchange $(\mu_1,\mu_2)\leftrightarrow(\mu_2,\mu_1)$, and so is
$\widetilde D_n$. \emph{Throughout this section we assume $d\ge3$} (for the cases $d=1,2$ see
Remark~\ref{rem:d12}) \emph{and, without loss of generality, $\mu_2\le\mu_1$.} Recall that $\mu_0=1/G_0(0)>0$ and that
$\Delta_\alpha$ has a (unique) zero $z_\alpha^0\in(-\infty,0)$ iff $\mu_\alpha>\mu_0$ (Lemma~\ref{lemma_discrete}); then
$z_1^0\le z_2^0$ whenever both exist. If $\mu_1\le\mu_0$ we put $z_1^0:=0$ (this convention is used only to state the
location of the eigenvalues).

For $n\in\Z^d\setminus\{0\}$ and $z<0$ put
\begin{equation}\label{eq:mugamma}
\mu_n(z)=\frac{G_0(z)}{G_0(z)^2-G_n(z)^2},\qquad
\gamma_n(z)=\frac{G_n(z)}{G_0(z)^2-G_n(z)^2}.
\end{equation}
By Lemma~\ref{lem:bessel}, $0<G_n(z)<G_0(z)$, so both functions are well defined and positive. Expanding
$\Delta_1\Delta_2=1-(\mu_1+\mu_2)G_0+\mu_1\mu_2G_0^2$ one obtains
\begin{equation}\label{eq:DH}
\Dt_n(z)=\bigl(G_0(z)^2-G_n(z)^2\bigr)\,\mathcal H_{n,z}(\mu_1,\mu_2),\qquad
\mathcal H_{n,z}(\mu_1,\mu_2)=\bigl(\mu_1-\mu_n(z)\bigr)\bigl(\mu_2-\mu_n(z)\bigr)-\gamma_n(z)^2 .
\end{equation}
Thus, for fixed $z<0$, the couplings for which $z$ is a zero of $\Dt_n$ form the hyperbola $\mathcal H_{n,z}=0$ with centre
$(\mu_n(z),\mu_n(z))$ and vertices $\bigl(\frac1{G_0(z)\pm G_n(z)},\frac1{G_0(z)\pm G_n(z)}\bigr)$. Its motion is governed by
the following lemma.

\begin{lemma}\label{lem:mugamma}
Let $d\ge2$ and $n\in\Z^d\setminus\{0\}$. Then on $(-\infty,0)$ the following assertions hold.
\begin{enumerate}
\item[(i)] The function $\mu_n$ is strictly decreasing, and $\mu_n'(z)<-1$.
\item[(ii)] The function $\gamma_n$ is strictly increasing.
\item[(iii)] The functions
\[
\mu_n(z)-\gamma_n(z)=\frac{1}{G_0(z)+G_n(z)}\qquad\text{and}\qquad \mu_n(z)+\gamma_n(z)=\frac{1}{G_0(z)-G_n(z)}
\]
are strictly decreasing.
\item[(iv)] $\mu_n(z)=|z|(1+o(1))$ as $z\to-\infty$. If $d\ge3$, then, as $z\to0^-$,
\[
\mu_n(z)\to\mu_{n,\infty}:=\frac{\mu_0}{1-(\mu_0G_n(0))^2},\qquad
\gamma_n(z)\to\gamma_n(0)=\mu_0\,\mu_{n,\infty}\,G_n(0)=\frac{\mu_0^2\,G_n(0)}{1-(\mu_0G_n(0))^2}.
\]
\end{enumerate}
More precisely,
\begin{equation}\label{eq:derivs}
\mu_n'(z)=-1-\sum_{x\in\Z^d\setminus\{0,n\}}\phi_0(x)^2,\qquad
\gamma_n'(z)=\sum_{x\in\Z^d\setminus\{0,n\}}\phi_0(x)\,\phi_n(x),
\end{equation}
where $\phi_0=\phi_0(\cdot\,;z)$ and $\phi_n=\phi_n(\cdot\,;z)$ are the unique solutions in $\ell^2(\Z^d)$ of the problems
\begin{equation}\label{eq:phi2}
(\hat h_0-z)\phi_j(x)=0\ \ (x\notin\{0,n\}),\qquad \phi_j(0)=\delta_{j0},\quad\phi_j(n)=\delta_{jn},\qquad j\in\{0,n\}.
\end{equation}
Moreover, $\phi_0>0$ on $\Z^d\setminus\{n\}$ and $\phi_n>0$ on $\Z^d\setminus\{0\}$.
\end{lemma}

\begin{proof}
Let $z<0$, and let $g=G_0(z)$ and $h=G_n(z)$. By Lemma~\ref{lem:bessel},
\begin{equation}\label{eq:gh3}
0<h<g,\qquad 0<h'<g'\qquad\text{on }(-\infty,0).
\end{equation}

(iii) We have
\[
\mu_n-\gamma_n=\frac{g-h}{g^2-h^2}=\frac1{g+h},\qquad \mu_n+\gamma_n=\frac{g+h}{g^2-h^2}=\frac1{g-h}.
\]
By \eqref{eq:gh3}, the functions $g+h$ and $g-h$ are positive and strictly increasing, and hence the functions
$\frac1{g\pm h}$ are strictly decreasing. This proves (iii). Moreover, the function
\[
\mu_n=\frac12\Bigl(\frac1{g-h}+\frac1{g+h}\Bigr)
\]
is strictly decreasing, which proves the first part of (i).

\emph{Matrix representation.} Let $R(z)=(\hat h_0-z)^{-1}$. By Proposition~\ref{prop:kernel}, the kernel of $R(z)$ is
$R(z)(x,y)=G_{x-y}(z)$. Let $P$ be the orthogonal projection of $\ell^2(\Z^d)$ onto the subspace
$\mathcal V=\mathrm{span}\{\delta_0,\delta_n\}$, and let $Q=I-P$. Since $G_{-n}=G_n$, the compression $M=PRP|_{\mathcal V}$ has,
in the basis $\{\delta_0,\delta_n\}$, the matrix
\[
M=\begin{pmatrix}g&h\\h&g\end{pmatrix},\qquad\text{and}\qquad
M^{-1}=\frac1{g^2-h^2}\begin{pmatrix}g&-h\\-h&g\end{pmatrix}=\begin{pmatrix}\mu_n&-\gamma_n\\-\gamma_n&\mu_n\end{pmatrix}.
\]

\emph{Derivatives.} Since $\frac{d}{dz}R(z)=R(z)^2$ and $R(z)$ is self-adjoint for $z<0$, we have
\[
M'=PR^2P=PRPRP+PRQRP=M^2+C^*C,\qquad C:=QRP|_{\mathcal V}.
\]
Hence
\[
(M^{-1})'=-M^{-1}M'M^{-1}=-I-(CM^{-1})^*(CM^{-1}).
\]
We put $\phi_j=RPM^{-1}\delta_j$, $j\in\{0,n\}$. These are real functions in $\ell^2(\Z^d)$, and $CM^{-1}\delta_j=Q\phi_j$. Taking
the $(0,0)$ and $(0,n)$ entries of the last equality, we obtain
\[
\mu_n'=-1-\|Q\phi_0\|^2,\qquad -\gamma_n'=-\langle Q\phi_n,Q\phi_0\rangle ,
\]
which is \eqref{eq:derivs}.

\emph{The functions $\phi_j$.} We have $P\phi_j=PRPM^{-1}\delta_j=MM^{-1}\delta_j=\delta_j$, which gives the boundary values in
\eqref{eq:phi2}. Moreover, $(\hat h_0-z)\phi_j=PM^{-1}\delta_j$ is supported in $\{0,n\}$. Multiplying by $2m_3$ and putting
$a=m_3|z|>0$, we can write this in the form
\begin{equation}\label{eq:harm2}
(2d+2a)\phi_j(x)=\sum_{l=1}^d\bigl(\phi_j(x+e_l)+\phi_j(x-e_l)\bigr),\qquad x\notin\{0,n\}.
\end{equation}

\emph{Positivity of $\phi_j$.} Since $\phi_j\in\ell^2(\Z^d)$, we have $\phi_j(x)\to0$ as $|x|\to\infty$. Suppose that
$\tau=\inf_{x\notin\{0,n\}}\phi_j(x)<0$. Only finitely many $x$ satisfy $\phi_j(x)\le\tau/2$, and hence $\tau=\phi_j(x^*)$ for
some $x^*\notin\{0,n\}$. All neighbours of $x^*$ have values $\ge\tau$ (the values at $0$ and $n$ are $0$ or $1$), and
\eqref{eq:harm2} gives $(2d+2a)\tau\ge2d\tau$, i.e. $2a\tau\ge0$, which is a contradiction. Hence $\phi_j\ge0$.

Let $\phi_0(x)=0$ for some $x\notin\{0,n\}$. Then, by \eqref{eq:harm2}, $\phi_0=0$ at all neighbours of $x$. Since $d\ge2$,
the set $\Z^d\setminus\{n\}$ is connected by nearest-neighbour paths. Following such a path from $x$ to $0$, we obtain
$\phi_0(0)=0$, which contradicts $\phi_0(0)=1$. Thus, $\phi_0>0$ on $\Z^d\setminus\{n\}$, and, similarly, $\phi_n>0$ on
$\Z^d\setminus\{0\}$.

Finally, the difference of two solutions of \eqref{eq:phi2} in $\ell^2(\Z^d)$ satisfies \eqref{eq:harm2} and vanishes at $0$ and
$n$. By the above minimum principle, applied to this difference and to its negative, it is identically zero. This
proves the uniqueness.

(i) Since $\phi_0>0$ on $\Z^d\setminus\{0,n\}$, we have $\|Q\phi_0\|^2>0$, and \eqref{eq:derivs} gives $\mu_n'(z)<-1$.

(ii) The series for $\gamma_n'$ in \eqref{eq:derivs} converges absolutely, since $\phi_0,\phi_n\in\ell^2(\Z^d)$, and all its terms
are positive. Hence $\gamma_n'(z)>0$.

(iv) As $z\to-\infty$, the expansion
$$
\frac1{\eps_3(t)+|z|}=\frac1{|z|}-\frac{\eps_3(t)}{|z|^2}+O(|z|^{-3})
$$ gives
$G_0(z)=|z|^{-1}\bigl(1+O(|z|^{-1})\bigr)$ and $G_n(z)=O(|z|^{-2})$ for $n\neq0$. Hence
\[
\mu_n(z)=\frac1{G_0(z)}\cdot\frac1{1-\bigl(G_n(z)/G_0(z)\bigr)^2}=|z|\bigl(1+o(1)\bigr).
\]
If $d\ge3$, then the functions $G_0$ and $G_n$ are continuous at $0$ (Proposition~\ref{prop:kernel}(iv)) with
$G_0(0)=1/\mu_0$. Therefore,
\[
\mu_n(z)\to\frac{G_0(0)}{G_0(0)^2-G_n(0)^2}=\frac{\mu_0}{1-(\mu_0G_n(0))^2},\qquad
\gamma_n(z)\to\frac{G_n(0)}{G_0(0)^2-G_n(0)^2}=\frac{\mu_0^2G_n(0)}{1-(\mu_0G_n(0))^2},
\]
as $z\to0^-$. This completes the proof.
\end{proof}

\begin{remark}
(1) As $z$ increases from $-\infty$ to $0$, the centre $(\mu_n(z),\mu_n(z))$ of the hyperbola $\mathcal H_{n,z}=0$ moves down
the diagonal from $+\infty$ to $(\mu_{n,\infty},\mu_{n,\infty})$, the hyperbola opens up, and both vertices move towards the
origin; the limit is the hyperbola $\Gamma_n$ introduced below.

(2) The limit of $\gamma_n$ at $-\infty$ depends on $n$: if $|n_1|+\dots+|n_d|\ge2$, then $G_n(z)=O(|z|^{-3})$, so $\gamma_n(z)\to0$ as
$z\to-\infty$; for $|n|=1$ one has $\gamma_n(z)\to\frac1{2m_3}$.

(3) Probabilistically, $\phi_0(x)$ is the probability that the simple random walk started at $x$, killed at each step
with probability $1-\frac{d}{d+a}$, reaches $\{0,n\}$ and does so first at $0$.
\end{remark}

\subsection{\texorpdfstring{The hyperbolas $\Gamma_n$ and the regions $\mathcal G_n^{(j)}$}{The hyperbolas Gamma\_n and the regions G\_n}}

By Lemma~\ref{lem:mugamma}(iv), $\mathcal H_{n,z}\to\mathcal H_{n,0}$ as $z\to0^-$, where
$\mathcal H_{n,0}(\mu_1,\mu_2)=(\mu_1-\mu_{n,\infty})(\mu_2-\mu_{n,\infty})-\gamma_n(0)^2$. Since $G_0(0)=1/\mu_0$, a direct
computation gives
\begin{equation}\label{hyper_n}
 H_n(\mu_1,\mu_2):=\widetilde{D}_n(0)=\Bigl(1-\frac{\mu_1}{\mu_0}\Bigr)\Bigl(1-\frac{\mu_2}{\mu_0}\Bigr)-\mu_1\mu_2G_n(0)^2
 =\Bigl(\frac1{\mu_0^2}-G_n(0)^2\Bigr)\mathcal H_{n,0}(\mu_1,\mu_2).
\end{equation}
For $n\in\Z^d\setminus\{0\}$ let
\[
\Gamma_n:=\{(\mu_1,\mu_2)\in\mathbb{R}^2 \,|\, H_n(\mu_1,\mu_2)=0\}.
\]
By \eqref{hyper_n}, $\Gamma_n$ is the hyperbola
$(\mu_1-\mu_{n,\infty})(\mu_2-\mu_{n,\infty})=\gamma_n(0)^2$ with asymptotes $\mu_1=\mu_{n,\infty}$, $\mu_2=\mu_{n,\infty}$ and
vertices
\[
\Bigl(\frac{\mu_0}{1+\mu_0G_n(0)},\frac{\mu_0}{1+\mu_0G_n(0)}\Bigr)\quad\text{and}\quad
\Bigl(\frac{\mu_0}{1-\mu_0G_n(0)},\frac{\mu_0}{1-\mu_0G_n(0)}\Bigr).
\]
Let $\Gamma_n^l=\Gamma_n\cap\{\mu_1<\mu_{n,\infty}\}$ and $\Gamma_n^r=\Gamma_n\cap\{\mu_1>\mu_{n,\infty}\}$ be its left and right
branches. Every left branch passes through the points $(\mu_0,0)$ and $(0,\mu_0)$.

\begin{remark}
For $n=0$ the same formula gives $H_0(\mu_1,\mu_2)=1-\frac{\mu_1+\mu_2}{\mu_0}$, and $\Gamma_0$ is the straight line
$\mu_1+\mu_2=\mu_0$. As will be shown in the proof of Lemma~\ref{main-lemma}, the mode $n=0$ does not contribute to the
spectrum of $H^1(K)$; the line $\Gamma_0$ is related to the eigenvalue $\eta$ of $H^0(K)$ (Lemma~\ref{lemma_11}).
\end{remark}

\begin{figure}
\centering
   \includegraphics[width=10cm]{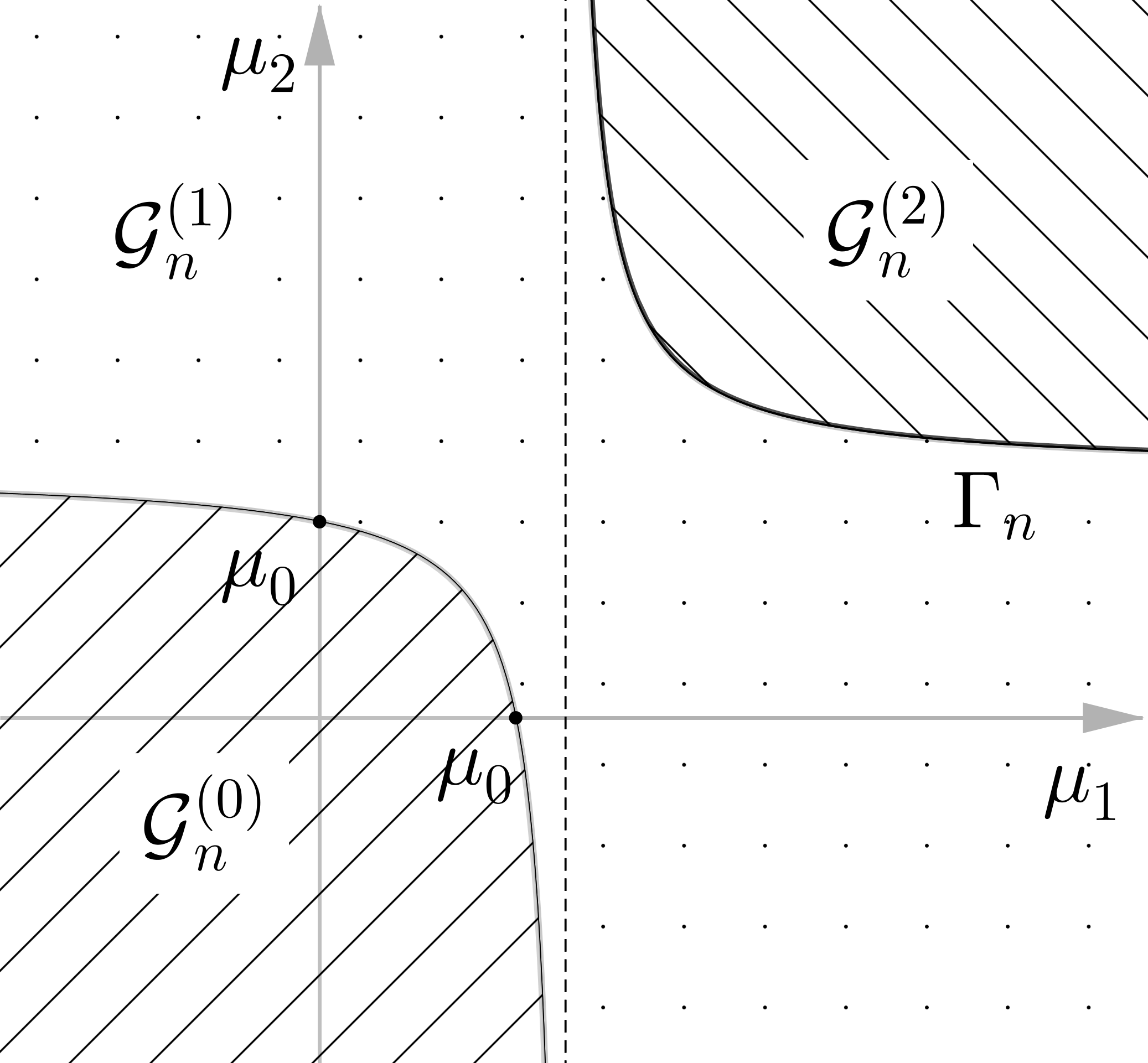}
      \vspace{-0.1cm}\caption{The regions $\mathcal G_n^{(0)}$, $\mathcal G_n^{(1)}$, $\mathcal G_n^{(2)}$}
  \label{fig1}
\end{figure}

The hyperbola $\Gamma_n$ divides the $(\mu_1,\mu_2)$-plane into the regions
\begin{gather}
        \mathcal{G}_n^{(0)}=\{(\mu_1,\mu_2)\in \mathbb{R}^2\,|\, H_n(\mu_1,\mu_2)> 0,\ \mu_1<\mu_{n,\infty}\}\cup \Gamma_n^{l},\nonumber
                \\
      \mathcal{G}_n^{(1)}=\{(\mu_1,\mu_2)\in \mathbb{R}^2\,|\, H_n(\mu_1,\mu_2)< 0\} \cup \Gamma_n^{r},\label{Regions}
                \\
                 \mathcal{G}_n^{(2)}=\{(\mu_1,\mu_2)\in \mathbb{R}^2\,|\, H_n(\mu_1,\mu_2)>0,\ \mu_1>\mu_{n,\infty}\}.\nonumber
\end{gather}
(If $\mu_1=\mu_{n,\infty}$, then $H_n<0$.) See Figure~\ref{fig1}.

\begin{lemma}\label{G_Region_}
Let $d\ge3$, $n\in\Z^d\setminus\{0\}$ and $\mu_2\le\mu_1$.

{\rm (i)} If $(\mu_1,\mu_2)\in\mathcal G_n^{(0)}$, then $\Dt_n(z)$ has no zeros in $(-\infty,0)$.

{\rm (ii)} If $(\mu_1,\mu_2)\in\mathcal G_n^{(1)}$, then $\Dt_n(z)$ has a unique zero $z_n$ in $(-\infty,0)$, and it is simple.
Moreover,
\begin{itemize}
\item $z_1^0<z_n<0$ if $\mu_1\mu_2<0$;
\item $z_n=z_1^0$ if $\mu_1\mu_2=0$, i.e. $\mu_2=0$;
\item $z_n<z_1^0$ if $\mu_1\mu_2>0$.
\end{itemize}

{\rm (iii)} If $(\mu_1,\mu_2)\in\mathcal G_n^{(2)}$, then $\Dt_n(z)$ has exactly two zeros in $(-\infty,0)$, both of them are
simple, $z_n\in(-\infty,z_1^0)$ and $\zeta_n\in(z_2^0,0)$.
\end{lemma}

\begin{proof}
We fix $(\mu_1,\mu_2)$ and, for $z<0$, put
\[
X_\alpha(z)=\mu_\alpha-\mu_n(z),\quad \alpha=1,2,\qquad F(z)=\mathcal H_{n,z}(\mu_1,\mu_2)=X_1(z)X_2(z)-\gamma_n(z)^2 .
\]
By \eqref{eq:DH}, $\Dt_n(z)=\bigl(G_0(z)^2-G_n(z)^2\bigr)F(z)$ with $G_0(z)^2-G_n(z)^2>0$, so the zeros of $\Dt_n$ and $F$ in
$(-\infty,0)$ coincide, and $\Dt_n$ and $F$ have the same sign. By \eqref{hyper_n}, the same holds for $H_n(\mu_1,\mu_2)$ and
$\mathcal H_{n,0}(\mu_1,\mu_2)=F(0^-)$.

By Lemma~\ref{lem:mugamma}, the function $\mu_n$ is strictly decreasing with $\mu_n(-\infty)=+\infty$, the function $\gamma_n>0$
is strictly increasing, and the function $\mu_n+\gamma_n=1/(G_0-G_n)$ is strictly decreasing. Therefore,
\begin{equation}\label{eq:mgder}
\mu_n'<0,\qquad\gamma_n'>0,\qquad \gamma_n'<-\mu_n'\qquad\text{on }(-\infty,0).
\end{equation}
Consequently, the functions $X_1\ge X_2$ are strictly increasing, $X_\alpha(-\infty)=-\infty$, and, since $\gamma_n$ is bounded
by $\gamma_n(0)$, $F(z)\to+\infty$ as $z\to-\infty$. Moreover,
\begin{equation}\label{eq:Fprime}
F'=-\mu_n'\,(X_1+X_2)-2\gamma_n\gamma_n' .
\end{equation}

\emph{(i)} Let $(\mu_1,\mu_2)\in\mathcal G_n^{(0)}$, i.e. $\mathcal H_{n,0}(\mu_1,\mu_2)\ge0$ and $\mu_1<\mu_n(0)$. Then
$X_1(0)=\mu_1-\mu_n(0)<0$, and the inequality $X_1(0)X_2(0)\ge\gamma_n(0)^2>0$ gives $X_2(0)<0$. We put
$\delta(z)=\mu_n(z)-\mu_n(0)>0$. Then $X_\alpha(z)=X_\alpha(0)-\delta(z)$, and
\[
\mathcal H_{n,z}(\mu_1,\mu_2)=\mathcal H_{n,0}(\mu_1,\mu_2)-\delta(z)\bigl(X_1(0)+X_2(0)\bigr)+\delta(z)^2+\gamma_n(0)^2-\gamma_n(z)^2 .
\]
Here $\mathcal H_{n,0}\ge0$, $-\delta(z)\bigl(X_1(0)+X_2(0)\bigr)>0$, $\delta(z)^2>0$, and $\gamma_n(0)^2-\gamma_n(z)^2>0$, because
$\gamma_n$ is positive and strictly increasing. Hence $\mathcal H_{n,z}(\mu_1,\mu_2)>0$ for every $z<0$, and $\Dt_n$ has no
zeros in $(-\infty,0)$.

\emph{The sign of $F'$ at the zeros.} Let $F(\bar z)=0$. Then $X_1(\bar z)X_2(\bar z)=\gamma_n(\bar z)^2>0$, so the numbers
$X_1(\bar z)$ and $X_2(\bar z)$ are non-zero and have the same sign. We say that $\bar z$ is a zero of \emph{type L} if
$X_1(\bar z),X_2(\bar z)<0$, i.e. the point $(\mu_1,\mu_2)$ lies on the left branch of the hyperbola $\mathcal H_{n,\bar z}=0$, and
a zero of \emph{type R} if $X_1(\bar z),X_2(\bar z)>0$, i.e. the point lies on the right branch.

At a zero of type L, \eqref{eq:Fprime} gives $F'(\bar z)<0$, since $-\mu_n'>0$, $X_1+X_2<0$ and $\gamma_n\gamma_n'>0$.

Let $X_1(z),X_2(z)>0$ and $F(z)\ge0$. Then $X_1X_2\ge\gamma_n^2$, and hence $X_1+X_2\ge2\sqrt{X_1X_2}\ge2\gamma_n$. Therefore,
\eqref{eq:Fprime} and \eqref{eq:mgder} give
\[
F'(z)\ge2\gamma_n(z)\bigl(-\mu_n'(z)-\gamma_n'(z)\bigr)>0 .
\]
In particular, $F'(\bar z)>0$ at a zero of type R.

Since $X_2\le X_1$ and both functions are increasing, the set $\{X_2>0\}$ lies on the right of the set $\{X_1<0\}$. Hence
every zero of type R lies on the right of every zero of type L. Moreover, $F'(\bar z)\neq0$ at every zero, and
\[
\Dt_n'(\bar z)=\bigl(G_0(\bar z)^2-G_n(\bar z)^2\bigr)F'(\bar z)\neq0 .
\]
Thus, all zeros of $\Dt_n$ in $(-\infty,0)$ are simple.

\emph{The number of zeros of $F$.} We have $F>0$ near $-\infty$. Hence the first zero of $F$ (if it exists) is a
down-crossing, i.e. a zero of type L, and $F<0$ until the next zero. The next zero is an up-crossing, i.e. a zero of type R.
On the right of a zero of type R we have $X_1,X_2>0$, and $F$ is strictly increasing wherever $F\ge0$; therefore $F>0$ on the
rest of $(-\infty,0)$. Thus, $F$ has at most two zeros: at most one of type L, followed by at most one of type R. More
precisely:
\begin{enumerate}
\item[(a)] if $F$ has no zeros, then $F>0$ on $(-\infty,0)$;
\item[(b)] if $F$ has exactly one zero $\bar z$, then $F>0$ on $(-\infty,\bar z)$ and $F<0$ on $(\bar z,0)$;
\item[(c)] if $F$ has two zeros $z'<z''$, then $F<0$ exactly on $(z',z'')$, and $\mathcal H_{n,0}=F(0^-)>0$, because $F$ is
positive and strictly increasing on $(z'',0)$.
\end{enumerate}

\emph{(ii)} Let $(\mu_1,\mu_2)\in\mathcal G_n^{(1)}$.

If $\mathcal H_{n,0}(\mu_1,\mu_2)<0$, then $F(0^-)<0<F(-\infty)$, and hence $F$ has a zero. By (a) and (c), this zero is unique.

Let $(\mu_1,\mu_2)\in\Gamma_n^{r}$. Then $\mathcal H_{n,0}=0$ and $\mu_1>\mu_n(0)$, i.e. $X_1(0)>0$, and the equality
$X_1(0)X_2(0)=\gamma_n(0)^2>0$ gives $X_2(0)>0$, i.e. $\mu_2>\mu_n(0)$. Since $\mu_n$ decreases continuously from $+\infty$ to
$\mu_n(0)<\mu_2$, there exists $t_2<0$ with $\mu_n(t_2)=\mu_2$, i.e. $X_2(t_2)=0$. Then $F(t_2)=-\gamma_n(t_2)^2<0$, and $F$ has a zero
in $(-\infty,t_2)$. By (c), $F$ cannot have two zeros, because otherwise $\mathcal H_{n,0}>0$. So the zero is unique.

Now we find the location of $z_n$. If $\mu_1>\mu_0$, then $\Delta_1(z_1^0)=0$, and \eqref{wDet_n} gives
\begin{equation}\label{eq:Dz10}
\Dt_n(z_1^0)=-\mu_1\mu_2\,G_n(z_1^0)^2 .
\end{equation}
By (b), $\Dt_n>0$ on $(-\infty,z_n)$ and $\Dt_n<0$ on $(z_n,0)$.
\begin{itemize}
\item Let $\mu_1\mu_2<0$, i.e. $\mu_2<0<\mu_1$. If $\mu_1\le\mu_0$, then $1-\mu_1G_0>0$ on $(-\infty,0)$, and
\[
\Dt_n=(1-\mu_1G_0)(1+|\mu_2|G_0)+\mu_1|\mu_2|G_n^2>0\quad\text{on }(-\infty,0),
\]
which contradicts the existence of $z_n$. Hence $\mu_1>\mu_0$, and, by \eqref{eq:Dz10}, $\Dt_n(z_1^0)>0$. Therefore,
$z_1^0<z_n<0$.
\item Let $\mu_1\mu_2=0$. Then $\mu_2=0$, because if $\mu_1=0$, then $\mu_2\le0$, and $\Dt_n=\Delta_2\ge1$ has no zeros. Thus,
$\Dt_n=\Delta_1$, whose only zero is $z_1^0$, and hence $z_n=z_1^0$.
\item Let $\mu_1\mu_2>0$. Then both couplings are positive, since if both were negative, then $\Dt_n\ge1$ by \eqref{wDet_n}. If
$\mu_1\le\mu_0$, then $z_1^0=0>z_n$ by our convention. If $\mu_1>\mu_0$, then $\Dt_n(z_1^0)<0$ by \eqref{eq:Dz10}, so
$z_1^0\in(z_n,0)$, i.e. $z_n<z_1^0$.
\end{itemize}

\emph{(iii)} Let $(\mu_1,\mu_2)\in\mathcal G_n^{(2)}$, i.e. $\mathcal H_{n,0}(\mu_1,\mu_2)>0$ and $\mu_1>\mu_n(0)$. As in (i), the
inequalities $X_1(0)>0$ and $X_1(0)X_2(0)>\gamma_n(0)^2$ give $X_2(0)>0$, i.e. $\mu_2>\mu_n(0)=\mu_{n,\infty}>\mu_0$. Let $t_2<0$ be
such that $\mu_n(t_2)=\mu_2$. Then $F(t_2)=-\gamma_n(t_2)^2<0$, while $F(-\infty)>0$ and $F(0^-)=\mathcal H_{n,0}>0$. Hence $F$ has a
zero in $(-\infty,t_2)$ and a zero in $(t_2,0)$, and, by the above, exactly these two zeros $z_n<\zeta_n$, with $F<0$ exactly on
$(z_n,\zeta_n)$. Since $\mu_1\ge\mu_2>\mu_0$, both $z_1^0$ and $z_2^0$ exist, and
\[
\Dt_n(z_\alpha^0)=-\mu_1\mu_2G_n(z_\alpha^0)^2<0,\qquad \alpha=1,2 .
\]
Therefore, $z_1^0,z_2^0\in(z_n,\zeta_n)$, i.e. $z_n<z_1^0$ and $\zeta_n>z_2^0$.
\end{proof}

\begin{remark}
The proof shows the geometric picture behind the lemma. As $z$ increases, the centre $(\mu_n(z),\mu_n(z))$ of the hyperbola
$\mathcal H_{n,z}=0$ moves down the diagonal and the hyperbola opens up (Lemma~\ref{lem:mugamma}). A fixed point
$(\mu_1,\mu_2)$ is first below-left of the moving hyperbola. It is crossed by the left branch at $z=z_n$, and possibly
later by the right branch at $z=\zeta_n$. Points of $\mathcal G_n^{(0)}$ are never crossed, points of $\mathcal G_n^{(1)}$
are crossed once, and points of $\mathcal G_n^{(2)}$ are crossed twice.
\end{remark}

\subsection{The partition of the parameter plane}

For $m,n\in\mathbb{Z}^d$ we write $m\sim n$ if $G_m(0)=G_n(0)$. This is an equivalence relation, and if $m\sim n$, then
$H_m=H_n$, so the hyperbolas $\Gamma_m$ and $\Gamma_n$ coincide. Since $G_n(0)>0$ and $G_n(0)\to0$ as $|n|\to\infty$
(Theorem~\ref{thm:asym0}), every equivalence class is finite, and for every $\varepsilon>0$ only finitely many classes
satisfy $G_n(0)\ge\varepsilon$. Hence the classes can be enumerated in decreasing order of $G_n(0)$: we choose
representatives $n_0,n_1,n_2,\dots$ such that
\[
G_{n_0}(0)>G_{n_1}(0)>G_{n_2}(0)>\cdots,\qquad G_{n_k}(0)\to0\quad(k\to\infty).
\]
By Lemma~\ref{lem:bessel}(b) and Lemma~\ref{lem:unit}(ii)--(iii), we have $n_0=0$, and we may take $n_1=e_1$; the class of
$e_1$ is exactly $\{\pm e_1,\dots,\pm e_d\}$. Set
\begin{equation}\label{P_k_set}
  P_k=\{n\in \mathbb{Z}^d\,|\, G_n(0)=G_{n_k}(0)\},\qquad k\in\mathbb N_0 ,
\end{equation}
so that $P_0=\{0\}$, $P_1=\{\pm e_1,\dots,\pm e_d\}$ and $\Z^d\setminus\{0\}=\bigcup_{k\ge1}P_k$. For $n\in P_k$ we put
$\tau_n:=|P_k|$. Since $P_k$ contains the orbit $B_dn$ (Lemma~\ref{lem:bessel}(c)), we have $\tau_n\ge|B_dn|\ge2d$ for
$n\neq0$. Finally, we put
\[
H_*:=H_{e_1};
\]
recall that $G_{e_1}(0)=\max_{n\neq0}G_n(0)$ (Lemma~\ref{lem:unit}), so that $\Gamma_{e_1}$ is the hyperbola of the class $P_1$.

\begin{figure}
\centering
   \includegraphics[width=10cm]{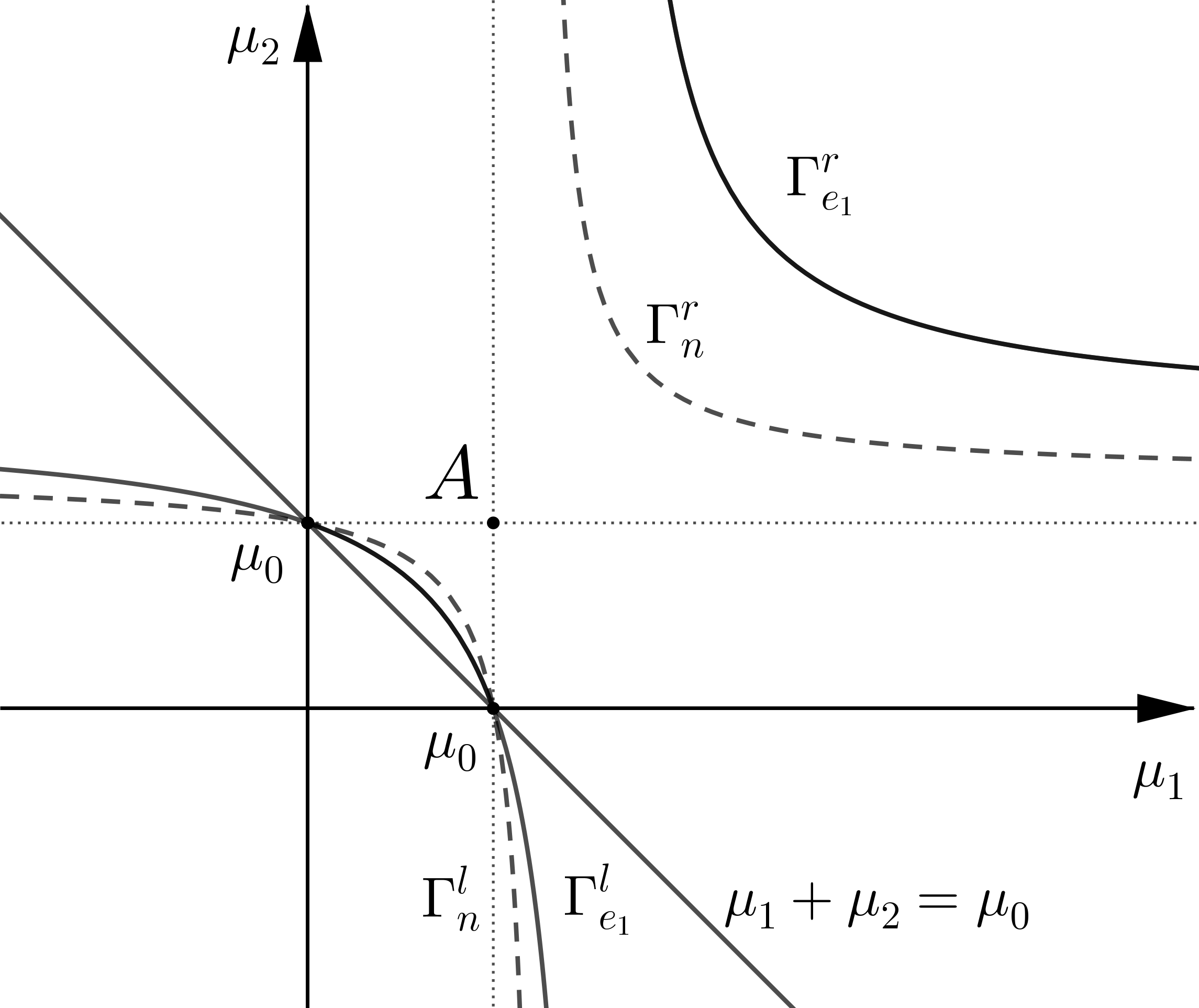}
      \vspace{-0.1cm}\caption{The hyperbolas $\Gamma_n$}
  \label{fig0}
\end{figure}

\begin{lemma}\label{branch}
Let $d\ge3$.

{\rm (a)} If $G_m(0)<G_n(0)$, then the branch $\Gamma_m^r$ lies on the left of $\Gamma_n^r$, i.e. in the set
$\{H_n<0\}$, and the left branches $\Gamma_m^l$ and $\Gamma_n^l$ have exactly two common points, $(\mu_0,0)$ and $(0,\mu_0)$.

{\rm (b)} For every $n\in \mathbb{Z}^d\setminus \{0\}$,
\[
\Gamma_n^r\subset\{(\mu_1,\mu_2):\ \mu_1,\mu_2>\mu_0,\ H_*(\mu_1,\mu_2)\le0\}.
\]

{\rm (c)} As $|n|\to\infty$, the vertices of $\Gamma_n$ tend to the point $(\mu_0,\mu_0)$, and its asymptotes tend to the lines
$\mu_1=\mu_0$ and $\mu_2=\mu_0$.
\end{lemma}

\begin{proof}
By \eqref{hyper_n}, for all $m,n\in\Z^d\setminus\{0\}$,
\begin{equation}\label{eq:Hdiff}
H_n(\mu_1,\mu_2)=H_m(\mu_1,\mu_2)-\mu_1\mu_2\bigl(G_n(0)^2-G_m(0)^2\bigr).
\end{equation}

(a) Let $G_m(0)<G_n(0)$. On the branch $\Gamma_m^r$ we have $H_m=0$ and $\mu_1,\mu_2>\mu_{m,\infty}>0$. Hence, by \eqref{eq:Hdiff},
\[
H_n(\mu_1,\mu_2)=-\mu_1\mu_2\bigl(G_n(0)^2-G_m(0)^2\bigr)<0,\qquad (\mu_1,\mu_2)\in\Gamma_m^r .
\]
Further, let $(\mu_1,\mu_2)$ be a common point of $\Gamma_m$ and $\Gamma_n$, i.e. $H_m(\mu_1,\mu_2)=H_n(\mu_1,\mu_2)=0$. Then
\eqref{eq:Hdiff} gives $\mu_1\mu_2=0$. If $\mu_2=0$, then \eqref{hyper_n} gives $H_n(\mu_1,0)=1-\mu_1/\mu_0=0$, i.e.
$\mu_1=\mu_0$; similarly, if $\mu_1=0$, then $\mu_2=\mu_0$. Thus, $\Gamma_m$ and $\Gamma_n$ have exactly two common points,
$(\mu_0,0)$ and $(0,\mu_0)$, and both of them lie on the left branches.

(b) On the branch $\Gamma_n^r$ we have $H_n=0$ and $\mu_1,\mu_2>\mu_{n,\infty}>\mu_0$. Since $H_*=H_{e_1}$ and
$G_{e_1}(0)\ge G_n(0)$ (Lemma~\ref{lem:unit}), the equality \eqref{eq:Hdiff} gives
\[
H_*(\mu_1,\mu_2)=H_n(\mu_1,\mu_2)-\mu_1\mu_2\bigl(G_{e_1}(0)^2-G_n(0)^2\bigr)\le0,\qquad (\mu_1,\mu_2)\in\Gamma_n^r .
\]

(c) The vertices of $\Gamma_n$ are the points $\bigl(\frac{\mu_0}{1\pm\mu_0G_n(0)},\frac{\mu_0}{1\pm\mu_0G_n(0)}\bigr)$, and its
asymptotes are the lines $\mu_\alpha=\mu_{n,\infty}=\frac{\mu_0}{1-\mu_0^2G_n(0)^2}$, $\alpha=1,2$. Since $G_n(0)\to0$ as
$|n|\to\infty$ (Theorem~\ref{thm:asym0}), the assertion follows. Moreover, $\gamma_n(0)\to0$, i.e. the hyperbola $\Gamma_n$
degenerates into the pair of lines $(\mu_1-\mu_0)(\mu_2-\mu_0)=0$.
\end{proof}

\begin{figure}
\centering
   \includegraphics[width=10cm]{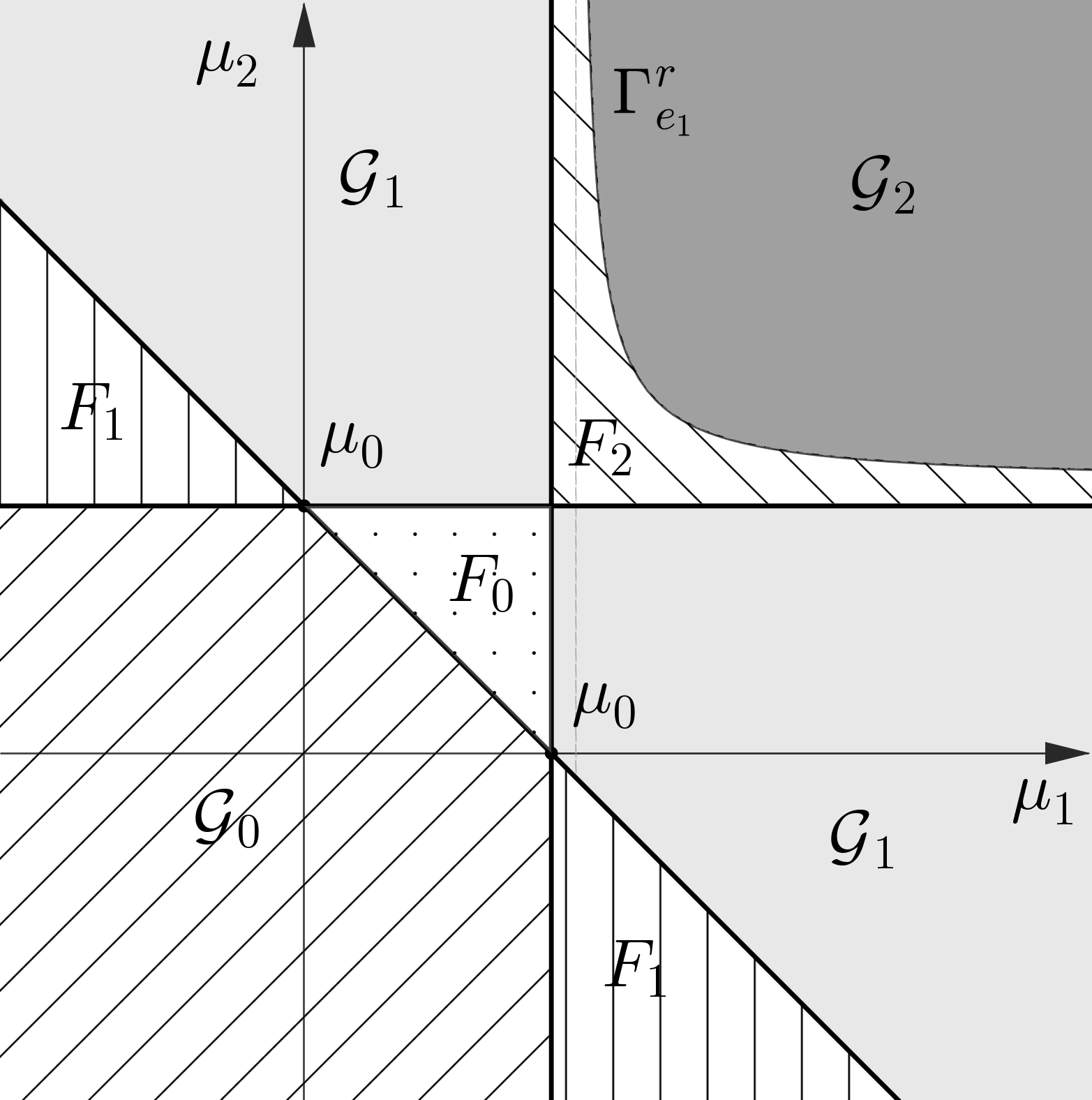}
      \vspace{-0.1cm}\caption{The sets $\mathcal G_0$, $F_0$, $F_1$, $\mathcal G_1$, $F_2$, $\mathcal G_2$; $\Gamma^r_{e_1}$ is the right branch of the hyperbola $\Gamma_{e_1}$}
  \label{fig4}
\end{figure}

The lines $\Gamma_0=\{\mu_1+\mu_2=\mu_0\}$, $\mu_1=\mu_0$, $\mu_2=\mu_0$ and the right branch $\Gamma_{e_1}^r=\{H_*=0,\ \mu_1>\mu_{e_1,\infty}\}$ of the hyperbola $\Gamma_{e_1}$ divide the plane into the
following six disjoint sets, whose union is $\R^2$ (see Figure~\ref{fig4}):
\begin{equation}\label{eq:sixregions}
\begin{aligned}
  \mathcal{G}_0&=\{(\mu_1,\mu_2) \,|\,  \mu_1+\mu_2\leq \mu_0,\ \max(\mu_1,\mu_2)\leq \mu_0\}, \\
  F_1&=\{(\mu_1,\mu_2) \,|\,  \mu_1+\mu_2\leq \mu_0,\ \max(\mu_1,\mu_2)> \mu_0\}, \\
  F_0&=\{(\mu_1,\mu_2) \,|\, \mu_1+\mu_2> \mu_0,\ \max(\mu_1,\mu_2)< \mu_0\},\\
  \mathcal{G}_1&=\{(\mu_1,\mu_2) \,|\, \mu_1+\mu_2> \mu_0,\ \min(\mu_1,\mu_2)\le\mu_0\le \max(\mu_1,\mu_2)\},\\
  F_2&=\{(\mu_1,\mu_2) \,|\, \min(\mu_1,\mu_2)>\mu_0, \ H_*(\mu_1,\mu_2)\leq 0\},\\
  \mathcal{G}_2&=\{(\mu_1,\mu_2) \,|\, \min(\mu_1,\mu_2)>\mu_0,\ H_*(\mu_1,\mu_2)>0 \}.
\end{aligned}
\end{equation}
Note that $F_0\subset(0,\mu_0)^2$, while $F_1$ and $\mathcal G_1$ contain points with a negative coupling.

The next lemma says how these sets lie with respect to the regions \eqref{Regions}; it is the only place where the
geometry of the hyperbolas enters.

\begin{lemma}\label{lem:inclusions}
Let $d\ge3$.

{\rm (a)} $\mathcal G_0\subset\mathcal G_n^{(0)}$, $\mathcal G_1\subset\mathcal G_n^{(1)}$ and $\mathcal G_2\subset\mathcal G_n^{(2)}$
for every $n\in\Z^d\setminus\{0\}$.

{\rm (b)} Let $(\mu_1,\mu_2)\in F_0\cup F_1\cup F_2$. Then there exists $k_0\in\mathbb N_0$ such that, for $n\in P_k$, the point
$(\mu_1,\mu_2)$ belongs to the region given in the following table:
\begin{center}
\begin{tabular}{l|c|c}
 & $1\le k\le k_0$ & $k>k_0$\\ \hline
 $F_0$ & $\mathcal G_n^{(1)}$ & $\mathcal G_n^{(0)}$\\
 $F_1$ & $\mathcal G_n^{(0)}$ & $\mathcal G_n^{(1)}$\\
 $F_2$ & $\mathcal G_n^{(1)}$ & $\mathcal G_n^{(2)}$
\end{tabular}
\end{center}
Moreover, in the case $F_2$ one has $k_0\ge1$.
\end{lemma}

\begin{proof}
By symmetry we may assume $\mu_2\le\mu_1$. We put
\[
X_1=\frac{\mu_1}{\mu_0},\qquad X_2=\frac{\mu_2}{\mu_0},\qquad s_k=\mu_0G_{n_k}(0),\quad k\in\mathbb N .
\]
By Lemma~\ref{lem:bessel}(b) and Theorem~\ref{thm:asym0}, $1>s_1>s_2>\dots\to0$, and by \eqref{hyper_n}, for $n\in P_k$,
\begin{equation}\label{eq:Hxy}
H_n(\mu_1,\mu_2)=(1-X_1)(1-X_2)-X_1X_2\,s_k^2 .
\end{equation}
Recall that $\mu_{n,\infty}=\frac{\mu_0}{1-s^2}$ and $\gamma_n(0)=\frac{\mu_0s}{1-s^2}$ with $s=\mu_0G_n(0)\in(0,1)$; in particular,
\begin{equation}\label{eq:muinfty}
\mu_{n,\infty}-\mu_0=\frac{\mu_0s^2}{1-s^2}<\frac{\mu_0s}{1-s^2}=\gamma_n(0).
\end{equation}
Moreover, by \eqref{hyper_n}, $H_n(\mu_1,\mu_2)$ has the same sign as $(\mu_1-\mu_{n,\infty})(\mu_2-\mu_{n,\infty})-\gamma_n(0)^2$. We
use the following simple facts.

(A) If $\mu_1\le\mu_0$ and $H_n\ge0$, then $(\mu_1,\mu_2)\in\mathcal G_n^{(0)}$. Indeed, $\mu_1\le\mu_0<\mu_{n,\infty}$, and the
assertion follows from the definition \eqref{Regions}.

(B1) If $\mu_1,\mu_2>\mu_0$ and $H_n\ge0$, then $\mu_1>\mu_{n,\infty}$; hence $(\mu_1,\mu_2)\in\Gamma_n^r\subset\mathcal G_n^{(1)}$
if $H_n=0$, and $(\mu_1,\mu_2)\in\mathcal G_n^{(2)}$ if $H_n>0$. Indeed, if $\mu_1=\mu_{n,\infty}$, then $H_n<0$. Let
$\mu_1<\mu_{n,\infty}$ and $H_n\ge0$. Then $(\mu_1-\mu_{n,\infty})(\mu_2-\mu_{n,\infty})\ge\gamma_n(0)^2>0$, so also
$\mu_2<\mu_{n,\infty}$, and
\[
(\mu_{n,\infty}-\mu_1)(\mu_{n,\infty}-\mu_2)\ge\gamma_n(0)^2 .
\]
On the other hand, $0<\mu_{n,\infty}-\mu_\alpha<\mu_{n,\infty}-\mu_0<\gamma_n(0)$, $\alpha=1,2$, by \eqref{eq:muinfty}, which is a
contradiction.

(B2) If $\mu_2\le0$ and $H_n\ge0$, then $(\mu_1,\mu_2)\in\mathcal G_n^{(0)}$. Indeed, if $\mu_2<\mu_{n,\infty}\le\mu_1$, then
$(\mu_1-\mu_{n,\infty})(\mu_2-\mu_{n,\infty})\le0<\gamma_n(0)^2$, i.e. $H_n<0$. Therefore, $H_n\ge0$ and $\mu_2\le0<\mu_{n,\infty}$
imply $\mu_1<\mu_{n,\infty}$, and the assertion follows from \eqref{Regions}.

(C) If $H_n<0$, then $(\mu_1,\mu_2)\in\mathcal G_n^{(1)}$, by the definition \eqref{Regions}.

Now we consider the six sets \eqref{eq:sixregions} separately.

\emph{The set $\mathcal G_0$.} Here $X_1\le1$, $X_2\le1$ and $X_1+X_2\le1$. If $X_1X_2\le0$, then both terms in \eqref{eq:Hxy}
are non-negative. If $X_1,X_2>0$, then
\[
(1-X_1)(1-X_2)=1-X_1-X_2+X_1X_2\ge X_1X_2>X_1X_2\,s_k^2 .
\]
If $X_1,X_2<0$, then $(1-X_1)(1-X_2)=(1+|X_1|)(1+|X_2|)>X_1X_2>X_1X_2\,s_k^2$. Thus, in all cases $H_n\ge0$, and (A) gives
$(\mu_1,\mu_2)\in\mathcal G_n^{(0)}$.

\emph{The set $\mathcal G_1$.} Here $X_2\le1\le X_1$ and $X_1+X_2>1$. Let $X_2\ge0$. Then $(1-X_1)(1-X_2)\le0$ and
$X_1X_2\,s_k^2\ge0$, and these two numbers do not vanish simultaneously: if $X_2=0$, then $X_1>1$, and if $X_1=1$, then
$X_2>0$. Hence $H_n<0$. Let $X_2<0$. Then
\[
H_n=(1-X_1)(1-X_2)-X_1X_2\,s_k^2<(1-X_1)(1-X_2)-X_1X_2=1-X_1-X_2<0 .
\]
By (C), $(\mu_1,\mu_2)\in\mathcal G_n^{(1)}$.

\emph{The set $F_0$.} Here $0<X_2\le X_1<1$ and $X_1+X_2>1$. Therefore,
\[
\theta_0:=\frac{(1-X_1)(1-X_2)}{X_1X_2}\in(0,1),
\]
since $(1-X_1)(1-X_2)-X_1X_2=1-X_1-X_2<0$, and $H_n<0$ if and only if $s_k^2>\theta_0$. Let
$k_0=\#\{k\ge1:\ s_k^2>\theta_0\}$. By (C), $(\mu_1,\mu_2)\in\mathcal G_n^{(1)}$ for $1\le k\le k_0$, and by (A),
$(\mu_1,\mu_2)\in\mathcal G_n^{(0)}$ for $k>k_0$.

\emph{The set $F_1$.} Here $X_1>1$ and $X_2\le1-X_1<0$. Then
\[
H_n=X_1|X_2|\,s_k^2-(X_1-1)(1+|X_2|),
\]
and $H_n<0$ if and only if
\[
s_k^2<\theta_1:=\frac{(X_1-1)(1+|X_2|)}{X_1|X_2|} .
\]
Moreover, $\theta_1\in(0,1]$, because $(X_1-1)(1+|X_2|)-X_1|X_2|=X_1-1-|X_2|=X_1+X_2-1\le0$. Let
$k_0=\#\{k\ge1:\ s_k^2\ge\theta_1\}$. For $k>k_0$ we have $H_n<0$, and $(\mu_1,\mu_2)\in\mathcal G_n^{(1)}$ by (C). For
$1\le k\le k_0$ we have $H_n\ge0$ and $\mu_2<0$, and $(\mu_1,\mu_2)\in\mathcal G_n^{(0)}$ by (B2).

\emph{The sets $F_2$ and $\mathcal G_2$.} Here $X_1,X_2>1$. Therefore,
\[
\rho:=\frac{(X_1-1)(X_2-1)}{X_1X_2}\in(0,1),
\]
and $H_n>0$ if and only if $s_k^2<\rho$. Let $k_0=\#\{k\ge1:\ s_k^2\ge\rho\}$. For $1\le k\le k_0$ we have $H_n\le0$, and
$(\mu_1,\mu_2)\in\mathcal G_n^{(1)}$ by (C) and (B1). For $k>k_0$ we have $H_n>0$, and $(\mu_1,\mu_2)\in\mathcal G_n^{(2)}$ by (B1).
Finally, $H_*=H_{e_1}$ and $s_1=\mu_0G_{e_1}(0)$, so $H_*>0$ if and only if $s_1^2<\rho$, i.e. if and only if $k_0=0$. Thus,
$k_0=0$ on $\mathcal G_2$, which gives $\mathcal G_2\subset\mathcal G_n^{(2)}$ for all $n\ne0$, and $k_0\ge1$ on $F_2$.
\end{proof}

\begin{remark}\label{rem:k0}
The proof gives $k_0$ explicitly: it is the number of classes $P_k$, $k\ge1$, with $(\mu_0G_{n_k}(0))^2>\theta_0$ (in $F_0$),
$\ge\theta_1$ (in $F_1$), or $\ge\rho$ (in $F_2$). In particular $k_0=0$ on the segment $\{\mu_1+\mu_2=\mu_0,\ \max(\mu_1,\mu_2)>\mu_0\}$ of
$F_1$, since there $\theta_1=1$.
\end{remark}

\subsection{The discrete spectrum}

Combining Lemmas~\ref{G_Region_} and \ref{lem:inclusions} we obtain the number and location of the zeros of
$\Dt_n$ in each of the six sets.

\begin{lemma}\label{main-lemma_reg}
Let $\mu_2\le\mu_1$ and $n\in\Z^d\setminus\{0\}$, and let $k_0$ be as in Lemma~\ref{lem:inclusions}.
\begin{enumerate}
\item[(a)] If $(\mu_1,\mu_2)\in \mathcal{G}_0$, then $\widetilde{D}_n$ has no zeros in $(-\infty,0)$.
\item[(b)] If $(\mu_1,\mu_2)\in F_0$, then $\widetilde{D}_n$ has a unique zero $z_n\in(-\infty,0)$ if $n\in P_k$, $1\le k\le k_0$,
and no zeros in $(-\infty,0)$ if $n\in P_k$, $k>k_0$.
\item[(c)] If $(\mu_1,\mu_2)\in F_1$, then $\widetilde{D}_n$ has no zeros in $(-\infty,0)$ if $n\in P_k$, $1\le k\le k_0$, and a
unique zero $z_n\in(z_1^0,0)$ if $n\in P_k$, $k>k_0$.
\item[(d)] If $(\mu_1,\mu_2)\in \mathcal{G}_1$, then $\widetilde{D}_n$ has a unique zero $z_n$ in $(-\infty,0)$, and
\[
z_n\in (z_1^0,0)\ \text{ if }\mu_2<0,\qquad z_n=z_1^0\ \text{ if }\mu_2=0,\qquad z_n\in (-\infty,z_1^0)\ \text{ if }\mu_2>0 .
\]
\item[(e)] If $(\mu_1,\mu_2)\in F_2$, then $\widetilde{D}_n$ has a unique zero $z_n\in(-\infty,z_1^0)$ if $n\in P_k$, $1\le k\le k_0$,
and exactly two zeros $z_n\in(-\infty,z_1^0)$ and $\zeta_n\in(z_2^0,0)$ if $n\in P_k$, $k>k_0$.
\item[(f)] If $(\mu_1,\mu_2)\in \mathcal{G}_2$, then $\widetilde{D}_n$ has exactly two zeros $z_n\in(-\infty,z_1^0)$ and
$\zeta_n\in(z_2^0,0)$.
\end{enumerate}
All these zeros are simple.
\end{lemma}

\begin{proof}
Each statement follows from Lemma~\ref{lem:inclusions}, which tells in which region $\mathcal G_n^{(j)}$ the point lies, and
Lemma~\ref{G_Region_}, which gives the number of zeros in that region. For the location of $z_n$ note that $\mu_1\mu_2>0$ in
$F_0$, $F_2$ and $\mathcal G_2$, while $\mu_2<0<\mu_1$ in $F_1$ (because $\mu_1+\mu_2\le\mu_0<\mu_1$); in $F_0$ we have
$\mu_1<\mu_0$, so $z_1^0=0$ by our convention.
\end{proof}

The following lemma describes the eigenvalues of $H(K)$ in the subspace $\mathcal L_0$.
\begin{lemma}\label{lemma_11}
(a) If $\mu_1+\mu_2\leq \mu_0$, then $H(K)$ has no eigenfunctions in the space $\mathcal{L}_0$ with eigenvalues in $(-\infty,-\mu_3)$ for any $\mu_3>0$.

(b) If $\mu_1+\mu_2>\mu_0$, then $H(K)$ has a unique eigenfunction in the space $\mathcal{L}_0$ for any $\mu_3>0$, and the corresponding eigenvalue lies below $-\mu_3$.

(c) If $\mu_1+\mu_2= \mu_0$, then $-\mu_3$ is a threshold resonance of $H(K)$ for $d=3,4$ and a threshold eigenvalue of $H(K)$
for $d\ge5$ (see Definition \ref{reson def even}).
\end{lemma}
\begin{proof}
Recall that
\begin{equation*}
\mathcal{L}_0=\{f(p,q)=g(p+q)|g\in L^2(\mathbb{T}^d)\}.
\end{equation*}
Again, we prove the theorem for $H(0)$ using the unitarily equivalence of $H(0)$ and $H(K)$.

  The equation
\begin{equation*}
   H(0)f=zf, \,\, f\in \mathcal{L}_0,
\end{equation*}
  has a solution if and only if the equation
  \begin{equation}\label{delta_3}
  c\big (1-(\mu_1+\mu_2)G_0(\mu_3+z) \big)=0, \,\, c\in \mathbb{C},
  \end{equation}
  has one, and their solutions are related by
\begin{equation}\label{f_3_sol}
 f(p,q):=g(p+q)=\frac{\mu_1+\mu_2}{\eps_3(-p-q)-z}c,
\end{equation}
where
\begin{equation*}
c=\frac{1}{(2\pi )^d}\int_{\mathbb{T}^d}g(t)dt.
\end{equation*}

Equation \eqref{delta_3} has a nontrivial solution if and only if the equation
\begin{equation*}
\Delta_3(z)=1-(\mu_1+\mu_2)G_0(\mu_3+z)=0
\end{equation*}
 has one. The function $\Delta_3(z)$ is defined for $z\leq -\mu_3$ and
$\lim_{z\to-\infty}\Delta_3(z)=1$. If $\mu_1+\mu_2\le0$, then $\Delta_3\ge1$. If $\mu_1+\mu_2>0$, then $\Delta_3$ is strictly
decreasing on $(-\infty,-\mu_3]$, since $G_0$ is positive and strictly increasing on $(-\infty,0]$ (Lemma~\ref{lem:bessel}).

(a) If $0<\mu_1+\mu_2\le\mu_0$, then
$\Delta_3(z)>\Delta_3(-\mu_3)=1-(\mu_1+\mu_2)G_0(0)\ge 1-\mu_0/\mu_0=0$ for $z<-\mu_3$, so $\Delta_3$ has no zeros in $(-\infty, -\mu_3)$.

(b) If $\mu_1+\mu_2> \mu_0$, then
$ \Delta_3(-\mu_3)=1-(\mu_1+\mu_2)G_0(0)<1-\mu_0/\mu_0=0$, therefore $\Delta_3(z)$ has a unique zero in $(-\infty, -\mu_3)$ due to its monotonicity.

(c) If $\mu_1+\mu_2= \mu_0$, then
$ \Delta_3(-\mu_3)=0$, and the solution \eqref{f_3_sol} with $z=-\mu_3$ is $f(p,q)=(\mu_1+\mu_2)c/\eps_3(-p-q)$. Since
$\eps_3(t)^{-1}\sim2m_3|t|^{-2}$ as $t\to0$, it lies in $L^1\setminus L^2$ for $d=3,4$ and in $L^2$ for $d\ge5$.
\end{proof}

We denote by $\sigma_p^-(H(K))$ the set of eigenvalues of $H(K)$ lying in $(-\infty,0)\setminus\{z_1^0,z_2^0,-\mu_3,\frac{2d}{m_3}-\mu_3\}$, i.e. we exclude the isolated points and the edges of the essential spectrum; the eigenvalues at the edges $-\mu_3$ and $0$ are studied in Sections~\ref{sec:thr} and \ref{sec:thr5}. Since $V_3$
vanishes on $\mathcal L_0^\perp$, Lemmas~\ref{lemma_1} and \ref{chan_spectr} give
$(-\infty,0)\cap\sigma_{ess}(H^1(K))\subset\{z_1^0,z_2^0\}$, so Lemma~\ref{main-lemma} applies to all points of
$\sigma_p^-(H(K))$ that are not eigenvalues of $H^0(K)$. Let $\eta$ be the eigenvalue of $H(K)$ in $\mathcal L_0$ given by
Lemma~\ref{lemma_11}(b) (it exists iff $\mu_1+\mu_2>\mu_0$). Lemmas~\ref{main-lemma}, \ref{main-lemma_reg} and \ref{lemma_11} give
the first main result of the paper.


\begin{theorem}\label{main_theorem}
Let $d\ge3$, $\mu_2\le\mu_1$ and $\mu_3>0$, and let $k_0$ be as in Lemma~\ref{lem:inclusions}. Assume, in addition, that
$\mu_1+\mu_2\ge-\mu_0$ or $\mu_3\le\frac{2d}{m_3}$ (see Remark~\ref{rem:etaplus}).
\begin{enumerate}
\item[(a)] If $(\mu_1,\mu_2)\in \mathcal{G}_0$, then $\sigma_p^{-}(H(K))=\varnothing$.
\item[(b)] If $(\mu_1,\mu_2)\in F_0$, then $\sigma_p^{-}(H(K))$ is a finite non-empty set,
\[
\sigma_p^{-}(H(K))=\{\eta\}\cup\bigcup_{k=1}^{k_0}\bigcup_{n\in P_k}\{z_n\},\qquad z_n<0 .
\]
Here $k_0=0$, i.e. $\sigma_p^{-}(H(K))=\{\eta\}$, if and only if $H_*(\mu_1,\mu_2)\ge0$, i.e. if and only if $(\mu_1,\mu_2)$ lies
between the line $\mu_1+\mu_2=\mu_0$ and the left branch $\Gamma^l_{e_1}$ (including $\Gamma^l_{e_1}$).
\item[(c)] If $(\mu_1,\mu_2)\in F_1$, then $\sigma_p^{-}(H(K))$ is an infinite set,
\[
\sigma_p^{-}(H(K))=\bigcup_{k=k_0+1}^{\infty}\bigcup_{n\in P_k}\{z_n\},\qquad z_n\in (z_1^0,0).
\]
Here $k_0=0$, i.e. $z_n$ exists for every $n\neq0$, if and only if $H_*(\mu_1,\mu_2)<0$.
\item[(d)] If $(\mu_1,\mu_2)\in \mathcal{G}_1$ and $\mu_2\neq0$, then $\sigma_p^{-}(H(K))$ is an infinite set,
\[
\sigma_p^{-}(H(K))=\{\eta\}\cup\bigcup_{n\in \mathbb{Z}^d\setminus\{0\}}\{z_n\},
\]
where $z_n\in (z_1^0,0)$ if $\mu_2<0$ and $z_n\in(-\infty,z_1^0)$ if $\mu_2>0$. If $\mu_2=0$, then $\sigma_p^-(H(K))=\{\eta\}$ and
$z_1^0$ is an eigenvalue of $H(K)$ of infinite multiplicity.
\item[(e)] If $(\mu_1,\mu_2)\in F_2$, then $k_0\ge1$ and
\[
\sigma_p^{-}(H(K))=\{\eta\}\cup\bigcup_{n\in \mathbb{Z}^d\setminus\{0\}}\{z_n\}\cup\bigcup_{k=k_0+1}^{\infty}\bigcup_{n\in P_k}\{\zeta_n\},
\qquad z_n\in (-\infty,z_1^0),\quad \zeta_n\in (z_2^0,0).
\]
\item[(f)] If $(\mu_1,\mu_2)\in \mathcal{G}_2$, then
\[
\sigma_p^{-}(H(K))=\{\eta\}\cup\bigcup_{n\in \mathbb{Z}^d\setminus\{0\}}\{z_n,\zeta_n\},\qquad z_n\in (-\infty,z_1^0),\quad \zeta_n\in (z_2^0,0).
\]
\end{enumerate}
\end{theorem}

\begin{proof}
By \eqref{disc},
\[
\sigma_p(H(K))=\sigma_p(H^0(K))\cup\sigma_p(H^1(K)).
\]
First we consider the operator $H^0(K)$. By Lemma~\ref{lemma_11}, the only eigenvalue of $H^0(K)$ in $(-\infty,-\mu_3)$
is $\eta$, which exists if and only if $\mu_1+\mu_2>\mu_0$, i.e. in the sets $F_0$, $\mathcal G_1$, $F_2$ and $\mathcal G_2$. The
interval $[-\mu_3,\frac{2d}{m_3}-\mu_3]$ is the essential spectrum of $H^0(K)$, and $H^0(K)$ has no eigenvalues in its interior,
since $H^0(K)$ is a rank-one perturbation of the multiplication operator by $\eps_3-\mu_3$. Finally, by
Remark~\ref{rem:etaplus}, under our assumptions $H^0(K)$ has no eigenvalues in $(\frac{2d}{m_3}-\mu_3,0)$.

Now we consider the operator $H^1(K)$. Since $V_3$ vanishes on $\mathcal L_0^\perp$, Lemmas~\ref{lemma_1} and
\ref{chan_spectr} give $(-\infty,0)\cap\sigma_{ess}(H^1(K))\subset\{z_1^0,z_2^0\}$. By Lemma~\ref{main-lemma}, a number
$z\in(-\infty,0)\setminus\{z_1^0,z_2^0\}$ is an eigenvalue of $H^1(K)$ if and only if $D_n(z)=0$ for some $n\neq0$, i.e.
if and only if $\Dt_n(z)=0$, because $\Delta_1(z)\Delta_2(z)\neq0$ at such $z$. Therefore, for $\mu_2\neq0$ assertions
(a)--(f) follow from Lemma~\ref{main-lemma_reg}.

If $\mu_2=0$, then $H^1(K)=H_0(K)-V_1$ is the restriction of the channel operator $H_1(K)$ to $\mathcal L_0^\perp$. By
Lemma~\ref{chan_spectr}, its spectrum in $(-\infty,0)$ consists of the point $z_1^0$, which is an eigenvalue of infinite
multiplicity.

The characterization of the case $k_0=0$ in (b) and (c) follows from the proof of Lemma~\ref{lem:inclusions}. Indeed,
$H_*=H_{e_1}$ and $s_1=\mu_0G_{e_1}(0)$, so that, by \eqref{eq:Hxy}, $H_*(\mu_1,\mu_2)\ge0$ if and only if $s_1^2\le\theta_0$ in $F_0$,
and $H_*(\mu_1,\mu_2)<0$ if and only if $s_1^2<\theta_1$ in $F_1$. Since $s_1>s_2>\dots$, we have $k_0=0$ if and only if
$s_1^2\le\theta_0$ in $F_0$, and if and only if $s_1^2<\theta_1$ in $F_1$. Finally, the points of $F_0$ with $H_*\ge0$ are exactly
the points between the line $\mu_1+\mu_2=\mu_0$ and $\Gamma^l_{e_1}$, including $\Gamma^l_{e_1}$, since in $F_0$ we have
$\mu_1,\mu_2<\mu_0<\mu_{e_1,\infty}$.

It remains to show that the sets in (c)--(f) are infinite. By Theorem~\ref{theorem_2} below, $z_n\to z_1^0$ and
$\zeta_n\to z_2^0$ as $|n|\to\infty$, while $z_n\neq z_1^0$ and $\zeta_n\neq z_2^0$. Hence the sequences $\{z_n\}$ and
$\{\zeta_n\}$ contain infinitely many distinct numbers.
\end{proof}

\begin{remark}\label{rem:etaplus}
Lemma~\ref{lemma_11} concerns the eigenvalues of $H^0(K)$ below its essential spectrum $[-\mu_3,\frac{2d}{m_3}-\mu_3]$.
Above it, the same arguments together with the equality $G_0\bigl(\frac{2d}{m_3}+\lambda\bigr)=-G_0(-\lambda)$, $\lambda>0$
(Proposition~\ref{prop:sym}(c)), show the following: $H^0(K)$ has an eigenvalue in $(\frac{2d}{m_3}-\mu_3,\infty)$ if and
only if $\mu_1+\mu_2<-\mu_0$. This eigenvalue is unique and equals
\[
\eta^+=\frac{2d}{m_3}-\mu_3+\lambda^+,
\]
where $\lambda^+>0$ is the unique solution of $1+(\mu_1+\mu_2)G_0(-\lambda)=0$. It is negative if and only if
$\mu_3>\frac{2d}{m_3}+\lambda^+$, and in this case it has to be added to the sets in (a) and (c) of Theorem~\ref{main_theorem}.
For $\mu_1+\mu_2\ge-\mu_0$ or $\mu_3\le\frac{2d}{m_3}$ we always have $\eta^+\notin(-\infty,0)$.
\end{remark}

\begin{remark}
(1) The eigenvalues $z_n$ and $\zeta_n$ are constant on the orbit of $n$ under permutations and sign changes of the
coordinates, so their multiplicity is at least the size of this orbit (see Remark~\ref{rem:mult}). (2) The numbers $z_1^0$ and $z_2^0$ do not depend on $\mu_3$, and according to Lemma~\ref{lemma_4}
they may lie either in the essential spectrum of $H(K)$ or in a gap of it. For example, if
$-\mu_3<z_1^0<-\mu_3+2d/m_3$ (resp.\ $-\mu_3+2d/m_3<z_1^0<0$), then $z_1^0$ lies in $\sigma_{ess}(H(K))$ (resp.\ in a gap of
the essential spectrum). In these cases, by Theorem~\ref{main_theorem}, $H(K)$ has infinitely many eigenvalues embedded in
the essential spectrum, resp.\ lying in a gap of it.
\end{remark}

\begin{remark}[Corrections to earlier work]\label{rem:corrections}
(1) In \cite[Lemma~5.2, Theorem~5.7]{MA-CAOT}, \cite[Lemma~7, Theorem~1]{MA24Lob}, \cite[Lemma~4.3, Theorem~5.1]{MuAk24} and
\cite[Lemmas~7, 8]{Al23} the determinant of $H^1(K)$ is written as a product over all $n$, including $n=0$, and the zero of
the factor with $n=0$ is listed among the eigenvalues. As shown in the proof of Lemma~\ref{main-lemma}, the corresponding
function depends only on $p+q$, i.e.\ it lies in $\mathcal L_0$, not in $\mathcal L_0^\perp$; the eigenvalue of $H(K)$ in $\mathcal L_0$
is $\eta$ (Lemma~\ref{lemma_11}), which differs from the zero of $\Dt_0$ by the shift by $-\mu_3$. All other statements of those
theorems remain valid with $n$ restricted to $n\neq0$.

(2) The constant of the hyperbolas $\Gamma_n$ in \cite[Section~5]{MA-CAOT} should be $\gamma_n(0)^2=(\mu_0\,\mu_{n,\infty}\,G_n(0))^2$,
so that the vertices of $\Gamma_n$ are $\bigl(\frac{\mu_0}{1\pm\mu_0G_n(0)},\frac{\mu_0}{1\pm\mu_0G_n(0)}\bigr)$ (Section~\ref{section_4}). The
threshold multiplicities of \cite[Theorem~6.3]{MA-CAOT} are corrected in Theorem~\ref{main_theorem_2} below.
\end{remark}

\begin{theorem}\label{theorem_2}
Let $d\ge3$ and $\mu_2\le\mu_1$.
\begin{enumerate}
\item[(a)] Let $(\mu_1,\mu_2)\in F_1\cup\mathcal{G}_1\cup F_2\cup \mathcal{G}_2$ and $\mu_2\ne0$. Then $\lim\limits_{|n|\to\infty}z_n=z_1^0$.
\item[(b)] Let $(\mu_1,\mu_2)\in F_2\cup \mathcal{G}_2$. Then $\lim\limits_{|n|\to\infty}\zeta_n=z_2^0$.
\end{enumerate}
Here, for $(\mu_1,\mu_2)\in F_1$ (resp. $F_2$ in (b)), the limit is taken over those $n$ for which the eigenvalue $z_n$
(resp. $\zeta_n$) exists, i.e. over $n\in P_k$, $k>k_0$ (Lemma~\ref{main-lemma_reg}).
\end{theorem}

\begin{proof}
(a) By \eqref{wDet_n}, the eigenvalue $z_n$ satisfies the equality
\begin{equation}\label{eq:th2bal}
\Delta_1(z_n)\Delta_2(z_n)=\mu_1\mu_2G_n(z_n)^2 .
\end{equation}
Since $G_n$ is positive and increasing on $(-\infty,0)$ (Lemma~\ref{lem:bessel}), we have
\[
0<G_n(z_n)\le G_n(0)\to0\quad\text{as } |n|\to\infty
\]
(Theorem~\ref{thm:asym0}). Hence $\Delta_1(z_n)\Delta_2(z_n)\to0$. We show that $\Delta_1(z_n)\to0$.

Let $\mu_2<0$. Then $\Delta_2(z)=1+|\mu_2|G_0(z)\ge1$, and \eqref{eq:th2bal} gives $|\Delta_1(z_n)|\le|\mu_1\mu_2|\,G_n(z_n)^2\to0$.

Let $\mu_2>0$. Then $z_n<z_1^0$ (Lemma~\ref{main-lemma_reg}), and hence $\Delta_1(z_n)>0$. Moreover,
\[
\Delta_2(z_n)-\Delta_1(z_n)=(\mu_1-\mu_2)\,G_0(z_n)\ge0,
\]
i.e. $0<\Delta_1(z_n)\le\Delta_2(z_n)$. Therefore, $\Delta_1(z_n)^2\le\Delta_1(z_n)\Delta_2(z_n)\to0$.

Thus, in both cases $\Delta_1(z_n)\to0$. The function $\Delta_1=1-\mu_1G_0$ is continuous and strictly decreasing on
$(-\infty,0]$, with $\Delta_1(-\infty)=1$ and the unique zero $z_1^0$ (which is $0$ if $\mu_1=\mu_0$). Hence its inverse is
continuous, and $\Delta_1(z_n)\to0$ implies $z_n\to z_1^0$.

(b) Let $(\mu_1,\mu_2)\in F_2\cup\mathcal G_2$, so that $\mu_1\ge\mu_2>\mu_0$. Now $z_2^0<\zeta_n<0$, and hence $\Delta_2(\zeta_n)<0$.
As in (a),
\[
\Delta_1(\zeta_n)-\Delta_2(\zeta_n)=-(\mu_1-\mu_2)\,G_0(\zeta_n)\le0,
\]
i.e. $\Delta_1(\zeta_n)\le\Delta_2(\zeta_n)<0$. Therefore,
\[
\Delta_2(\zeta_n)^2\le\Delta_1(\zeta_n)\Delta_2(\zeta_n)=\mu_1\mu_2G_n(\zeta_n)^2\le\mu_1\mu_2G_n(0)^2\to0 .
\]
Hence $\Delta_2(\zeta_n)\to0$, and, since $\Delta_2$ is continuous and strictly decreasing on $(-\infty,0]$ with the unique
zero $z_2^0$, we obtain $\zeta_n\to z_2^0$.
\end{proof}

\begin{remark}[The cases $d=1,2$]\label{rem:d12}
For $d=1,2$ the function $1/\eps_3$ is not integrable on $\T^d$, so $G_0(z)\to+\infty$ as $z\to0^-$ and $\mu_0=0$; hence
$z_\alpha^0$ exists for every $\mu_\alpha>0$. On the other hand, the difference $G_0(z)-G_n(z)$, $n\neq0$, has the finite limit
\[
\delta_n=\frac1{(2\pi)^d}\int_{\T^d}\frac{1-\cos(n,t)}{\eps_3(t)}\,dt\in(0,\infty),
\]
with $\delta_n=m_3|n|$ for $d=1$ and $\delta_n=\frac{m_3}{\pi}\ln|n|+O(1)$ for $d=2$ \cite{Sp76}. Consequently, both $\mu_n(z)$ and
$\gamma_n(z)$ tend to $c_n=\frac1{2\delta_n}$ as $z\to0^-$, and the limiting hyperbola $\Gamma_n$ takes the form
$\mu_1\mu_2=c_n(\mu_1+\mu_2)$, i.e. $\frac1{\mu_1}+\frac1{\mu_2}=2\delta_n$; it passes through the origin. The argument of
Lemma~\ref{G_Region_} carries over to this case (for $d=1$ and $|n|=1$ the function $\gamma_n\equiv\frac1{2m_3}$ is constant,
which does not affect the proof). In particular, if $\mu_1\ge\mu_2>0$, then $\Dt_n$ has a zero $z_n<z_1^0$ for every $n\neq0$,
and a second zero $\zeta_n\in(z_2^0,0)$ if and only if $\frac1{\mu_1}+\frac1{\mu_2}<2\delta_n$, i.e. for all but finitely many $n$.
There are no threshold phenomena at $0$. For $d=1$ these results were obtained in \cite{MA24Lob}, and for $d=2$ and
attractive couplings in \cite{muminov2022}; we do not reproduce the details here.
\end{remark}

\subsection{Symmetries and eigenvalues above the essential spectrum}\label{sec:sym}
Theorem~\ref{main_theorem} describes the eigenvalues of $H(K)$ below the essential spectrum. Three symmetries of the
model allow us to transfer this result to other situations. To show the dependence on the couplings, we write
$H(K)=H(K;\mu_1,\mu_2,\mu_3)$, and we use the coordinates of Section~\ref{section_4}, in which $H_0(K)$ is the multiplication
operator by the function $\eps_3(K-p-q)$ and
\[
(V_1f)(p,q)=\frac{\mu_1}{(2\pi)^d}\int_{\T^d}f(p,t)\,dt,\quad
(V_2f)(p,q)=\frac{\mu_2}{(2\pi)^d}\int_{\T^d}f(t,q)\,dt,\quad
(V_3f)(p,q)=\frac{\mu_3}{(2\pi)^d}\int_{\T^d}f(t,p+q-t)\,dt .
\]
Let $\bar\pi=(\pi,\dots,\pi)\in\T^d$, and let $B_d$ be the hyperoctahedral group, i.e. the group of permutations and sign
changes of the coordinates. We define the unitary operators
\[
(Sf)(p,q)=f(q,p),\qquad (R_gf)(p,q)=f(gp,gq),\quad g\in B_d,\qquad (Uf)(p,q)=f(p+\bar\pi,q)
\]
on $L^2((\T^d)^2)$.

\begin{proposition}\label{prop:sym}
For every $K\in\T^d$ the following assertions hold.
\begin{enumerate}
\item[(a)] \emph{(interchange of the heavy particles)} $S\,H(K;\mu_1,\mu_2,\mu_3)\,S^{-1}=H(K;\mu_2,\mu_1,\mu_3)$.
\item[(b)] \emph{(lattice symmetry)} $R_g\,H(K;\mu_1,\mu_2,\mu_3)\,R_g^{-1}=H(g^{-1}K;\mu_1,\mu_2,\mu_3)$, $g\in B_d$. In
particular, $R_g$ commutes with $H(0)$.
\item[(c)] \emph{(spectral reflection)}
\begin{equation}\label{eq:reflection}
U\,H(K;\mu_1,\mu_2,\mu_3)\,U^{-1}=\frac{2d}{m_3}-H(K;-\mu_1,-\mu_2,-\mu_3).
\end{equation}
\end{enumerate}
Moreover, the operators $S$, $R_g$ and $U$ leave the subspaces $\mathcal L_0$ and $\mathcal L_0^\perp$ invariant.
\end{proposition}

\begin{proof}
(a) The function $\eps_3(K-p-q)$ is symmetric in $(p,q)$, and $V_3f$ depends only on $p+q$, with
\[
\int_{\T^d}f(s-t,t)\,dt=\int_{\T^d}f(t,s-t)\,dt .
\]
Hence $S$ commutes with $H_0(K)$ and $V_3$. Further, a direct computation gives
\[
(SV_1S^{-1}f)(p,q)=\frac{\mu_1}{(2\pi)^d}\int_{\T^d}f(t,q)\,dt,\qquad
(SV_2S^{-1}f)(p,q)=\frac{\mu_2}{(2\pi)^d}\int_{\T^d}f(p,t)\,dt,
\]
i.e. $SV_1S^{-1}$ and $SV_2S^{-1}$ are the operators $V_2$ and $V_1$ with the couplings interchanged.

(b) The operator $R_gH_0(K)R_g^{-1}$ is the multiplication operator by the function
\[
\eps_3\bigl(K-g(p+q)\bigr)=\eps_3\bigl(g^{-1}K-p-q\bigr),
\]
since $\eps_3$ is $B_d$-invariant. Moreover, $g$ preserves the Haar measure on $\T^d$, and the substitution $t\mapsto gt$
shows that $R_g$ commutes with $V_1$, $V_2$ and $V_3$. For $K=0$ we have $g^{-1}K=0$, and hence $R_g$ commutes with $H(0)$.

(c) Since $\cos(t_j+\pi)=-\cos t_j$, we have
\[
\eps_3(t+\bar\pi)=\frac{2d}{m_3}-\eps_3(t),\qquad t\in\T^d,
\]
and therefore $UH_0(K)U^{-1}=\frac{2d}{m_3}-H_0(K)$. The operators $V_\alpha$, $\alpha=1,2,3$, commute with $U$: this is clear
for $V_1$ and $V_2$, and for $V_3$ it follows from the substitution $t\mapsto t+\bar\pi$. Since $V_\alpha$ is linear in
$\mu_\alpha$, we obtain
\[
U\bigl(H_0(K)-V_1-V_2-V_3\bigr)U^{-1}=\frac{2d}{m_3}-H_0(K)-(V_1+V_2+V_3)=\frac{2d}{m_3}-H(K;-\mu_1,-\mu_2,-\mu_3).
\]

Finally, each of the operators $S$, $R_g$ and $U$ maps functions of the form $g(p+q)$ to functions of the same form, i.e.
it leaves $\mathcal L_0$ invariant. Since these operators are unitary, they also leave $\mathcal L_0^\perp$ invariant.
\end{proof}

\begin{corollary}\label{cor:above}
{\rm (i)} A number $z$ is an eigenvalue of $H(K;\mu_1,\mu_2,\mu_3)$ if and only if $\frac{2d}{m_3}-z$ is an eigenvalue of
$H(K;-\mu_1,-\mu_2,-\mu_3)$, and their multiplicities coincide. The same holds for the essential spectrum and for the
threshold eigenvalues and threshold resonances.

{\rm (ii)} Let $\mathcal G_0^{r},F_0^{r},F_1^{r},\mathcal G_1^{r},F_2^{r},\mathcal G_2^{r}$ be the reflections of the sets
\eqref{eq:sixregions} with respect to the origin of the $(\mu_1,\mu_2)$-plane. If $(\mu_1,\mu_2)$ belongs to one of these
sets, then the eigenvalues of $H^1(K)$ in $(\frac{2d}{m_3},\infty)$ are the numbers $\frac{2d}{m_3}-z_n$ and
$\frac{2d}{m_3}-\zeta_n$, where $z_n$ and $\zeta_n$ are the eigenvalues described in Theorem~\ref{main_theorem} for the
couplings $(-\mu_1,-\mu_2)$. They accumulate at the points $\frac{2d}{m_3}-z_\alpha^0(-\mu_\alpha)$, which exist if and only if
$\mu_\alpha<-\mu_0$, and the asymptotics of Section~\ref{sec:asev} remain valid without changes.

{\rm (iii)} The eigenvalues $z_n$ and $\zeta_n$ are constant on the orbits $B_dn$, and their multiplicity is at least
$|B_dn|\ge2d$ (cf. Lemma~\ref{lem:bessel}(c) and Remark~\ref{rem:mult}). Moreover, the assumption $\mu_2\le\mu_1$ made in
this section is no loss of generality.
\end{corollary}

\begin{proof}
(i) and (ii) follow from \eqref{eq:reflection} and Theorem~\ref{main_theorem}, since $U$ leaves $\mathcal L_0^\perp$ invariant,
maps $L^1((\T^d)^2)$ onto itself and maps the half-line $(-\infty,0)$ onto $(\frac{2d}{m_3},\infty)$ under the reflection
$z\mapsto\frac{2d}{m_3}-z$.

(iii) All operators $H(K)$, $K\in\T^d$, are unitarily equivalent to $H(0)$, and by Proposition~\ref{prop:sym}(b) the
operator $R_g$ commutes with $H(0)$. Hence, if $f$ is an eigenfunction of $H(0)$ corresponding to $z_n$, then $R_gf$ is an
eigenfunction corresponding to the same eigenvalue, and it is associated with the index $gn$. This gives the first
assertion. The second one follows from Proposition~\ref{prop:sym}(a).
\end{proof}

\begin{remark}
Thus, strongly \emph{repulsive} couplings, $\mu_\alpha<-\mu_0$, produce bound states \emph{above} the essential spectrum,
and for $(\mu_1,\mu_2)\in F_1^r\cup\mathcal G_1^r\cup F_2^r\cup\mathcal G_2^r$ there are infinitely many of them. This is the
lattice counterpart of the repulsively bound atom pairs observed in optical lattices \cite{WTLD06}: since the band of the
light particle has finite width, a repulsive interaction can bind. Symmetries of this type are a standard tool for lattice
few-body operators with attractive and repulsive interactions \cite{lakaev2016,KK23,MuAk24}.
\end{remark}

\section{Asymptotics of the infinitely many eigenvalues}\label{sec:asev}

Let $\mu_2\le\mu_1$. By Theorems~\ref{main_theorem} and \ref{theorem_2}, whenever $\mu_1>\mu_0$ and $\mu_2\ne0$
(the sets $F_1$, $\mathcal G_1$, $F_2$, $\mathcal G_2$), $H(K)$ has eigenvalues $z_n$ for all but finitely many
$n\in\Z^d\setminus\{0\}$, with $z_n\to z_1^0$, and, whenever $\mu_2>\mu_0$ (the sets $F_2$, $\mathcal G_2$), eigenvalues
$\zeta_n\in(z_2^0,0)$ for all but finitely many $n$, with $\zeta_n\to z_2^0$. For $d=1,2$, where $\mu_0=0$, see
Remark~\ref{rem:d12}. Put $a_\alpha=m_3|z_\alpha^0|$.

\begin{theorem}[Rate of accumulation]\label{thm:rate}
Let $\mu_2\le\mu_1$, $\mu_2\neq0$ and $\mu_1>\mu_0$, so that $z_1^0<0$ (for $\mu_1=\mu_0$ see Section~\ref{sec:L}). If
$d\in\{1,2\}$, we assume in addition that $\mu_2>0$ and consider only the eigenvalues $z_n$ (see Remark~\ref{rem:d12}).

\emph{(a) Case $\mu_1\ne\mu_2$ (so $z_1^0<z_2^0$ if $\mu_2>\mu_0$).} As $|n|\to\infty$,
\begin{align}
z_1^0-z_n&=\frac{\mu_2}{G_0'(z_1^0)\,\Delta_2(z_1^0)}\;G_n(z_1^0)^2\,\bigl(1+o(1)\bigr),\label{eq:rate1}\\
\zeta_n-z_2^0&=\frac{\mu_1}{G_0'(z_2^0)\,|\Delta_1(z_2^0)|}\;G_n(z_2^0)^2\,\bigl(1+o(1)\bigr),\qquad \mu_2>\mu_0 .\label{eq:rate2}
\end{align}

\emph{(b) Case $\mu_1=\mu_2=\mu>\mu_0$ ($z_1^0=z_2^0=:z^0$).} Then $\Dt_n=(\Delta-\mu G_n)(\Delta+\mu G_n)$, where
$\Delta=\Delta_1=\Delta_2$, $z_n$ is the zero of $\Delta-\mu G_n$, $\zeta_n$ is the zero of $\Delta+\mu G_n$, and
\begin{equation}\label{eq:rate3}
z^0-z_n=\frac{G_n(z^0)}{G_0'(z^0)}\bigl(1+o(1)\bigr),\qquad
\zeta_n-z^0=\frac{G_n(z^0)}{G_0'(z^0)}\bigl(1+o(1)\bigr).
\end{equation}
Combined with Corollary~\ref{cor:asymz},
\[
\lim_{|n|\to\infty}\frac{-\ln|z_1^0-z_n|}{\kappa_{a_1}(n)}=2,\quad
\lim_{|n|\to\infty}\frac{-\ln(\zeta_n-z_2^0)}{\kappa_{a_2}(n)}=2\quad(\mu_1\ne\mu_2),\qquad
\lim_{|n|\to\infty}\frac{-\ln|z^0-z_n|}{\kappa_{a}(n)}=1\quad(\mu_1=\mu_2).
\]
\end{theorem}

\begin{proof}
(a) We prove \eqref{eq:rate1}; the proof of \eqref{eq:rate2} is the same.

Since $G_0(z_1^0)=1/\mu_1$ and $\mu_2<\mu_1$, we have $\Delta_2(z_1^0)=1-\mu_2/\mu_1>0$. By \eqref{wDet_n},
\begin{equation}\label{eq:bal1}
\Delta_1(z_n)=\frac{\mu_1\mu_2\,G_n(z_n)^2}{\Delta_2(z_n)} .
\end{equation}

\emph{A priori bound.} If $\mu_2>0$, then $z_n<z_1^0$, $0<G_n(z_n)\le G_n(z_1^0)\to0$ and $\Delta_2(z_n)\ge\Delta_1(z_n)>0$, so
\eqref{eq:bal1} gives $\Delta_1(z_n)\to0$, i.e. $z_n\to z_1^0$, in any dimension $d\ge1$. If $\mu_2<0$ (and $d\ge3$), then
$z_n\to z_1^0$ by Theorem~\ref{theorem_2}. Let $J=[2z_1^0,\,z_1^0/2]$. For large $|n|$ we have $z_n\in J$, and therefore, by
Lemma~\ref{lem:bessel}, $0<G_n(z_n)\le G_n(z_1^0/2)$. Moreover, $\Delta_2\ge c>0$ on $J$ and $|\Delta_1(z)|\ge c\,|z-z_1^0|$ on $J$,
since $\Delta_1'(z)=-\mu_1G_0'(z)<0$. Thus, \eqref{eq:bal1} gives
\[
|z_n-z_1^0|\le C\,G_n(z_1^0/2)^2 ,
\]
i.e. $|z_n-z_1^0|$ is exponentially small in $|n|$ (Corollary~\ref{cor:asymz}). In particular, $|n|\,|z_n-z_1^0|\to0$.

\emph{Comparison of $G_n(z_n)$ and $G_n(z_1^0)$.} Let $z'<z<0$ and $S>0$. Splitting the integral in \eqref{eq:bessel} at $s=S$
and using $e^{-s}I_k(s)\le1$, we obtain
\begin{equation}\label{eq:split}
G_n(z')\le G_n(z)\le e^{Sm_3(z-z')}\,G_n(z')+\frac{1}{|z|}\,e^{-aS},\qquad a=m_3|z| .
\end{equation}
We apply \eqref{eq:split} with $\{z,z'\}=\{z_n,z_1^0\}$ and $S=A|n|$. Since $z\le z_1^0/2$, we have $a\ge m_3|z_1^0|/2$, and, by
Corollary~\ref{cor:asymz}, $G_n(z_1^0)\ge e^{-c|n|}$ for some $c>0$. Therefore, we can choose $A$ so large that
$e^{-aA|n|}=o\bigl(G_n(z_1^0)\bigr)$. Since $|n|\,|z_n-z_1^0|\to0$, the factor $e^{Sm_3(z-z')}$ tends to $1$. Hence, in both
cases $z_n<z_1^0$ and $z_n>z_1^0$, \eqref{eq:split} gives
\[
\frac{G_n(z_n)}{G_n(z_1^0)}\to1 .
\]

\emph{Conclusion.} By the mean value theorem and the continuity of $G_0'$ at $z_1^0$,
\[
\Delta_1(z_n)=\mu_1G_0'(z_1^0)\,(z_1^0-z_n)\bigl(1+o(1)\bigr),
\]
and $\Delta_2(z_n)\to\Delta_2(z_1^0)$. Inserting these relations into \eqref{eq:bal1}, we obtain \eqref{eq:rate1}.

For \eqref{eq:rate2} we have $z_2^0<\zeta_n<0$, $\Delta_1(z_2^0)=1-\mu_1/\mu_2<0$ and, by Theorem~\ref{theorem_2}(b),
$\zeta_n\to z_2^0$. The same arguments, with the roles of $\Delta_1$ and $\Delta_2$ interchanged, the expansion
$$
\Delta_2(\zeta_n)=-\mu_2G_0'(z_2^0)(\zeta_n-z_2^0)(1+o(1))
$$
and \eqref{eq:split} with $z=\zeta_n$, $z'=z_2^0$, give \eqref{eq:rate2}.

(b) For $\mu_1=\mu_2=\mu$ we have $\Delta_1=\Delta_2=\Delta$ and $\Dt_n=\Delta^2-\mu^2G_n^2=(\Delta-\mu G_n)(\Delta+\mu G_n)$. Since
$\Delta>0$ on $(-\infty,z^0)$ and $\Delta<0$ on $(z^0,0)$, the eigenvalue $z_n<z^0$ is the zero of $\Delta-\mu G_n$, and
$\zeta_n>z^0$ is the zero of $\Delta+\mu G_n$. Now the equations $\Delta(z_n)=\mu G_n(z_n)$ and $\Delta(\zeta_n)=-\mu G_n(\zeta_n)$
contain $G_n$ in the first power, and the arguments of part (a) give \eqref{eq:rate3}.

Finally, the limits follow from \eqref{eq:rate1}--\eqref{eq:rate3} and Corollary~\ref{cor:asymz}, since
$-\ln G_n(z)=\kappa_a(n)+O(\ln|n|)$ and $\kappa_a(n)\ge c|n|$.
\end{proof}

\begin{remark}\label{rem:rate_concl}
Theorem~\ref{thm:rate} leads to the following conclusions.

1. \emph{Direction of accumulation.} If $\mu_2>0$, the eigenvalues $z_n$ accumulate at the point $z_1^0$ from below,
while if $\mu_2<0$, they accumulate at $z_1^0$ from above, i.e. inside the gap $(z_1^0,0)$. The eigenvalues $\zeta_n$ always
accumulate at $z_2^0$ from above.

2. \emph{Equal and non-equal couplings.} For $\mu_1\neq\mu_2$ the distance between the eigenvalues and the threshold is of
order $G_n(z_\alpha^0)^2$, whereas for $\mu_1=\mu_2$ it is of order $G_n(z^0)$. In other words, the equal couplings case is a
first-order (resonant) case, and the non-equal couplings case is a second-order (non-resonant) case. This is the lattice
analogue of the well-known picture for a light particle interacting with two heavy centres, such as the molecular ion
$H_2^+$: for two identical centres the bound state of the light particle splits into two levels (symmetric and
antisymmetric), $z_n$ and $\zeta_n$, which are symmetric with respect to $z^0$ up to $o\bigl(G_n(z^0)\bigr)$ and whose splitting
$\zeta_n-z_n\approx2G_n(z^0)/G_0'(z^0)$ is proportional to the tunnelling amplitude $G_n(z^0)$. For different centres this
first-order splitting is absent, and the shift of the levels is only of second order.

3. \emph{Anisotropy.} By Corollary~\ref{cor:asymz}, the rate depends not only on $|n|$ but also on the direction of $n$,
through the function $\kappa_a(n)$. Hence, for the same $|n|$, the eigenvalues corresponding to the coordinate directions
$n=\pm|n|e_j$ and to the diagonal directions approach the threshold with different exponential rates.

4. \emph{Counting.} The exponential rates in Theorem~\ref{thm:rate} make it possible to count the eigenvalues below the
level $z_\alpha^0-\varepsilon$ as $\varepsilon\to0^+$ (Theorem~\ref{thm:count}): their number grows only like $|\ln\varepsilon|^d$, in
contrast to the polynomial growth in $1/\varepsilon$ of the number of eigenvalues accumulating at the threshold $0$
(Corollary~\ref{cor:countL}).
\end{remark}

\begin{remark}\label{rem:aliev}
For $d=1$ we have $G_n(z)=\frac{m_3e^{-\theta|n|}}{\sinh\theta}$ with $\cosh\theta=1+m_3|z|$, and Theorem~\ref{thm:rate}(a)
agrees with \cite[Theorem~1(a2),(b2)]{Al23}, written there in the variable $u=e^{-\theta}$. For $\mu_1=\mu_2$,
Theorem~\ref{thm:rate}(b) gives $u_{\min}-u_k\sim C\,u_{\min}^{|k|}$, i.e. the convergence is exponential, whereas
\cite[Theorem~1(a1),(b1)]{Al23} states
\[
u_k\approx u_{\min}-\frac{u_{\min}}{2(|k|+1)} .
\]
The latter formula is obtained in \cite{Al23} by linearizing equation (16) there at $u_{\min}$, which is not possible for
$\mu_1=\mu_2$, because then $u_{\min}$ is a double root. For instance, for $d=1$, $m_3=\mu_1=\mu_2=1$ and $k=4,8,16$, the
exact values of $u_{\min}-u_k$ are $7.9\cdot10^{-3}$, $2.5\cdot10^{-4}$, $2.2\cdot10^{-7}$, while the formula of \cite{Al23}
gives $4.1\cdot10^{-2}$, $2.3\cdot10^{-2}$, $1.2\cdot10^{-2}$.
\end{remark}

\subsection{Counting function}

For $\varepsilon>0$ define
\[
N_1(\varepsilon)=\#\{n\in\Z^d:\ |z_n-z_1^0|>\varepsilon\},\qquad
N_2(\varepsilon)=\#\{n\in\Z^d:\ z_2^0+\varepsilon<\zeta_n<0\},
\]
counted with multiplicity (equivalently, the number of indices $n$; cf. Remark~\ref{rem:mult}).

\begin{theorem}[Asymptotics of the number of eigenvalues]\label{thm:count}
Let $\Lambda=|\ln\varepsilon|$. As $\varepsilon\to0^+$:

\emph{(a)} if $\mu_1\neq\mu_2$ ($\mu_1>\mu_0$, resp. $\mu_2>\mu_0$ for $N_2$),
\[
N_\alpha(\varepsilon)=\mathrm{vol}(B_{a_\alpha})\Bigl(\frac{\Lambda}{2}\Bigr)^{d}
+O\bigl(\Lambda^{d-1}\ln\Lambda\bigr),\qquad \alpha=1,2;
\]
\emph{(b)} if $\mu_1=\mu_2=\mu>\mu_0$,
\[
N_1(\varepsilon)=\mathrm{vol}(B_{a})\,\Lambda^{d}+O\bigl(\Lambda^{d-1}\ln\Lambda\bigr),\qquad
N_2(\varepsilon)=\mathrm{vol}(B_{a})\,\Lambda^{d}+O\bigl(\Lambda^{d-1}\ln\Lambda\bigr).
\]
\end{theorem}

\begin{proof}
By Theorem~\ref{thm:rate} and Corollary~\ref{cor:asymz}, in case (a)
$|z_n-z_1^0|>\varepsilon \iff 2\kappa_{a_1}(n)+(d-1)\ln|n|+O(1)<\Lambda$.
Hence, with $R=\Lambda/2$, the set of such $n$ contains
$\Z^d\cap(R-C\ln R)B_{a_1}$ and is contained in $\Z^d\cap(R+C)B_{a_1}$.
For a convex body $B$, $\#(\Z^d\cap rB)=\mathrm{vol}(B)r^d+O(r^{d-1})$. The finitely
many exceptional $n$ (e.g. those without $\zeta_n$) do not affect the asymptotics.
Case (b) is the same with $R=\Lambda$.
\end{proof}

\begin{remark}
(1) Compare with the Efimov effect, where $N(\varepsilon)\sim \mathcal U_0|\ln\varepsilon|$ \cite{ALM-04-Puan}:
here the growth is $|\ln\varepsilon|^d$, and the coefficient is a purely geometric quantity,
the volume of the unit ball of the ``decay norm'' $\kappa_a$.
(2) Equal couplings double the effective decay length: the leading coefficient in (b)
is $2^d$ times that in (a).
(3) For $d=1$ everything is explicit: $\mathrm{vol}(B_a)=2/\mathrm{arccosh}(1+a)$.
For small $a$, $\mathrm{vol}(B_a)\approx\omega_d(2a)^{-d/2}$; for large $a$,
$\mathrm{vol}(B_a)\approx 2^d/(d!\,\ln^d(2a))$.
(4) Everything depends on $\mu_\alpha$ and $m_3$ only through $\mu_\alpha m_3$ and $a_\alpha=m_3|z_\alpha^0|$.
\end{remark}

\begin{remark}[Multiplicities]\label{rem:mult}
By Lemma~\ref{lem:bessel}(c), $z_n$ and $\zeta_n$ are constant on $B_d$-orbits, so
generic eigenvalues have multiplicity at least $2^d d!$ (the orbit size of $n$ with distinct nonzero
$|n_j|$). Accidental coincidences $G_m(z)=G_n(z)$ for $m\notin B_d n$ cannot be excluded a
priori; for this reason the class $P_k\ni n$ has to be distinguished from the orbit $B_dn$: one has
$\tau_n=|P_k|\ge|B_dn|\ge2d$, and $\tau_n$ may exceed the orbit size.
\end{remark}
\subsection{\texorpdfstring{Accumulation at the threshold $0$: the region $L$}{Accumulation at the threshold 0: the region L}}\label{sec:L}

Theorem~\ref{thm:rate} requires $\mu_1>\mu_0$, i.e.\ $z_1^0<0$. If $\mu_1=\mu_0$ and $0<\mu_2\le\mu_0$, i.e.\ on the
part
\[
L=\{(\mu_1,\mu_2):\ \mu_1=\mu_0,\ 0<\mu_2\le\mu_0\}\subset\mathcal G_1
\]
of the boundary of $\mathcal G_1$, Theorem~\ref{main_theorem}(d) still gives infinitely many eigenvalues $z_n<0$, but now
$z_n\to0$, the threshold of the essential spectrum (Theorem~\ref{theorem_2}, with $z_1^0=0$). Its proof uses two facts which fail at $z=0$: the
derivative $G_0'(z_1^0)$ is finite (but $G_0'(0^-)=+\infty$ for $d=3,4$), and $G_n(z_1^0)$ decays exponentially (but
$G_n(0)\asymp|n|^{2-d}$ decays only polynomially). Consequently the eigenvalues approach $0$ only polynomially fast.
The key quantity is
\[
\psi(\lambda):=G_0(0)-G_0(-\lambda)=\frac{1}{(2\pi)^d}\int_{\T^d}\frac{\lambda\,dt}{\eps_3(t)\bigl(\eps_3(t)+\lambda\bigr)},\qquad\lambda>0 .
\]
Since $\mu_1=\mu_0$ means $\Delta_1(z)=1-\mu_0G_0(z)=\mu_0\,\psi(|z|)$, $\psi$ plays the role of $\Delta_1$ near $0$.

\begin{lemma}\label{lem:psi}
(a) The function $\psi$ is continuous and strictly increasing on $(0,\infty)$, $\psi(0^+)=0$, and
\[
|G_n(0)-G_n(-\lambda)|\le\psi(\lambda),\qquad \lambda>0,\ n\in\Z^d .
\]

(b) As $\lambda\to0^+$,
\[
\psi(\lambda)=\begin{cases}
\dfrac{(2m_3)^{3/2}}{4\pi}\,\lambda^{1/2}\,(1+o(1)), & d=3,\\[8pt]
\dfrac{m_3^2}{4\pi^2}\,\lambda\ln\dfrac1\lambda\,(1+o(1)), & d=4,\\[8pt]
G_0'(0)\,\lambda\,(1+o(1)), & d\ge5,
\end{cases}
\]
where
\[
G_0'(0):=\lim_{z\to0^-}G_0'(z)=\frac{1}{(2\pi)^d}\int_{\T^d}\frac{dt}{\eps_3(t)^2}<\infty,\qquad d\ge5 .
\]
\end{lemma}

\begin{proof}
(a) For every $t\neq0$ the integrand
\[
\frac{\lambda}{\eps_3(t)\bigl(\eps_3(t)+\lambda\bigr)}
\]
of $\psi$ is positive and strictly increasing in $\lambda>0$, and hence $\psi$ is strictly increasing. Moreover, the integrand is
bounded by the function $1/\eps_3$, which is integrable on $\T^d$ for $d\ge3$. Therefore, the continuity of $\psi$ and the equality
$\psi(0^+)=0$ follow from the dominated convergence theorem. Further, since $\eps_3$ is even,
\[
G_n(0)-G_n(-\lambda)=\frac{1}{(2\pi)^d}\int_{\T^d}\cos(n,t)\,\frac{\lambda\,dt}{\eps_3(t)\bigl(\eps_3(t)+\lambda\bigr)},
\]
and the inequality $|\cos(n,t)|\le1$ gives the required estimate.

(b) Let $d\ge5$. Then
\[
\frac{\psi(\lambda)}{\lambda}=\frac{1}{(2\pi)^d}\int_{\T^d}\frac{dt}{\eps_3(t)\bigl(\eps_3(t)+\lambda\bigr)}\ \uparrow\
\frac{1}{(2\pi)^d}\int_{\T^d}\frac{dt}{\eps_3(t)^2}\quad\text{as }\lambda\downarrow0,
\]
by the monotone convergence theorem, and the last integral is finite by \eqref{eq:Ebound}. The same argument applied to
$G_0'(z)=\frac{1}{(2\pi)^d}\int_{\T^d}\frac{dt}{(\eps_3(t)-z)^2}$ shows that it coincides with $\lim_{z\to0^-}G_0'(z)$.

Let $d=3$. We substitute $t=\sqrt\lambda\,u$ and put $e_\lambda(u)=\eps_3(\sqrt\lambda\,u)/\lambda$. Then
\[
\lambda^{-1/2}\psi(\lambda)=\frac1{(2\pi)^3}\int_{\sqrt\lambda\,u\in\T^3}\frac{du}{e_\lambda(u)\bigl(e_\lambda(u)+1\bigr)} .
\]
Here $e_\lambda(u)\to|u|^2/(2m_3)$ as $\lambda\to0^+$ for every $u\in\R^3$, and, by \eqref{eq:Ebound},
$e_\lambda(u)\ge\frac{2}{\pi^2m_3}|u|^2$. Hence the integrand is dominated by the function $C|u|^{-2}(1+|u|^2)^{-1}$, which is
integrable on $\R^3$. By the dominated convergence theorem,
\[
\lim_{\lambda\to0^+}\lambda^{-1/2}\psi(\lambda)=\frac{1}{(2\pi)^3}\int_{\R^3}\frac{(2m_3)^2\,du}{|u|^2\bigl(|u|^2+2m_3\bigr)}
=\frac{(2m_3)^2}{(2\pi)^3}\cdot\frac{2\pi^2}{\sqrt{2m_3}}=\frac{(2m_3)^{3/2}}{4\pi}.
\]

Let $d=4$. We fix $\delta\in(0,\pi)$ and split the integral defining $\psi$ into the parts over $|t|>\delta$ and $|t|\le\delta$.
On the set $|t|>\delta$ the function $\eps_3$ is bounded from below by a positive constant, and hence the first part is
$O(\lambda)$. On the set $|t|\le\delta$ we have $\eps_3(t)=q(t)\bigl(1+O(|t|^2)\bigr)$ with $q(t)=\frac{|t|^2}{2m_3}$, and therefore
\[
\Bigl|\frac{\lambda}{\eps_3(\eps_3+\lambda)}-\frac{\lambda}{q(q+\lambda)}\Bigr|\le\frac{C\lambda}{|t|^{2}},
\]
which is integrable on $\{|t|\le\delta\}\subset\R^4$. Thus, replacing $\eps_3$ by $q$ gives an error $O(\lambda)$. Finally,
passing to polar coordinates (the area of the unit sphere in $\R^4$ is $2\pi^2$), we obtain
\[
\frac{\lambda}{(2\pi)^4}\int_{|t|\le\delta}\frac{(2m_3)^2\,dt}{|t|^2\bigl(|t|^2+2m_3\lambda\bigr)}
=\frac{4m_3^2\cdot2\pi^2\lambda}{(2\pi)^4}\int_0^\delta\frac{r\,dr}{r^2+2m_3\lambda}
=\frac{m_3^2\lambda}{4\pi^2}\ln\Bigl(1+\frac{\delta^2}{2m_3\lambda}\Bigr)
=\frac{m_3^2}{4\pi^2}\,\lambda\ln\frac1\lambda\,\bigl(1+o(1)\bigr).
\]
Since $O(\lambda)=o\bigl(\lambda\ln\frac1\lambda\bigr)$, this completes the proof.
\end{proof}

\begin{theorem}[Rate of accumulation at the threshold]\label{thm:rateL}
Let $(\mu_1,\mu_2)\in L$, and let $z_n<0$, $n\ne0$, be the eigenvalues of Lemma~\ref{main-lemma_reg}(d). Then $z_n\to0$ as
$|n|\to\infty$, and the following assertions hold.

(a) If $\mu_2<\mu_0$, then, with $\Delta_2(0)=1-\mu_2/\mu_0>0$,
\begin{equation}\label{eq:rateL}
\psi(|z_n|)=\frac{\mu_2}{\Delta_2(0)}\,G_n(0)^2\,\bigl(1+O(|n|^{2-d})\bigr),
\end{equation}
and consequently
\[
|z_n|=\bigl(1+o(1)\bigr)\times\begin{cases}
\dfrac{m_3\mu_2^2}{8\pi^2\Delta_2(0)^2}\,|n|^{-4}, & d=3,\\[8pt]
\dfrac{\mu_2}{4\pi^2\Delta_2(0)}\,\dfrac{1}{|n|^{4}\ln|n|}, & d=4,\\[8pt]
\dfrac{(2m_3c_d)^2\mu_2}{\Delta_2(0)\,G_0'(0)}\,|n|^{4-2d}, & d\ge5,
\end{cases}
\qquad c_d=\frac{\Gamma(\frac d2-1)}{4\pi^{d/2}} .
\]

(b) If $\mu_1=\mu_2=\mu_0$ and $d\ge5$, then
\[
|z_n|=\frac{G_n(0)}{G_0'(0)}\bigl(1+o(1)\bigr)=\frac{2m_3c_d}{G_0'(0)}\,|n|^{2-d}\bigl(1+o(1)\bigr).
\]
\end{theorem}

\begin{proof}
(a) Since $\mu_1=\mu_0$, we have $\Delta_1(z)=\mu_0\psi(|z|)$ and $\Delta_2(z)=1-\mu_2G_0(z)=\Delta_2(0)+\mu_2\psi(|z|)$.
Therefore, the equality $\widetilde{D}_n(z_n)=0$ takes the form
\begin{equation}\label{eq:Lbal}
\psi(|z_n|)=\frac{\mu_2\,G_n(z_n)^2}{\Delta_2(0)+\mu_2\psi(|z_n|)} .
\end{equation}
By Lemma~\ref{lem:bessel}, $0<G_n(z_n)\le G_n(0)$, and since $\mu_2>0$, the denominator in \eqref{eq:Lbal} is not less than
$\Delta_2(0)$. Hence \eqref{eq:Lbal} gives the a priori bound
\[
\psi(|z_n|)\le\frac{\mu_2}{\Delta_2(0)}\,G_n(0)^2 .
\]
In particular, $\psi(|z_n|)\to0$, and since $\psi$ is continuous and strictly increasing with $\psi(0^+)=0$ (Lemma~\ref{lem:psi}(a)),
we get $z_n\to0$. Further, by Lemma~\ref{lem:psi}(a) and Theorem~\ref{thm:asym0},
\[
\Bigl|\frac{G_n(z_n)}{G_n(0)}-1\Bigr|\le\frac{\psi(|z_n|)}{G_n(0)}\le C\,G_n(0)\le C'|n|^{2-d},
\]
and $\Delta_2(z_n)=\Delta_2(0)\bigl(1+O(G_n(0)^2)\bigr)$. Inserting these relations into \eqref{eq:Lbal}, we obtain \eqref{eq:rateL}.

The explicit formulas follow from Lemma~\ref{lem:psi}(b), the asymptotics $G_n(0)=2m_3c_d|n|^{2-d}(1+o(1))$
(Theorem~\ref{thm:asym0}) and the inversion of $\psi$. Namely, let $\lambda=|z_n|$. If $d=3$, then $c_3=\frac1{4\pi}$, and
\eqref{eq:rateL} gives
\[
\lambda^{1/2}=\frac{4\pi}{(2m_3)^{3/2}}\,\frac{\mu_2}{\Delta_2(0)}\,\frac{m_3^2}{4\pi^2|n|^2}\bigl(1+o(1)\bigr),
\]
i.e. $\lambda=\frac{m_3\mu_2^2}{8\pi^2\Delta_2(0)^2}|n|^{-4}(1+o(1))$. If $d=4$, then $c_4=\frac1{4\pi^2}$, and \eqref{eq:rateL} gives
\[
\lambda\ln\frac1\lambda=\frac{\mu_2}{\pi^2\Delta_2(0)|n|^4}\bigl(1+o(1)\bigr).
\]
Hence $\ln\frac1\lambda=4\ln|n|\,(1+o(1))$, and $\lambda=\frac{\mu_2}{4\pi^2\Delta_2(0)|n|^4\ln|n|}(1+o(1))$. If $d\ge5$, then
$\psi(\lambda)=G_0'(0)\lambda(1+o(1))$, and the assertion follows directly from \eqref{eq:rateL}.

(b) In this case $\Delta_1(z)=\Delta_2(z)=\mu_0\psi(|z|)$, and hence
\[
\widetilde{D}_n(z)=\mu_0^2\bigl(\psi(|z|)-G_n(z)\bigr)\bigl(\psi(|z|)+G_n(z)\bigr).
\]
The second factor is positive, so $z_n$ is the zero of the first one, i.e. $\psi(|z_n|)=G_n(z_n)$. Here the bound of
Lemma~\ref{lem:psi}(a) is not sufficient, and we use the resolvent identity
\[
\frac1{\eps_3(t)}-\frac1{\eps_3(t)-z}=\frac{-z}{\eps_3(t)\bigl(\eps_3(t)-z\bigr)},\qquad z<0 .
\]
Since the sequence $\{G_m(z)\}_{m\in\Z^d}$ is summable for $z<0$ (Corollary~\ref{cor:asymz}) and $\{G_m(0)\}_{m\in\Z^d}$ is bounded,
in terms of Fourier coefficients this identity reads
\[
0\le G_n(0)-G_n(z)=|z|\sum_{m\in\Z^d}G_m(0)\,G_{n-m}(z)\le|z|\sum_{m\in\Z^d}G_m(0)\,G_{n-m}(0).
\]
Let $d\ge5$. By Theorem~\ref{thm:asym0}, $G_m(0)\le C\langle m\rangle^{2-d}$, $\langle x\rangle=1+|x|$. Splitting the sum into the parts
$|m|\le|n|/2$, $|n-m|\le|n|/2$ and the rest, one obtains the elementary convolution estimate
\[
\sum_{m\in\Z^d}\langle m\rangle^{2-d}\langle n-m\rangle^{2-d}\le C\langle n\rangle^{4-d},\qquad d\ge5,
\]
and hence $0\le G_n(0)-G_n(z)\le C|z|\,|n|^{4-d}$. On the other hand, $\psi(|z_n|)=G_n(z_n)\le G_n(0)\le C|n|^{2-d}$ and, by
Lemma~\ref{lem:psi}(b), $\psi(\lambda)\ge c\lambda$ for small $\lambda>0$. Thus $|z_n|\le C|n|^{2-d}$, and
\[
G_n(z_n)=G_n(0)\bigl(1+O(|n|^{4-d})\bigr).
\]
Therefore,
\[
G_0'(0)\,|z_n|\bigl(1+o(1)\bigr)=\psi(|z_n|)=G_n(z_n)=G_n(0)\bigl(1+o(1)\bigr),
\]
which, together with Theorem~\ref{thm:asym0}, completes the proof.
\end{proof}

\begin{corollary}\label{cor:countL}
Let $N_0(\varepsilon)=\#\{n\ne0:\ z_n<-\varepsilon\}$, $\varepsilon>0$. Under the assumptions of Theorem~\ref{thm:rateL}(a), as $\varepsilon\to0^+$,
\[
N_0(\varepsilon)\sim\begin{cases}
\dfrac{4\pi}{3}\Bigl(\dfrac{m_3\mu_2^2}{8\pi^2\Delta_2(0)^2}\Bigr)^{3/4}\varepsilon^{-3/4}, & d=3,\\[8pt]
\dfrac{\mu_2}{2\Delta_2(0)}\,\dfrac{1}{\varepsilon\ln(1/\varepsilon)}, & d=4,\\[8pt]
\omega_d\Bigl(\dfrac{(2m_3c_d)^2\mu_2}{\Delta_2(0)\,G_0'(0)}\Bigr)^{\frac{d}{2d-4}}\varepsilon^{-\frac{d}{2d-4}}, & d\ge5,
\end{cases}
\]
where $\omega_d$ is the volume of the unit ball in $\R^d$. In particular, the number of eigenvalues below $-\varepsilon$
grows polynomially in $1/\varepsilon$, in contrast to the logarithmic growth $|\ln\varepsilon|^d$ of Theorem~\ref{thm:count}.
\end{corollary}

\begin{proof}
By Theorem~\ref{thm:rateL}(a), $|z_n|=\Phi(|n|)(1+o(1))$ with an explicit decreasing function $\Phi$, so
$\{n:\ |z_n|>\varepsilon\}$ is, up to $o(R^d)$ lattice points, the set of lattice points in the ball of radius
$R=R(\varepsilon)$, $\Phi(R)=\varepsilon$. For $d=3$ and $d\ge5$ this gives the formulas directly. For $d=4$,
$R^4\ln R=\frac{\mu_2}{4\pi^2\Delta_2(0)\varepsilon}$ gives $R^4\sim\frac{\mu_2}{\pi^2\Delta_2(0)\,\varepsilon\ln(1/\varepsilon)}$, and
$\omega_4=\pi^2/2$.
\end{proof}

\begin{remark}[The corner point $\mu_1=\mu_2=\mu_0$, $d=3,4$]
At the corner point $A(\mu_0,\mu_0)$ the eigenvalues approach $0$ at the scale $|z_n|\asymp|n|^{-2}$ (up to a logarithm
for $d=4$), i.e.\ $|n|$ is comparable to the correlation length $(2m_3|z_n|)^{-1/2}$ of $G(z_n)$, and the continuum
(Yukawa) form of the Green function enters. For $d=3$, using $G_n(z)\approx\frac{m_3}{2\pi|n|}e^{-|n|\sqrt{2m_3|z|}}$ and
Lemma~\ref{lem:psi}(b), the equation $\psi(|z_n|)=G_n(z_n)$ becomes $x=e^{-x}$ with $x=|n|\sqrt{2m_3|z_n|}$, which suggests
\[
|z_n|\sim\frac{\Omega^2}{2m_3|n|^2},\qquad \Omega=W(1)=0.567143\ldots\ \ (\text{the omega constant}).
\]
For $d=3$, $m_3=1$ and $n=(k,0,0)$, the numerically computed ratio of $|z_n|$ to this prediction is $1.116$, $1.019$,
$0.9999$, $1.004$ for $k=2,4,8,16$. A rigorous proof requires the near-critical asymptotics of the lattice Green
function (cf.\ \cite{MS22}). For $d=4$ the same heuristics gives $|z_n|\sim\frac{1}{m_3|n|^2\ln|n|}$.
\end{remark}

\section{Threshold eigenvalues and threshold resonances}\label{sec:thr}
In the previous sections, we considered zeros of $\widetilde{D}_n(z)$.
If $\mu_1\mu_2\neq0$ and $z\in (-\infty,0)\setminus\{z_1^0,z_2^0\}$ is a zero of
$\widetilde{D}_n$, $n\ne0$, then $z\in \sigma_p(H(K))$. In this section $d\ge3$.

In this section, we summarize spectral properties of
$H(K)$ derived from zeros of
$\widetilde{D}_n(z)$ at $0$ and $\Delta_3(z)$ at $-\mu_3$.
Let $\nu=-\mu_3$ or $\nu=0$.

\begin{definition}[Threshold eigenvalue and threshold resonance]
\label{reson def even}
Let $f$ be a solution of the eigenvalue equation $H(K)f=\nu f$.
\begin{itemize}
\item[(1)] If $f\in L^2((\mathbb{T}^d)^2)$, then $\nu$ is called
a lower threshold eigenvalue of $H(K)$.
\item[(2)]
If $f\in L^1((\mathbb{T}^d)^2)\setminus L^2((\mathbb{T}^d)^2)$, then
$\nu$ is called a lower  threshold resonance of $H(K)$.
\end{itemize}
\end{definition}

In what follows, we may use
"threshold eigenvalue" (resp. threshold resonance) instead of
"lower threshold eigenvalue" (resp. lower threshold resonance)
 for simplicity.

 From the continuity of $G_n(z)$ at $0$, the function $D(z)$ can be defined at $0$. Let us denote it by $D(0)$.

\begin{lemma}\label{main-lemma_1}
Let $d\ge3$ and $\mu_1\mu_2\neq0$.

(a) The number $0$ is a threshold eigenvalue (threshold resonance) of the operator $H^1(K)$ if and only if $D(0)=0$,
where $D(z)$ is defined by \eqref{det_main}.

If $\widetilde{D}_n(0)=0$ for some $n\in\mathbb{Z}^d\setminus\{0\}$, then $\Delta_2(0)\neq0$, and the equation $H(K)f=0$ has the solution
\begin{equation*}
f_n(p,q)=\frac{\mu_1}{\eps_3(K-p-q)}\left(e^{i\left(n,(-K/2+p)\right)}+\frac{\mu_2G_n(0)}{\Delta_2(0)}
e^{i\left(n,(K/2-q)\right)}\right).
\end{equation*}

(b) Let $d\in\{3,4\}$ and $\widetilde{D}_n(0)=0$. If $\mu_1=\mu_2=1/(G_0(0)-G_n(0))$, then $f_m\in L^2((\mathbb{T}^d)^2)$ for all
$m\in P_k$, where $k$ is such that $n\in P_k$; otherwise every non-zero linear combination of the functions $f_m$, $m\in P_k$,
belongs to $L^1((\mathbb{T}^d)^2)\setminus L^2((\mathbb{T}^d)^2)$.
\end{lemma}

\begin{proof}
Since $H(K)$ and $H(0)$ are unitarily equivalent, we prove the lemma for $K=0$.

(a) By \eqref{eq:Ebound}, the function $1/\eps_3$ is integrable on $\mathbb{T}^d$ for $d\ge3$. Therefore, the operator
$\mathbf{Q}$ in \eqref{Q_operator} has a continuation to $z=0$ given by
\begin{equation*}
(\mathbf{Q}\varphi)(p)=\frac{1}{(2\pi)^d}\int_{\mathbb{T}^d}\frac{\varphi(t)\,dt}{\eps_3(p+t)},
\end{equation*}
which is a bounded operator on $L^2(\mathbb{T}^d)$ (by Young's inequality). Moreover, for $e_m(t)=e^{i(m,t)}$ we have
$\mathbf{Q}e_m=G_m(0)\,e_{-m}$, and hence $\mathbf{Q}\mathbf{Q}^*e_m=G_m(0)^2e_m$, $m\in\mathbb{Z}^d$. Since $G_m(0)\to0$ as $|m|\to\infty$
(by the Riemann--Lebesgue lemma), the operator $\mathbf{Q}$ is compact. We note that $\mathbf{Q}$ is not a Hilbert--Schmidt operator
for $d\in\{3,4\}$, because $1/\eps_3\notin L^2(\mathbb{T}^d)$. The rest of the proof of part (a) is similar to the proof of
Lemma~\ref{main-lemma}, with $\mathbf{Q}$ replaced by its continuation at $z=0$.

If $\widetilde{D}_n(0)=0$, then
 $$
 \Delta_1(0)\Delta_2(0)=\mu_1\mu_2G_n(0)^2\neq0,
 $$
  since $\mu_1\mu_2\neq0$ and $G_n(0)>0$. In particular,
$\Delta_2(0)\neq0$, and the function $f_n$ is well defined.

(b) Let $c:=\mu_2G_n(0)/\Delta_2(0)$. For $K=0$,
\begin{equation*}
|f_n(p,q)|^2=\frac{\mu_1^2\,|1+c\,e^{-i(n,p+q)}|^2}{\eps_3^2(p+q)} .
\end{equation*}
The numerator is bounded and $1/\eps_3\in L^1(\mathbb{T}^d)$, so the inclusion $f_n\in L^1((\mathbb{T}^d)^2)$ is
obvious. Therefore, we only consider the inclusion $f_n\in L^2((\mathbb{T}^d)^2)$. Substituting $t=p+q$, we obtain
\begin{equation}\label{qq}
\int_{\mathbb{T}^d}\int_{\mathbb{T}^d}|f_n(p,q)|^2\,dp\,dq=
\frac{(2\pi)^d\mu_1^2}{\Delta_2(0)^2}\int_{\mathbb{T}^d}
\frac{|\Delta_2(0)+\mu_2G_n(0)e^{-i(n,t)}|^2}{\eps_3^2(t)}\,dt .
\end{equation}
By \eqref{eq:Ebound},
\begin{equation*}
\frac{2}{\pi^2m_3}|t|^2\le\eps_3(t)\le\frac{1}{2m_3}|t|^2,\qquad t\in\mathbb{T}^d .
\end{equation*}
If $\Delta_2(0)+\mu_2G_n(0)=0$, then the numerator in \eqref{qq} equals
$\mu_2^2G_n(0)^2|1-e^{-i(n,t)}|^2=2\mu_2^2G_n(0)^2\bigl(1-\cos(n,t)\bigr)\le\mu_2^2G_n(0)^2|n|^2|t|^2$. Hence the integrand is bounded by
$C|t|^{-2}$, which is integrable for $d\ge3$. If $\Delta_2(0)+\mu_2G_n(0)\neq0$, then the integrand is bounded from below by
$c_0|t|^{-4}$ in a neighbourhood of $t=0$, which is not integrable for $d\le4$. Thus,
\begin{align*}
&\int_{\mathbb{T}^d}\int_{\mathbb{T}^d}|f_n(p,q)|^2\,dp\,dq<\infty,\quad \mbox{if}\quad \Delta_2(0)+\mu_2G_n(0)=0,\\
&\int_{\mathbb{T}^d}\int_{\mathbb{T}^d}|f_n(p,q)|^2\,dp\,dq=\infty,\quad \mbox{if}\quad \Delta_2(0)+\mu_2G_n(0)\neq0.
\end{align*}

Since $\Delta_2(0)+\mu_2G_n(0)=1-\mu_2\bigl(G_0(0)-G_n(0)\bigr)$, the condition $\Delta_2(0)+\mu_2G_n(0)=0$ means
$\mu_2=1/(G_0(0)-G_n(0))$. In this case $\Delta_2(0)=-\mu_2G_n(0)$, and the equality $\widetilde{D}_n(0)=0$ gives
$\Delta_1(0)=-\mu_1G_n(0)$, i.e. also $\mu_1=1/(G_0(0)-G_n(0))$. Conversely, if $\mu_1=\mu_2=1/(G_0(0)-G_n(0))$, then
$\Delta_2(0)+\mu_2G_n(0)=0$. Since $G_m(0)=G_n(0)$ for $m\in P_k$, the same holds for every $f_m$, $m\in P_k$, and hence
$f_m\in L^2((\mathbb{T}^d)^2)$ for all $m\in P_k$.

Now let $(\mu_1,\mu_2)$ be not of this form, so that $1+c\neq0$. Let $f=\sum_{m\in P_k}c_mf_m$ with not all $c_m$ equal to
zero. Then $f(p,q)=N(p,q)/\eps_3(p+q)$ with the continuous function
\begin{equation*}
N(p,q)=\mu_1\sum_{m\in P_k}c_m\bigl(e^{i(m,p)}+c\,e^{-i(m,q)}\bigr),\qquad
N(p,-p)=\mu_1(1+c)\sum_{m\in P_k}c_me^{i(m,p)} .
\end{equation*}
The functions $e^{i(m,p)}$, $m\in P_k$, are linearly independent, so there exists $p_0\in\mathbb{T}^d$ with $N(p_0,-p_0)\neq0$. By
continuity, $|N(p,q)|\ge\delta>0$ for $|p-p_0|<r$ and $|p+q|<r$ with some $r>0$. Hence
\begin{equation*}
\int_{\mathbb{T}^d}\int_{\mathbb{T}^d}|f(p,q)|^2\,dp\,dq\ge\delta^2\int_{|p-p_0|<r}dp\int_{|t|<r}\frac{dt}{\eps_3^2(t)}=\infty
\end{equation*}
for $d\le4$, i.e. $f\notin L^2((\mathbb{T}^d)^2)$. As above, $f\in L^1((\mathbb{T}^d)^2)$. This completes the proof.
\end{proof}

Note that $\Gamma_n^l\cap(0,\infty)^2\subset F_0$ and $\Gamma_n^r\subset F_2$ (Lemma~\ref{branch}).

\begin{theorem}\label{main_theorem_2} Let $d\in\{3,4\}$ and $n\in \mathbb{Z}^d\setminus \{0\}$.
\begin{enumerate}
\item[(a)] If $\mu_1+\mu_2=\mu_0$, then $-\mu_3$ is a threshold resonance of $H(K)$ of multiplicity one; it is the left
edge of the component $[-\mu_3, 2d/m_3-\mu_3]$ of $\sigma_{ess}(H(K))$. If, moreover, $\max(\mu_1,\mu_2)\le\mu_0$, then
$\sigma_p^-(H(K))=\varnothing$.
\item[(b)] If $(\mu_1,\mu_2)\in \Gamma_n$, $\mu_1\mu_2\neq0$, and $(\mu_1,\mu_2)$ is not the vertex $\mu_1=\mu_2=1/(G_0(0)-G_n(0))$ of $\Gamma_n^r$,
then $0$ is a threshold resonance of $H(K)$ of multiplicity $\tau_n$, and $0$ is not a threshold eigenvalue.
\item[(c)] If $\mu_1=\mu_2=1/(G_0(0)-G_n(0))$, then $0$ is a threshold eigenvalue of $H(K)$ of multiplicity $\tau_n$.
\end{enumerate}
\end{theorem}
\begin{proof} By Lemma~\ref{lemma_4}, $[-\mu_3, 2d/m_3-\mu_3]$ is a component of $\sigma_{ess}(H(K))$, and (a) follows from
Lemma~\ref{lemma_11}(c) and Theorem~\ref{main_theorem}(a). Let $n\in P_k$. If $(\mu_1,\mu_2)\in\Gamma_n$, then $\Dt_m(0)=H_m(\mu_1,\mu_2)=0$ exactly
for $m\in P_k$, so by Lemma~\ref{main-lemma_1}(a) the solutions of $H(K)f=0$ are the linear combinations of $f_m$, $m\in P_k$.
These $\tau_n$ functions are linearly independent, and (b), (c) follow from Lemma~\ref{main-lemma_1}(b).
\end{proof}

\begin{remark}
For $d=3$, Theorem~\ref{main_theorem_2} corrects \cite[Theorem~6.3(b),(c1)]{MA-CAOT}, where the solutions of $H(K)f=0$ on
$\Gamma_n$ were split into one threshold resonance and a threshold eigenvalue of multiplicity $\tau_n-1$. In fact no non-zero
linear combination of the functions $f_m$, $m\in P_k$ ($n\in P_k$), is square integrable unless $\mu_1=\mu_2=1/(G_0(0)-G_n(0))$; see the
proof of Lemma~\ref{main-lemma_1}(b).
\end{remark}

\section{\texorpdfstring{Threshold eigenvalues for $d\ge5$}{Threshold eigenvalues for d>=5}}\label{sec:thr5}

The solutions at the thresholds have the form (for $K=0$)
\[
f_n(p,q)=\frac{\mu_1\bigl(e^{i(n,p)}+\frac{\mu_2G_n(0)}{\Delta_2(0)}e^{-i(n,q)}\bigr)}{\eps_3(p+q)}\quad(\text{threshold }0),
\qquad
f(p,q)=\frac{c}{\eps_3(p+q)}\quad(\text{threshold }-\mu_3,\ \text{space }\mathcal L_0).
\]
Since $\eps_3(t)^{-1}\sim 2m_3|t|^{-2}$, we have $\eps_3^{-1}\in L^1(\T^d)$ for $d\ge3$, and
$\eps_3^{-1}\in L^2(\T^d)\iff d\ge5$; if the numerator vanishes at $t=0$, the integrand of
$\|f\|^2$ behaves like $|t|^{-2}$, which is integrable for $d\ge3$. Therefore:

\begin{theorem}\label{thm:thr}
Let $d\ge5$. Then all threshold resonances of Lemma~\ref{lemma_11}(c) and Theorem~\ref{main_theorem_2} become threshold
eigenvalues:
\begin{enumerate}
\item[(a)] if $\mu_1+\mu_2=\mu_0$, then $-\mu_3$ is a threshold eigenvalue of $H(K)$ of multiplicity one;
\item[(b)] if $(\mu_1,\mu_2)\in\Gamma_n$, $\mu_1\mu_2\neq0$, $n\ne0$, then $0$ is a threshold eigenvalue of $H(K)$ of multiplicity
$\tau_n$, independently of whether $\mu_1=\mu_2$.
\end{enumerate}
\end{theorem}

Consequently, the nature of the thresholds depends on the dimension: for $d=3,4$ an eigenvalue at the threshold $0$ occurs
only at the vertices $\mu_1=\mu_2=1/(G_0(0)-G_n(0))$, and threshold resonances occur at all other points of the
hyperbolas; for $d\ge5$ only threshold eigenvalues occur; and for $d=1,2$ there is no threshold phenomenon at $0$ at all
(Remark~\ref{rem:d12}).

\section{\texorpdfstring{Numerical check ($d=3$, $m_3=1$)}{Numerical check (d=3, m\_3=1)}}\label{sec:num}

$G_0(0)=0.5054620197$ (Watson's integral \cite{Wa39}), $\mu_0=1.9783880113$.
With $\mu_1=3$, $\mu_2=2.5$: $z_1^0=-0.5519590504$, $z_2^0=-0.2003953673$.
The values of $G_n(z)$ were computed from the Bessel representation \eqref{eq:bessel} by numerical quadrature, and the
zeros of $\Dt_n$ by a bracketing root finder (Brent's method). The table compares the exact distances with the
leading terms of Theorem~\ref{thm:rate}(a):

\begin{center}
\begin{tabular}{rcccccc}
\toprule
$n$ & $z_1^0-z_n$ & RHS of \eqref{eq:rate1} & ratio & $\zeta_n-z_2^0$ & RHS of \eqref{eq:rate2} & ratio\\
\midrule
$(1,0,0)$ & $2.142\cdot10^{-1}$ & $3.925\cdot10^{-1}$ & 0.5457 & --- & --- & --- \\
$(2,0,0)$ & $1.613\cdot10^{-2}$ & $1.741\cdot10^{-2}$ & 0.9264 & $4.247\cdot10^{-2}$ & $4.123\cdot10^{-2}$ & 1.0301\\
$(4,0,0)$ & $6.820\cdot10^{-5}$ & $6.824\cdot10^{-5}$ & 0.9995 & $7.305\cdot10^{-4}$ & $7.271\cdot10^{-4}$ & 1.0047\\
$(6,0,0)$ & $4.813\cdot10^{-7}$ & $4.813\cdot10^{-7}$ & 1.0000 & $2.480\cdot10^{-5}$ & $2.479\cdot10^{-5}$ & 1.0003\\
$(10,0,0)$ & $5.053\cdot10^{-11}$ & $5.053\cdot10^{-11}$ & 1.0000 & $5.851\cdot10^{-8}$ & $5.851\cdot10^{-8}$ & 1.0000\\
\bottomrule
\end{tabular}
\end{center}
(For $n=(1,0,0)$ we have $\Dt_n(0)<0$, so $\zeta_n$ does not exist: $(\mu_1,\mu_2)\in F_2$.)

For equal couplings $\mu_1=\mu_2=3$ the ratios in \eqref{eq:rate3} behave in the same way (e.g.\ $0.9999$ and $1.0001$ for
$n=(8,4,0)$). Numerical values for the conjectured corner asymptotics are given in the remark at the end of Section~\ref{sec:L}.

\section*{Conclusions}

For the lattice model of two infinitely heavy particles and one light particle, the eigenvalue problem reduces to a family
of two-centre problems indexed by the separation $n$ of the heavy particles. We described the discrete spectrum for all
dimensions $d\ge3$ and all real couplings by an explicit partition of the coupling plane, obtained by following a hyperbola
that moves monotonically with the spectral parameter. The infinitely many eigenvalues accumulate at isolated points of the
essential spectrum at an exponential rate given by the Ornstein--Zernike asymptotics of the Green function, and their
number grows like $|\ln\varepsilon|^d$; on the boundary line $\mu_1=\mu_0$ they accumulate at the threshold polynomially fast.
Threshold resonances occur only for $d=3,4$. Along the way we corrected several statements of earlier papers on this model.

\section*{Declarations}
\noindent\textbf{Funding.} The authors acknowledge support from the Innovative Development Agency of the Republic of
Uzbekistan (Grant No.\ FZ--20200929224).

\noindent\textbf{Competing interests.} The authors have no competing interests to declare.

\noindent\textbf{Data availability.} No datasets were generated or analysed during the current study. The numerical
values in Section~\ref{sec:num} can be reproduced from the formulas given there.

\noindent\textbf{Author contributions.} All authors contributed to the formulation of the problem, the proofs and the
writing of the manuscript, and approved the final version.

\noindent\textbf{Ethics approval.} Not applicable.

\noindent\textbf{Use of AI tools.} An AI assistant (Claude, Anthropic) was used to help check proofs, carry out numerical
checks and improve the presentation. All results were verified by the authors, who take full responsibility for the
content.

\end{document}